\documentclass[11pt,reqno]{amsart}

\usepackage[T1]{fontenc}
\usepackage{lmodern}
\usepackage[margin=1.0in]{geometry}
\usepackage{amsmath,amssymb,amsthm,mathtools}
\usepackage{booktabs}
\usepackage{array}
\usepackage{needspace}
\usepackage{placeins}
\usepackage{graphicx}
\usepackage{microtype}
\usepackage{xcolor}
\usepackage{enumitem}
\PassOptionsToPackage{hyphens}{url}
\usepackage[hidelinks]{hyperref}

\newcommand{\ATwoSturmMaxS}{16}
\newcommand{\ATwoSturmClasses}{64}
\newcommand{\ATwoSturmPairs}{2{,}016}
\newcommand{\ATwoSturmUnnormZero}{1{,}837}
\newcommand{\ATwoSturmUnnormOne}{179}
\newcommand{\ATwoSturmNormZero}{1{,}994}
\newcommand{\ATwoSturmNormOne}{22}
\newcommand{\ATwoSturmOrderSixPins}{3}
\newcommand{\ATwoCasimirIrreps}{861}
\newcommand{\ATwoCasimirTotalPairs}{370{,}230}
\newcommand{\ATwoCasimirSkippedDuals}{420}
\newcommand{\ATwoCasimirPairs}{369{,}810}
\newcommand{\ATwoUnimodalTMin}{0.563128}
\newcommand{\ATwoUnimodalRMin}{3.872962}
\newcommand{\ATwoUnimodalRNormMin}{0.936320}
\newcommand{\ATwoUnimodalTCross}{0.911911}
\newcommand{\BTwoKacUnnormRootOne}{0.094330}
\newcommand{\BTwoKacUnnormRootTwo}{0.193581}
\newcommand{\BTwoUqUnnormRootOne}{0.032129}
\newcommand{\BTwoUqUnnormRootTwo}{0.138246}
\newcommand{\BTwoKacNormRootOne}{0.856888}
\newcommand{\BTwoKacNormRootTwo}{1.025773}
\newcommand{\BTwoUqNormRootOne}{0.428444}
\newcommand{\BTwoUqNormRootTwo}{0.512886}
\newcommand{\GTwoKacUnnormRootOne}{0.124929}
\newcommand{\GTwoKacUnnormRootTwo}{0.219311}
\newcommand{\GTwoUqUnnormRootOne}{0.041643}
\newcommand{\GTwoUqUnnormRootTwo}{0.073104}
\newcommand{\GTwoKacNormRootOne}{0.428236}
\newcommand{\GTwoKacNormRootTwo}{0.804680}
\newcommand{\GTwoUqNormRootOne}{0.142745}
\newcommand{\GTwoUqNormRootTwo}{0.268227}
\newcommand{\SUFourClosureBoxes}{11{,}215}
\newcommand{\SUFourClosureDegOrig}{16}
\newcommand{\SUFourClosureDegRed}{15}
\newcommand{\SUFourClosureMinCoeffUnred}{408}
\newcommand{\SUFourClosureLiftDeg}{22}
\newcommand{\SUFourFourCritBoxes}{4{,}941}
\newcommand{\SUFourFourCritDegOrig}{20}
\newcommand{\SUFourFourCritDegRed}{19}
\newcommand{\SUFourFourCritMinCoeffUnred}{1{,}440}
\newcommand{\SUFourConeCBoxes}{7{,}187}
\newcommand{\SUFourConeAOneBoxes}{1{,}293}
\newcommand{\SUFourConeATwoEqBoxes}{2{,}829}
\newcommand{\SUFourConeATwoMinBoxes}{41{,}851}
\newcommand{\SUFourTripleUnnormDeg}{373}
\newcommand{\SUFourTripleUnnormRootOne}{0.021315}
\newcommand{\SUFourTripleUnnormRootTwo}{0.086841}
\newcommand{\SUFourTripleUnnormRootThree}{0.112048}
\newcommand{\SUFourTripleNormOrigDeg}{476}
\newcommand{\SUFourTripleNormDeg}{475}
\newcommand{\SUFourTripleNormRootOne}{0.034668}
\newcommand{\SUFourTripleNormRootTwo}{0.068384}
\newcommand{\SUFourTripleNormRootThree}{0.175093}
\newcommand{\SUFourNormTwoCrossDeg}{82}
\newcommand{\SUFourNormTwoCrossRootOne}{0.337286}
\newcommand{\SUFourNormTwoCrossRootTwo}{1.114907}
\newcommand{\SUFourBAOneNotATwoSMinCoeff}{540}
\newcommand{\SUFourBAOneSNotATwoMinCoeff}{240}
\newcommand{\SUFourConeCDeg}{20}
\newcommand{\SUFourFloorIdCount}{27}
\newcommand{\SUFourJetNormJac}{209{,}664}
\newcommand{\SUFourJetUnnormJac}{-1{,}017{,}936}
\newcommand{\SUFourSweepBoxMax}{12}
\newcommand{\SUFourSweepTriples}{936}
\newcommand{\SUFourSweepPairs}{437{,}580}
\newcommand{\SUFourSweepNormTripleCount}{4}
\newcommand{\KTwoFloorPairs}{5{,}953}
\newcommand{\PagetWildonRank}{8}
\newcommand{\PagetWildonReversals}{7}
\newcommand{\PagetWildonSevenRank}{10}
\newcommand{\PagetWildonSevenReversals}{9}
\newcommand{\PagetWildonEightRank}{12}
\newcommand{\PagetWildonEightReversals}{11}
\newcommand{\PagetWildonTenRank}{14}
\newcommand{\PagetWildonTenReversals}{13}
\newcommand{\PagetWildonElevenRank}{17}
\newcommand{\PagetWildonElevenReversals}{16}
\newcommand{\MinkowskiNineRank}{12}
\newcommand{\MinkowskiNineReversals}{11}
\newcommand{\MinkowskiTwelveRank}{17}
\newcommand{\MinkowskiTwelveReversals}{16}
\newcommand{\MinkowskiFifteenRank}{22}
\newcommand{\MinkowskiFifteenReversals}{21}
\newcommand{\MinkowskiSixteenRank}{24}
\newcommand{\MinkowskiSixteenReversals}{23}
\newcommand{\SchurDomPairs}{42}

\numberwithin{equation}{section}

\newtheorem{theorem}{Theorem}[section]
\newtheorem{proposition}[theorem]{Proposition}
\newtheorem{lemma}[theorem]{Lemma}

\theoremstyle{definition}
\newtheorem{definition}[theorem]{Definition}
\newtheorem{example}[theorem]{Example}

\theoremstyle{remark}
\newtheorem{remark}[theorem]{Remark}

\DeclareMathOperator{\sgn}{sgn}
\DeclareMathOperator{\ord}{ord}
\DeclareMathOperator{\rank}{rank}
\DeclareMathOperator{\conv}{conv}
\DeclareMathOperator{\spn}{span}
\DeclareMathOperator{\ad}{ad}

\newcommand{\Cwsub}{\mathsf{C}_{\mathrm{wsub}}}
\newcommand{\Csq}{\mathsf{C}_{\mathrm{sq}}}
\newcommand{\Cfloor}{\mathsf{C}_{\mathrm{floor}}}
\newcommand{\Cesym}{\mathsf{C}_{\mathrm{esym}}}
\newcommand{\Runnorm}{R_{\mathrm{unnorm}}}
\newcommand{\Rnorm}{R_{\mathrm{norm}}}

\title[Crossing Laws for Quantum Dimensions]{Crossing Laws for Principal Schur Specializations and Quantum Dimensions}

\author{Amir Shachar}
\address{Founder \& Chief Scientist, Riskernel, Toronto, Canada}
\email{amir@riskernel.com}
\thanks{ORCID: \texttt{0009-0006-3659-0446}.}


\begin{document}

\begin{abstract}
We classify all complex semisimple Lie algebras of positive rank by their positive real crossing and dominance laws along $q > 1$ for principal Schur specializations (of equal degree in type $A$), Kac's principal specializations, and quantum dimensions: unnormalized single crossing, normalized single crossing, endpoint-sign dominance, and leading-invariant dominance each hold across all dominant weight pairs if and only if the algebra is simply laced of rank at most two.
In types $A_2$ and $A_1 \times A_1$, every nonconstant ratio of specializations is strictly monotone or strictly unimodal with a unique nondegenerate interior extremum, proved via an exact Weierstrass factorization and strict sign regularity of an explicit hyperbolic elasticity kernel.
In type $A_3$, whereas restriction to the principal ray strictly coarsens partition dominance in three or more variables, we prove without restriction that Landau floor dominance implies weak submajorization on all dominant weight pairs (contrasting with breakdown on general five-element multisets), separate the four classical positivity criteria and their transitive closure inside global positivity, and produce, in both normalizations, pairs with at least three crossings by an analytic unfolding and pairs with exactly three simple crossings by exact Descartes certificates.
In $\mathrm{SU}(n)$, perturbing homometric pairs yields at least $2n - 4\sqrt{n} + 1$ reversals for all $n \ge 9$, within square-root order of $2n - 4$, a ceiling on what arbitrarily prescribed first-order sign words at one homometric pair can guarantee, while the proved Weyl alternant ceiling remains factorial and the true asymptotic growth of the maximal crossing count remains open.
\end{abstract}

\maketitle

\section{Introduction and main results}\label{sec:intro}

The principal specialization of a Schur polynomial $s_\lambda(1, q, \dots, q^{n-1})$ is one of the central objects linking symmetric function combinatorics and Lie representation theory~\cite{Macdonald1995}.
By the Weyl character formula, for any partition $\lambda = (\lambda_1 \ge \dots \ge \lambda_n \ge 0)$ of degree $|\lambda| = \sum_{i=1}^n \lambda_i$, this specialization coincides up to an explicit power of $q$ with the $U_q(\mathfrak{sl}_n)$ quantum dimension $\dim_q V(\lambda)$~\cite{Jimbo1985}:
\[
  s_\lambda(1, q, \dots, q^{n-1}) = q^{\frac{n-1}{2}|\lambda|} \dim_q V(\lambda).
\]
More generally, for any finite-dimensional complex semisimple Lie algebra $\mathfrak{g}$ of rank $r \ge 1$ and any dominant integral weight $\lambda \in P_+(\mathfrak{g})$, evaluating the Weyl character $\chi_\lambda$ along the coroot half sum $\rho^\vee$ or the root half sum $\rho$ produces two canonical specializations on $q = e^t > 1$: Kac's principal specialization $\chi_\lambda^{\mathrm{pr}}(q)$~\cite[Ch.~10, \S10.9]{Kac1990} and the quantum dimension $\dim_q V(\lambda)$~\cite{Jimbo1985}.
Both are palindromic Laurent polynomials in $q^{1/2}$ with nonnegative integer coefficients that evaluate at $q = 1$ to the classical dimension $\dim V(\lambda)$.

A natural comparison question asks when one principal specialization dominates another across $q > 1$, and how many times their difference can change sign when global dominance fails.
This question sits directly at the intersection of two established lines of research in algebraic combinatorics.

The closest algebraic precedent is the equality theory of Paget and Wildon~\cite{PagetWildon2021}.
For the natural $2$-dimensional representation $E$ of $\mathrm{SL}_2(\mathbb{C})$ and a partition $\lambda$ with at most $n = \ell + 1$ parts, the formal character of the plethysm $\nabla^\lambda \operatorname{Sym}^\ell E$ evaluated at $\operatorname{diag}(q^{1/2}, q^{-1/2})$ is precisely the centered principal specialization $q^{-\ell|\lambda|/2} s_\lambda(1, q, \dots, q^\ell)$~\cite[Theorem~3.4(b,c,d), pp.~38--39]{PagetWildon2021}.
Paget and Wildon express $s_\lambda(1, q, \dots, q^\ell)$ via quantum integers indexed by the consecutive-sum multiset $\Delta_\ell(\lambda)$ of shifted part differences $\lambda_j - \lambda_{j+1} + 1$~\cite[Definition~2.13 and Corollary~2.15, pp.~36--37]{PagetWildon2021}, and use difference multisets of cyclotomic factors to prove that equality of centered principal specializations is equivalent to $\Delta_\ell(\lambda) = \Delta_\ell(\mu)$~\cite[Lemma~3.2, Corollary~3.3, Theorem~3.4(d,i), and \S11.1, pp.~38--39 and~62]{PagetWildon2021}.
In Lie-theoretic terms, this condition is equality of positive root height multisets in $\mathrm{SU}(n)$, equivalently homometricity (in the sense of Patterson~\cite{Patterson1944} and Rosenblatt--Seymour~\cite{RosenblattSeymour1982}) of the shifted coordinate sets.
Write $\lambda \sim_\ell \mu$ for this equality and $\lambda^{\circ(\ell+1)}$ for the complement of $\lambda$ in the $(\ell + 1) \times \lambda_1$ box.
For partitions $\lambda, \mu$ with at most $\ell$ parts and $\ell \le 4$ (i.e.\ $n \le 5$), Paget and Wildon proved that $\lambda \sim_\ell \mu$ holds if and only if $\lambda = \mu$ or $\mu = \lambda^{\circ(\ell+1)}$~\cite[Theorem~1.10(i), p.~29 and \S11.1, pp.~62--63]{PagetWildon2021}; a partition with $n = \ell + 1$ parts reduces to this case by deleting its columns of length $n$, which leaves the centered specialization unchanged~\cite[Lemma~4.1, p.~40]{PagetWildon2021}.
For every $\ell \ge 5$ ($n \ge 6$) they constructed an explicit infinite family, indexed by $m \ge 0$, of nondual equalities~\cite[Theorem~1.10(ii), p.~29, Definition~11.2 and Proposition~11.3, pp.~63--66]{PagetWildon2021}.

Moving from equality to inequality, Cuttler, Greene, and Skandera~\cite{CuttlerGreeneSkandera2011} proved necessity of partition dominance and conjectured sufficiency, which Sra~\cite{Sra2016} established: for partitions of equal degree $|\lambda| = |\mu|$, normalized Schur polynomials satisfy $S_\lambda(x) \ge S_\mu(x)$ on $\mathbb{R}_{>0}^n$ if and only if $\lambda$ dominates $\mu$.
McSwiggen and Novak~\cite{McSwiggenNovak2022} generalized majorization characterizations to spherical functions of symmetric spaces, Khare and Tao~\cite{KhareTao2021} applied normalized Schur ratios to entrywise positivity preservers in fixed dimension, and Xu and Yao~\cite{XuYao2025} recently proved that for complete homogeneous symmetric functions majorization fails to characterize full-orthant inequalities in every degree above $7$.
Meanwhile, Chen, Khare, and Sahi~\cite{ChenKhareSahi2025} conjectured general Jack and Macdonald majorization characterizations and proved the two-variable case, while McSwiggen and Sahi~\cite{McSwiggenSahi2026} used logarithmic convexity to establish majorization inequalities for Jack, Macdonald, and Heckman--Opdam functions.

Two adjacent lines of work treat related specialization phenomena without settling positive real crossings along $q > 1$.
On the discrete and formal positivity side, Reiner and Stanton~\cite{ReinerStanton1998} proved coefficient unimodality for centered differences of principal Schur specializations of partition pairs differing by two cells under explicit symmetry and parity hypotheses, while Lam, Postnikov, and Pylyavskyy~\cite{LamPostnikovPylyavskyy2007} proved Okounkov's Schur positivity conjecture, a conjecture of Fomin, Fulton, Li, and Poon, and the $q = 1$ case of a conjecture of Lascoux, Leclerc, and Thibon, together with a Schur log-concavity property.
Speyer~\cite{Speyer2026} recently announced, in preprint form, a proof of the conjecture of Lam, Postnikov, and Pylyavskyy that, in $n$ variables, $s_{\lambda'} s_{\mu'} - s_\lambda s_\mu$ is Schur nonnegative whenever $\lambda + \mu = \lambda' + \mu'$ and, for all $i < j$, the difference $\lambda'_i - \lambda'_j$ lies between $\lambda_i - \lambda_j$ and $\mu_i - \mu_j$.
These discrete coefficient and symmetric-function positivity properties are distinct from real-analytic ratio unimodality and exact crossing counts on $(1, \infty)$.

On the local asymptotic and universal formula side, Billey and Swanson~\cite{BilleySwanson2024} analyzed cumulants of cyclotomic generating functions as $q = e^t \to 1^+$, Shimazaki~\cite{Shimazaki2026} studied $q$-independence and coefficientwise nonnegativity for monic Macdonald principal specialization ratios in formal series, and Avetisyan and Mkrtchyan~\cite{AvetisyanMkrtchyan2026} analyzed uniqueness of Vogel's hyperbolic sine universal quantum dimension formulas.
These local, formal, and universal parameter results leave open the global positive real dominance preorders and interior crossing laws across $q > 1$ developed here.

Restricting normalized Schur comparisons from the full orthant $\mathbb{R}_{>0}^n$ to the one-dimensional principal ray $x = (1, q, \dots, q^{n-1})$ changes the domain hypothesis fundamentally.
Proposition~\ref{prop:schur_directional} recalls how Rado's permutohedron characterization~\cite[Ch.~2]{MarshallOlkinArnold2011} implies that full-orthant dominance is already detected by eventual asymptotic dominance~\cite{duBoisReymond1875,Hardy1910} across all strictly decreasing exponential rays.
Along the single principal ray, however, the induced global positivity preorder on partitions of equal degree is strictly coarser than partition dominance for every $n \ge 3$.
Several classical sufficient criteria guarantee positivity of products of hyperbolic sines for $q > 1$: weak submajorization via Karamata's inequality~\cite{MarshallOlkinArnold2011} and Albania--Nagisa infinite divisibility~\cite{AlbaniaNagisa2017}, elementary symmetric polynomial dominance~\cite{Sra2018}, and Landau's floor sum criterion~\cite{Landau1900,Bober2009}.
Our focus is the exact crossing behavior, strict ratio unimodality, classification across Lie types, separation of all four classical criteria, and maximal growth of sign reversals in regimes where these sufficient criteria do not decide.

\subsection*{Main results}
We organize the paper around four principal contributions, holding verbatim for Kac's principal specialization $\chi_\lambda^{\mathrm{pr}}$ and the $U_q(\mathfrak{g})$ quantum dimension $\dim_q V(\lambda)$ (and hence for equal-degree principal Schur specializations in type~$A$).

\begin{enumerate}[leftmargin=1.8em, itemsep=0.45em]
\item \emph{Complete classification of single-crossing and endpoint-determined Lie algebras.}
Theorem~\ref{thm:semisimple_classification} proves that for every complex semisimple Lie algebra $\mathfrak{g}$ of rank $r \ge 1$, six conditions are equivalent: across all dominant weight pairs with $P_\lambda \not\equiv P_\nu$, (i)~unnormalized single crossing, (ii)~normalized single crossing, (iii)~endpoint-sign normalized dominance, (iv)~leading-invariant normalized dominance ($\Sigma_1 \ge \Sigma_2$ and $Q_{\mathrm{tot}, 1} \ge Q_{\mathrm{tot}, 2}$, or $\widetilde{\Sigma}, \widetilde{Q}_{\mathrm{tot}}$ for $\dim_q$), and (v)~endpoint-sign and leading-invariant unnormalized dominance ($\Sigma_1 \ge \Sigma_2$ and $\dim V(\lambda) \ge \dim V(\nu)$) each hold if and only if (vi)~$\mathfrak{g}$ is simply laced of rank at most $2$, namely $\mathfrak{g} \in \{A_1, A_1 \times A_1, A_2\}$.

Outside $\{A_1, A_1 \times A_1, A_2\}$, two mechanisms drive breakdown.
In the multiply laced rank~$2$ algebras $B_2 \cong C_2$ and $G_2$, Lemma~\ref{lem:nsl_rank2_fiber} shows that independent Weyl invariants of Coxeter degrees $4$ and $6$ separate along constant-Casimir curves and perturb analytically into double crossings, while tie pairs separate endpoint signs from leading invariants pointwise.
In every rank $r \ge 3$ algebra (reducible or irreducible), Theorem~\ref{thm:semisimple_sign_words}(iv) uses a three-functional gradient obstruction to construct pairs dominating near both endpoints yet reversing sign in the interior.

\item \emph{Complete crossing and strict ratio unimodality theory in types $A_2$ and $A_1 \times A_1$.}
In type $A_2$, Theorem~\ref{thm:a2_unnorm} classifies all unnormalized comparisons via an explicit trapezoid integral kernel, complemented by Proposition~\ref{prop:a2_casimir_obstruction} ruling out Casimir overtake at order two.
For normalized comparisons, Lemma~\ref{lem:a2_weierstrass} establishes the exact Weierstrass factorization
\[
  (1 + a^2 z)(1 + b^2 z)(1 + (a + b)^2 z) = (1 + Qz)^2 + D^2 z^3,
\]
forcing vanishing of order six under equal quadratic Casimir eigenvalues.
Combining this with Lemma~\ref{lem:neg_phi_d2_ssr2}, an elementary Maclaurin positivity proof that $-\phi''(t^2 v)$ is strictly sign regular of order $2$ ($\mathrm{SSR}_2$) with signature $(+, -)$, Theorem~\ref{thm:a2_norm_unimodal} proves that every ratio ordered by $S_1 \ge S_2$ is strictly monotone for $t > 0$ or strictly unimodal with a unique simple interior minimum satisfying $1 < \Runnorm(t_{\min}) < D_1/D_2$ (equivalently $D_2/D_1 < \Rnorm(t_{\min}) < 1$).
Proposition~\ref{prop:a1xa1_complete} proves the identical dichotomy in $A_1 \times A_1$.

\item \emph{Rank~$3$ geometry in $\mathrm{SU}(4)$: criterion separation and three simple crossings.}
Proposition~\ref{prop:stieltjes_integral} derives a floor-counting Cauchy--Stieltjes identity placing Landau's floor criterion $\Cfloor$~\cite{Landau1900,Bober2009} inside the global normalized positivity locus $\mathcal{G}^+_{A_3}$, alongside Karamata weak submajorization $\Cwsub$~\cite{AlbaniaNagisa2017,MarshallOlkinArnold2011}, squared weak supermajorization $\Csq$, and Sra's elementary symmetric dominance $\Cesym$~\cite{Sra2018}.
Lemma~\ref{lem:k2_floor} proves $\Cfloor \subseteq \Cwsub$ for $2$-element and $A_2$ multisets by direct evaluation, and a positive M\"obius kernel on $[c, 5c)$ gives the length-$j$ prefix inequality whenever the largest element $h_1$ and the $(j+1)$-st largest element $h_{j+1}$ of the dominating multiset satisfy $h_1 \le 5 h_{j+1}$; the lemma also exhibits a pair of $5$-element multisets where $\Cfloor$ holds and $\Cwsub$ fails.
By contrast, Theorem~\ref{thm:su4_cone_separation}(ii) and Proposition~\ref{prop:a3_floor_wsub} prove without restriction that $\Cfloor \subsetneq \Cwsub$ holds across all positive $A_3$ gap triples in $\mathbb{R}_{>0}^3$, yielding two strictly nested, mutually incomparable chains $\Cfloor \subsetneq \Cwsub \parallel \Csq \subsetneq \Cesym$ inside $\mathcal{G}^+_{A_3}$.

Exact zero-variation integer polynomials in $x = 2\cosh(t/2) - 2$ separate all four criteria and place an equal-sum pair outside their transitive closure even over $\mathbb{R}_{>0}^6$.
Theorem~\ref{thm:su4_triple_crossings} then surpasses $r - 1 = 2$ in $\mathrm{SU}(4)$ without homometric pairs, both analytically via nested Inverse Function Theorem unfoldings of three-invariant collisions and via exact Descartes certificates proving exact simple positive root count $3$ in both normalizations.

\item \emph{Homometric perturbation lower-bound doubling and uniform upper bounds.}
Single-point perturbation (Theorem~\ref{thm:semisimple_sign_words}) yields $r - 1$ sign reversals ($n - 2$ in $\mathrm{SU}(n)$).
Building on classical $A \pm B$ homometric sets~\cite{Patterson1944,RosenblattSeymour1982} and the exceptional family of Paget and Wildon~\cite[Definition~11.2 and Proposition~11.3, pp.~63--66]{PagetWildon2021}, Theorem~\ref{thm:homometric_perturbation} perturbs homometric pairs orthogonal to the kernel of their linearized distance incidence matrix $M_{\mathrm{hom}}(X, Y)$ to realize prescribed sign words of length $K = \rank M_{\mathrm{hom}}(X, Y)$, achieving $7$ to $16$ reversals for $n \in \{6, 7, 8, 10, 11\}$.
Combining the exact base-$4$ Minkowski kernel dimension $p + k - 2$ (Lemma~\ref{lem:minkowski_kernel}) with type~$A$ Levi lifting (Lemma~\ref{lem:levi_lifting}) proves
\[
  C_{\max}^{\mathrm{un}}(A_{n-1}),\; C_{\max}^{\mathrm{norm}}(A_{n-1}) \ge 2n - 4\sqrt{n} + 1 \qquad \text{for all } n \ge 9.
\]

Because the dilation vector $(X, Y)$ always lies in $\ker M_{\mathrm{hom}}(X, Y)$, every homometric pair satisfies $K \le 2n - 3$, so arbitrarily prescribed first-order sign words at one homometric pair have length at most $2n - 3$ and guarantee at most $2n - 4$ reversals.
Our lower bound is thus within $O(\sqrt{n})$ of the largest guarantee available from this construction, whereas Proposition~\ref{prop:weyl_upper_bounds} gives uniform Weyl alternant ceilings (factorial in $n$, with $C_{\max}^{\mathrm{un}}(A_3) \in [3, 20]$, $C_{\max}^{\mathrm{norm}}(A_3) \in [3, 19]$, and at most $18$ zeros for any equal-height pair in $A_3$), an unnormalized-only root-location bound $q^{1/2} \le 2|W| - 1$, and an $A_2$ normalized family with $q_* \sim m/2 \to \infty$.
\end{enumerate}

\subsection*{Organization and verification}
Section~\ref{sec:prelim} establishes Lie theory conventions, crossing definitions, directional Schur dominance, universal endpoint asymptotics, gap scaling, and a notation summary.
Section~\ref{sec:stieltjes} derives the floor-counting Cauchy--Stieltjes identity and equal-sum obstruction.
Section~\ref{sec:rank2_sl} proves the complete crossing and strict ratio unimodality theorems for $A_2$ and $A_1 \times A_1$.
Section~\ref{sec:classification} proves the universal semisimple sign-word theorem, analyzes $B_2$ and $G_2$, and completes the classification.
Section~\ref{sec:su4} treats $\mathrm{SU}(4)$ criterion separation and triple crossings.
Section~\ref{sec:homometric} proves Levi lifting, the Minkowski kernel formula, homometric perturbation doubling, and Weyl alternant upper bounds.
Section~\ref{sec:open} states open problems and reproducibility details, and Appendix~\ref{app:certs} prints the complete five-scale $A_3$ proof (with all $\SUFourFloorIdCount$ identities) and standalone exact verification data and code.

All analytic theorems in Sections~\ref{sec:prelim}--\ref{sec:classification} (excluding the finite check of Lemma~\ref{lem:k2_floor}(iii) and the exact polynomial certificates of Lemma~\ref{lem:nsl_rank2_fiber}(i)), the analytic arguments of Theorem~\ref{thm:su4_cone_separation}(ii)--(iii) (with the complete five-scale proof in Proposition~\ref{prop:a3_floor_wsub}) and Theorem~\ref{thm:su4_triple_crossings}(i), Lemmas~\ref{lem:levi_lifting}--\ref{lem:minkowski_kernel}, Theorem~\ref{thm:homometric_perturbation}(i), the bound~\eqref{eq:hom_double} of Theorem~\ref{thm:homometric_perturbation}(iii), and Proposition~\ref{prop:weyl_upper_bounds} have complete directly checkable proofs in the text and Appendix~\ref{app:floor_proof}.
For every finite computer-assisted certificate, namely Lemma~\ref{lem:k2_floor}(iii), Lemma~\ref{lem:nsl_rank2_fiber}(i), Theorems~\ref{thm:su4_cone_separation}--\ref{thm:su4_triple_crossings}, Theorem~\ref{thm:homometric_perturbation}(ii), and Remark~\ref{rem:su5_sharp}, Appendix~\ref{app:certs} prints the exact inputs, primitive positivity coefficient lists, crossing sign transition and rational Horner data, all five Paget--Wildon point sets and integer kernel bases, a script lookup map, and a standalone Python verifier.
From the printed inputs, this verifier checks all $29$ exact certificates ($8$ positivity, $12$ crossing, $9$ rank) and the five kernel bases, and decides $\Cfloor$ at its finitely many breakpoints for Lemma~\ref{lem:k2_floor}(iii) and the top eight rows of Table~\ref{tab:su4_witnesses}.
The auxiliary four-script package \texttt{code/verify\_all.py} additionally performs secondary sanity checks (FLINT Sturm checks, $265$-bit \texttt{flint.arb} isolation, and bounded censuses summarized under Reproducibility in Section~\ref{sec:open}); it is included with the arXiv version as ancillary files (folder \texttt{anc/code/}).

\section{Principal specializations, crossings, and endpoint asymptotics}\label{sec:prelim}

\begin{definition}[Principal specializations, quantum dimensions, and crossings]\label{def:probes}
Let $\mathfrak{g}$ be a finite-dimensional complex semisimple Lie algebra of rank $r \ge 1$ with Cartan subalgebra $\mathfrak{h}$, root system $\Phi$, simple roots $\Delta = \{\alpha_1, \dots, \alpha_r\}$, positive roots $\Phi^+$, positive coroots $\Phi^\vee_+ = \{\alpha^\vee : \alpha \in \Phi^+\}$, Weyl group $W$, half sums $\rho = \frac{1}{2}\sum_{\alpha \in \Phi^+} \alpha$ and $\rho^\vee = \frac{1}{2}\sum_{\alpha \in \Phi^+} \alpha^\vee$~\cite{Humphreys1972}, and dominant integral weight monoid
\[
  P_+(\mathfrak{g}) = \bigl\{\lambda \in \mathfrak{h}^* : \langle \lambda, \alpha_i^\vee \rangle \in \mathbb{Z}_{\ge 0}\text{ for } 1 \le i \le r\bigr\}.
\]
On each simple summand of $\mathfrak{g}$, normalize the $W$-invariant symmetric bilinear form $(\cdot, \cdot)$ so that short roots satisfy $(\alpha, \alpha) = 2$, and set $d_\alpha := (\alpha, \alpha)/2 \in \{1, 2, 3\}$ with lacing number $r_{\mathfrak{g}} := \max_{\alpha \in \Phi} d_\alpha$.
For each $\lambda \in P_+(\mathfrak{g})$, write $\mathbf{x}(\lambda) := (\langle \lambda + \rho, \alpha_1^\vee \rangle, \dots, \langle \lambda + \rho, \alpha_r^\vee \rangle) \in \mathbb{Z}_{\ge 1}^r$ for its shifted simple-coroot coordinate vector.
Identifying $\mathfrak{h}^* \cong \mathfrak{h}$ via $(\cdot, \cdot)$, let $h_\rho \in \mathfrak{h}$ satisfy $\langle \mu, h_\rho \rangle = (\mu, \rho)$ for all $\mu \in \mathfrak{h}^*$.

For $q = e^t > 1$ with $t > 0$ and $\lambda \in P_+(\mathfrak{g})$, the Weyl character $\chi_\lambda$ of the irreducible highest weight module $V(\lambda)$ admits two canonical specializations:
\begin{enumerate}[leftmargin=1.8em]
  \item \emph{Kac's principal specialization} along $\rho^\vee$~\cite[Ch.~10, \S10.9]{Kac1990}:
  \[
    \chi_\lambda^{\mathrm{pr}}(e^t) := \chi_\lambda(e^{t\rho^\vee}) = \prod_{\alpha \in \Phi^+} \frac{\sinh\!\big(\frac{t}{2} g_\alpha(\lambda)\big)}{\sinh\!\big(\frac{t}{2} g_\alpha(0)\big)}, \qquad g_\alpha(\lambda) := \langle \lambda + \rho, \alpha^\vee \rangle \in \mathbb{Z}_{\ge 1}.
  \]
  \item \emph{The $U_q(\mathfrak{g})$ quantum dimension} along $h_\rho$~\cite{Jimbo1985}:
  \[
    \dim_{e^t} V(\lambda) := \chi_\lambda(e^{t h_\rho}) = \prod_{\alpha \in \Phi^+} \frac{\sinh\!\big(\frac{t}{2} \tilde{g}_\alpha(\lambda)\big)}{\sinh\!\big(\frac{t}{2} \tilde{g}_\alpha(0)\big)}, \qquad \tilde{g}_\alpha(\lambda) := d_\alpha \langle \lambda + \rho, \alpha^\vee \rangle = (\lambda + \rho, \alpha) \in \mathbb{Z}_{\ge 1}.
  \]
  With short root normalization $(\alpha, \alpha) = 2$ and $q = e^t$, this equals the standard quantum-integer product $\prod_{\alpha \in \Phi^+} [g_\alpha(\lambda)]_{q^{d_\alpha}} / [g_\alpha(0)]_{q^{d_\alpha}}$, with $[m]_u := (u^{m/2} - u^{-m/2})/(u^{1/2} - u^{-1/2})$ and $q^{1/2} = e^{t/2}$.
\end{enumerate}

In simply laced types $A, D, E$, we have $d_\alpha \equiv 1$ and the two specializations coincide identically.
In type $A_{n-1}$, where $\mathfrak{g} = \mathfrak{sl}_n$, write a dominant weight as a partition $\lambda = (\lambda_1 \ge \dots \ge \lambda_n \ge 0)$ with shifted simple root gaps $x_i(\lambda) := \lambda_i - \lambda_{i+1} + 1 \in \mathbb{Z}_{\ge 1}$ for $1 \le i \le n - 1$.
The positive root height multiset is the multiset of consecutive interval sums
\[
  G(\lambda) = \Bigl\{\sum_{k=i}^{j} x_k(\lambda) : 1 \le i \le j \le n - 1\Bigr\},
\]
and the Weyl character formula~\cite[Ch.~I, \S3]{Macdonald1995} gives
\begin{equation}\label{eq:schur_qdim}
  s_\lambda(1, q, \dots, q^{n-1}) = q^{\frac{n-1}{2}|\lambda|} \dim_q V(\lambda), \qquad |\lambda| := \sum_{i=1}^n \lambda_i.
\end{equation}
Hence for partitions of equal degree $|\lambda| = |\mu|$, comparisons of $s_\lambda(1, q, \dots, q^{n-1})$ with $s_\mu(1, q, \dots, q^{n-1})$, and of normalized Schur polynomials $S_\lambda(z) := s_\lambda(z)/s_\lambda(1, \dots, 1)$ along the principal ray $z = (1, q, \dots, q^{n-1})$, coincide identically with unnormalized and normalized comparisons of $\dim_q V(\lambda)$ with $\dim_q V(\mu)$.

Write $\Phi_0(u) := \log\frac{\sinh(u/2)}{u/2}$ for $u > 0$.
Fix a specialization $P \in \{\chi^{\mathrm{pr}}, \dim_q\}$, with corresponding positive root height multiset $G(\lambda)$ for $P = \chi^{\mathrm{pr}}$ or $\widetilde{G}(\lambda)$ for $P = \dim_q$.
For any pair $\lambda, \nu \in P_+(\mathfrak{g})$, the denominator of the trivial representation cancels in both logarithmic ratios
\begin{align*}
  \Delta_{\mathrm{unnorm}}(\lambda, \nu; t) &:= \log \frac{P_\lambda(e^t)}{P_\nu(e^t)} = \sum_{\alpha \in \Phi^+} \Bigl[\log\sinh\!\Bigl(\frac{t}{2}\,\ell_\alpha(\lambda)\Bigr) - \log\sinh\!\Bigl(\frac{t}{2}\,\ell_\alpha(\nu)\Bigr)\Bigr], \\
  \Delta_{\mathrm{norm}}(\lambda, \nu; t) &:= \log \frac{P_\lambda(e^t) / \dim V(\lambda)}{P_\nu(e^t) / \dim V(\nu)} = \sum_{\alpha \in \Phi^+} \Bigl[\Phi_0\big(\ell_\alpha(\lambda) t\big) - \Phi_0\big(\ell_\alpha(\nu) t\big)\Bigr],
\end{align*}
where $\ell_\alpha(\lambda) = g_\alpha(\lambda)$ for $\chi^{\mathrm{pr}}$ and $\ell_\alpha(\lambda) = \tilde{g}_\alpha(\lambda)$ for $\dim_q$.
On $t > 0$, $\Delta_{\mathrm{unnorm}}$ shares identical signs and zero multiplicities with $P_\lambda(e^t) - P_\nu(e^t)$, and likewise $\Delta_{\mathrm{norm}}$ with $P_\lambda(e^t)/\dim V(\lambda) - P_\nu(e^t)/\dim V(\nu)$.
Write $\Sigma(\lambda) := \sum_{\alpha \in \Phi^+} g_\alpha(\lambda)$, $Q_{\mathrm{tot}}(\lambda) := \sum_{\alpha \in \Phi^+} g_\alpha(\lambda)^2$, and $D_P(\lambda) := \prod_{\alpha \in \Phi^+} \ell_\alpha(\lambda)$, so $\dim V(\lambda) = D_P(\lambda)/D_P(0)$, with $\widetilde{\Sigma}(\lambda)$ and $\widetilde{Q}_{\mathrm{tot}}(\lambda)$ for $\tilde{g}_\alpha$.

For the chosen specialization $P$, two weights yield identical centered specializations $P_\lambda \equiv P_\nu$ if and only if their positive root height multisets coincide, namely $G(\lambda) = G(\nu)$ for $\chi^{\mathrm{pr}}$ or $\widetilde{G}(\lambda) = \widetilde{G}(\nu)$ for $\dim_q$.
For integer heights this follows from Paget and Wildon~\cite[Lemma~3.2, Corollary~3.3, and Theorem~3.4(d,i), pp.~38--39]{PagetWildon2021}: in $\mathbb{C}[q]$, $\prod_{g \in X}(q^g - 1) = \prod_{h \in Y}(q^h - 1)$ if and only if $X = Y$, and dividing out the common trivial denominator yields equality of centered principal specializations $q^{-(n-1)|\lambda|/2} s_\lambda(1, q, \dots, q^{n-1})$ if and only if $\Delta_{n-1}(\lambda) = G(\lambda)$ coincides (\S11.1, p.~62), noting that uncentered Schur polynomials also carry the degree factor $q^{\frac{n-1}{2}|\lambda|}$ of~\eqref{eq:schur_qdim}.
For arbitrary positive real multisets, uniqueness follows by iteratively extracting the smallest exponent $e^{-g_{\min} t}$ from $\prod_{g}(1 - e^{-gt})$ as $t \to \infty$.

For any real-analytic comparison function $F$ defined near a point $a$ and not identically zero, define its \emph{one-sided signs} $s_\pm(F, a) := \lim_{h \downarrow 0} \sgn F(a \pm h)$, and when $F$ is defined on $(0, \infty)$ with a definite eventual sign, write $s_\infty(F) := \lim_{t \to \infty} \sgn F(t)$ alongside the right endpoint sign $s_+(F, 0) := \lim_{t \downarrow 0} \sgn F(t)$.
A zero $a > 0$ is a \emph{crossing} if $s_-(F, a) s_+(F, a) < 0$, an \emph{upcrossing} if $(s_-, s_+) = (-, +)$, and a \emph{downcrossing} if $(s_-, s_+) = (+, -)$.
If $F(a + h) = c h^m + O(h^{m+1})$ with $c \neq 0$ and $m = \ord_{t=a} F \ge 1$, then $(s_-, s_+) = ((-1)^m \sgn c,\, \sgn c)$, so $a$ is a crossing if and only if $m$ is odd, and a \emph{simple} crossing when $m = 1$.
When counting zeros on an interval $I \subset (0, \infty)$, we write $Z_I^*(F)$ for zeros counted with multiplicity and $Z_{\mathrm{cross}}(F)$ for distinct crossings.
\end{definition}

To anchor the contrast between full orthant Schur majorization~\cite{CuttlerGreeneSkandera2011,Sra2016} and the one-dimensional principal ray, we recall a classical consequence of Rado's permutohedron theorem~\cite[Ch.~2]{MarshallOlkinArnold2011}: partition dominance is already characterized by eventual asymptotic dominance, in the sense of orders of infinity~\cite{duBoisReymond1875,Hardy1910}, across all strictly decreasing exponential rays.

\begin{proposition}[Directional Schur dominance, classical~\cite{MarshallOlkinArnold2011}]\label{prop:schur_directional}
Let $\lambda, \mu$ be partitions of the same size $|\lambda| = |\mu|$ with at most $n$ parts.
\begin{enumerate}[label=(\roman*), leftmargin=1.8em]
  \item $\lambda$ dominates $\mu$, written $\lambda \succeq \mu$ and meaning $\sum_{i=1}^k \lambda_i \ge \sum_{i=1}^k \mu_i$ for all $1 \le k \le n$, if and only if for every strictly decreasing vector $h = (h_1 > h_2 > \dots > h_n)$ there exists $t_0(h) > 0$ such that
  \[
    s_\lambda(e^{t h_1}, \dots, e^{t h_n}) \ge s_\mu(e^{t h_1}, \dots, e^{t h_n}) \qquad \text{for all } t > t_0(h).
  \]

  \item Strict dominance $\lambda \succ \mu$, meaning $\lambda \succeq \mu$ with $\lambda \neq \mu$, holds if and only if the eventual inequality above is strict for every strictly decreasing vector $h$.
\end{enumerate}
\end{proposition}

\begin{proof}
If $\lambda = \mu$, equality holds identically for every $h$ and $t$.
Assume $\lambda \neq \mu$.
The Newton polytope of $s_\lambda(x_1, \dots, x_n)$ is the permutohedron $\conv(S_n \cdot \lambda)$, the weight polytope of $V(\lambda)$, and every weight $\gamma \in \conv(S_n \cdot \lambda) \setminus \{\lambda\}$ satisfies $\gamma \cdot h < \lambda \cdot h$ whenever $h_1 > \dots > h_n$.
Since the highest weight $\lambda$ has multiplicity $1$,
\[
  s_\lambda(e^{t h_1}, \dots, e^{t h_n}) = e^{t(\lambda \cdot h)}\bigl(1 + o(1)\bigr) \qquad (t \to \infty).
\]
Thus the eventual sign of $s_\lambda(e^{th}) - s_\mu(e^{th})$ as $t \to \infty$ is $+1$ if $\lambda \cdot h > \mu \cdot h$ and $-1$ if $\lambda \cdot h < \mu \cdot h$.
Setting $\Lambda_k := \sum_{i=1}^k \lambda_i$ and $M_k := \sum_{i=1}^k \mu_i$, the condition $\Lambda_n = M_n$ and Abel summation give
\[
  \lambda \cdot h - \mu \cdot h = \sum_{k=1}^{n-1} (h_k - h_{k+1})(\Lambda_k - M_k).
\]
Since $h_k - h_{k+1} > 0$ for every $k \in \{1, \dots, n - 1\}$, strict dominance $\lambda \succ \mu$ implies $\lambda \cdot h - \mu \cdot h > 0$ for all strictly decreasing $h$.
Conversely, if $\Lambda_{k_0} < M_{k_0}$ for some $k_0$, choosing $h_{k_0} - h_{k_0+1}$ sufficiently large relative to all other consecutive differences yields $\lambda \cdot h - \mu \cdot h < 0$, reversing the eventual sign.
\end{proof}

Combined with~\cite{CuttlerGreeneSkandera2011,Sra2016}, Proposition~\ref{prop:schur_directional} shows that full-orthant positivity of normalized Schur functions is already detected by asymptotic dominance over all rays $h_1 > \dots > h_n$.
For $n = 2$, dominance on $2$-part partitions of equal degree is already total and coincides with principal-ray order.
For every $n \ge 3$, restricting to the single principal ray $h = \rho$ strictly coarsens partition dominance.
This is witnessed explicitly by the equal-degree family $\lambda = ((2n - 1)(n - 1), 1^{n-1})$ versus $\mu = ((2n)^{n-1}, 0)$, which are incomparable in dominance order: reversing the shifted gaps of $\mu$ corresponds to $\mathfrak{sl}_n$ duality, which preserves $G(\mu)$ and $\dim_q V(\mu)$, and after reversal the first shifted gap of $\lambda$ strictly exceeds that of $\mu$ while the remaining $n - 2$ gaps coincide, giving strict global positivity on $q > 1$ for both unnormalized and normalized specializations.

We next determine the universal endpoint asymptotics and palindromic zero parity across all complex semisimple Lie algebras.

\begin{theorem}[Universal endpoint expansions and palindromic Descartes bound]\label{thm:endpoints}
Let $\mathfrak{g}$ be a complex simple Lie algebra with lacing number $r_{\mathfrak{g}} \in \{1, 2, 3\}$, dual Coxeter number $h^\vee(\mathfrak{g})$, Langlands dual Coxeter number $h^\vee(\mathfrak{g}^\vee)$, and short root quadratic Casimir eigenvalue $C_{\mathrm{short}}(\lambda) := (\lambda, \lambda + 2\rho) = (\lambda + \rho, \lambda + \rho) - (\rho, \rho)$.
Parts~(ii) and~(iii) below hold verbatim for every complex semisimple Lie algebra $\mathfrak{g}$, where ``short'' means short within its simple summand.
For every $\lambda \in P_+(\mathfrak{g})$ and $q = e^t > 1$:
\begin{enumerate}[label=(\roman*), leftmargin=1.8em]
  \item \emph{Asymptotics at $q \to 1^+$.}
  \[
    \frac{\dim_{e^t} V(\lambda)}{\dim V(\lambda)} = 1 + \frac{r_{\mathfrak{g}}\,h^\vee(\mathfrak{g})}{24}\,C_{\mathrm{short}}(\lambda)\,t^2 + O(t^4), \qquad
    \frac{\chi_\lambda^{\mathrm{pr}}(e^t)}{\dim V(\lambda)} = 1 + \frac{h^\vee(\mathfrak{g}^\vee)}{24}\,C_{\mathrm{short}}(\lambda)\,t^2 + O(t^4).
  \]
  More generally, for a complex semisimple algebra $\mathfrak{g} = \bigoplus_{j=1}^s \mathfrak{g}_j$ with $\lambda = (\lambda^{(1)}, \dots, \lambda^{(s)})$, the $t^2$ coefficients sum over the simple summands and equal $(\widetilde{Q}_{\mathrm{tot}}(\lambda) - \widetilde{Q}_{\mathrm{tot}}(0))/24$ and $(Q_{\mathrm{tot}}(\lambda) - Q_{\mathrm{tot}}(0))/24$, respectively.

  \item \emph{Asymptotics at $q \to \infty$.}
  \[
    \chi_\lambda^{\mathrm{pr}}(q) = q^{\langle \lambda, \rho^\vee \rangle}\bigl(1 + \mathsf{n}(\lambda) q^{-1} + O(q^{-2})\bigr), \qquad
    \dim_q V(\lambda) = q^{(\lambda, \rho)}\bigl(1 + \mathsf{n}_{\mathrm{short}}(\lambda) q^{-1} + O(q^{-2})\bigr),
  \]
  where $\mathsf{n}(\lambda) := \#\{i : \langle \lambda, \alpha_i^\vee \rangle > 0\}$ and $\mathsf{n}_{\mathrm{short}}(\lambda) := \#\{i : \alpha_i\text{ short and }\langle \lambda, \alpha_i^\vee \rangle > 0\}$.

  \item \emph{Palindromicity and Descartes parity bound.} Both $\chi_\lambda^{\mathrm{pr}}(q)$ and $\dim_q V(\lambda)$ are invariant under $q \leftrightarrow q^{-1}$ and are Laurent polynomials in $s = q^{1/2}$ with nonnegative integer coefficients.
  Fix $P \in \{\chi^{\mathrm{pr}}, \dim_q\}$ and let $\mathcal{L}(s) := s^M(P_\lambda(s^2) - P_\nu(s^2)) \in \mathbb{Z}[s]$ be any nonzero difference with minimal $M \ge 0$ so $\mathcal{L}(0) \neq 0$, coefficient sign variation count $V$, and vanishing order $k := \ord_{s=1} \mathcal{L}(s)$.
  Then
  \[
    Z_{(1, \infty)}^*(\mathcal{L}) \le \frac{V - k}{2},
  \]
  and $Z_{(1, \infty)}^*(\mathcal{L})$ is odd if and only if the eventual signs as $q \to 1^+$ and $q \to \infty$ disagree.
\end{enumerate}
\end{theorem}

\begin{proof}
(i) Expanding $\frac{\sinh(at/2)}{\sinh(bt/2)} = \frac{a}{b}\bigl(1 + \frac{a^2 - b^2}{24}t^2 + O(t^4)\bigr)$ and multiplying over $\alpha \in \Phi^+$ gives
\[
  \frac{\dim_{e^t} V(\lambda)}{\dim V(\lambda)} = 1 + \frac{t^2}{24} \sum_{\alpha \in \Phi^+} \bigl[(\lambda + \rho, \alpha)^2 - (\rho, \alpha)^2\bigr] + O(t^4),
\]
and analogously with $\langle \lambda + \rho, \alpha^\vee \rangle^2 - \langle \rho, \alpha^\vee \rangle^2$ for $\chi_\lambda^{\mathrm{pr}}$.
For simple $\mathfrak{g}$, the Weyl group $W$ acts irreducibly on $\mathfrak{h}^*$, so every $W$-invariant quadratic form on $\mathfrak{h}^*$ is a scalar multiple of $(x, x)$.
Let $(\cdot, \cdot)_{\mathrm{long}} := r_{\mathfrak{g}}^{-1}(\cdot, \cdot)$ be the long-root normalization in which the highest root $\theta$ satisfies $(\theta, \theta)_{\mathrm{long}} = 2$.
Evaluating the Killing form $\operatorname{tr}(\ad(h)^2) = 2\sum_{\alpha \in \Phi^+} \alpha(h)^2 = 2 h^\vee(\mathfrak{g}) (h, h)_{\mathrm{long}}$ yields $\sum_{\alpha \in \Phi^+} (x, \alpha)_{\mathrm{long}}^2 = h^\vee(\mathfrak{g})(x, x)_{\mathrm{long}}$.
Rescaling by $(\cdot, \cdot) = r_{\mathfrak{g}}(\cdot, \cdot)_{\mathrm{long}}$ multiplies the left-hand side by $r_{\mathfrak{g}}^2$ and the right-hand side by $r_{\mathfrak{g}}$, giving $\sum_{\alpha \in \Phi^+} (x, \alpha)^2 = r_{\mathfrak{g}} h^\vee(\mathfrak{g})(x, x)$.
For the coroot sum, short roots satisfy $\alpha^\vee = \alpha$, so $(\cdot, \cdot)$ is precisely the long-root normalization of the dual root system $\Phi^\vee$; applying the same Killing-form identity to $\Phi^\vee$ gives $\sum_{\alpha \in \Phi^+} \langle x, \alpha^\vee \rangle^2 = h^\vee(\mathfrak{g}^\vee)(x, x)$.
Subtracting $x = \rho$ from $x = \lambda + \rho$ proves the simple formulas, and multiplicative factorization across simple summands gives the semisimple statement.

(ii) Write $\frac{\sinh(at/2)}{\sinh(bt/2)} = q^{(a-b)/2}(1 + q^{-b} - q^{-a} + O(q^{-2}))$ for integers $a \ge b \ge 1$.
For $\chi_\lambda^{\mathrm{pr}}$, $b_\alpha = \langle \rho, \alpha^\vee \rangle = 1$ precisely for simple roots $\alpha \in \Delta$, and $a_{\alpha_i} \ge 2$ iff $\langle \lambda, \alpha_i^\vee \rangle > 0$; summing exponents gives $\langle \lambda, \rho^\vee \rangle$ and collecting $q^{-1}$ terms gives $\mathsf{n}(\lambda)$.
For $\dim_q V(\lambda)$, $\tilde{b}_\alpha = d_\alpha \langle \rho, \alpha^\vee \rangle = 1$ precisely for short simple roots $\alpha \in \Delta$, giving exponent $(\lambda, \rho)$ and subleading coefficient $\mathsf{n}_{\mathrm{short}}(\lambda)$.

(iii) Each factor $\sinh(at/2)/\sinh(bt/2)$ is even in $t$, hence invariant under $s \leftrightarrow s^{-1}$.
By the Weyl character formula, $\chi_\lambda^{\mathrm{pr}}(s^2)$ and $\dim_{s^2} V(\lambda)$ are sums over weights of $V(\lambda)$ with positive multiplicities, hence palindromic Laurent polynomials in $s$ with nonnegative integer coefficients.
Therefore $\mathcal{L}(s)$ is palindromic: roots $s > 1$ pair bijectively with roots $s^{-1} \in (0, 1)$ of identical multiplicity, alongside the root of multiplicity $k$ at $s = 1$.
Descartes' rule of signs on $(0, \infty)$ gives $2 Z_{(1, \infty)}^*(\mathcal{L}) + k \le V$, and real-analyticity fixes the parity of $Z_{(1, \infty)}^*(\mathcal{L})$ by the endpoint signs as $s \to 1^+$ and $s \to \infty$.
\end{proof}

Finally, we record the elementary scaling lemma used throughout Sections~\ref{sec:classification}--\ref{sec:homometric} to lift primitive integer gap witnesses to Schur partitions of equal degree.

\begin{lemma}[Gap scaling and equal-degree Schur lifts]\label{lem:gap_scaling}
Let $\mathbf{x}, \mathbf{y} \in \mathbb{Z}_{\ge 1}^{n-1}$ be shifted simple root gap vectors in type $A_{n-1}$, for $\mathfrak{sl}_n$, and let $\kappa \in \mathbb{Z}_{\ge 1}$.
\begin{enumerate}[label=(\roman*), leftmargin=1.8em]
  \item Replacing $(\mathbf{x}, \mathbf{y})$ by $(\kappa\mathbf{x}, \kappa\mathbf{y})$ rescales the argument of both logarithmic ratios by $t \mapsto \kappa t$, i.e., $\Delta_{\kappa\mathbf{x}, \kappa\mathbf{y}}(t) = \Delta_{\mathbf{x}, \mathbf{y}}(\kappa t)$ and $R_{\kappa\mathbf{x}, \kappa\mathbf{y}}(t/\kappa) = R_{\mathbf{x}, \mathbf{y}}(t)$ for all $t > 0$.
  In particular, a point $t_* > 0$ is a zero of multiplicity $k$ for $(\mathbf{x}, \mathbf{y})$ if and only if $t_*/\kappa$ is a zero of multiplicity $k$ for $(\kappa\mathbf{x}, \kappa\mathbf{y})$.

  \item Let $\lambda^{(0)}(\mathbf{x})$ be the canonical partition with $\lambda^{(0)}_n = 0$ determined by $\mathbf{x}$, namely $\lambda^{(0)}_i = \sum_{j=i}^{n-1} (x_j - 1)$, and set $d := |\lambda^{(0)}(\mathbf{x})| - |\lambda^{(0)}(\mathbf{y})|$.
  For any integer multiple $\kappa$ of $\kappa_{\min} := n/\gcd(n, d)$, in particular $\kappa = 1$ when $n \mid d$ and always $\kappa = n$, we have $|\lambda^{(0)}(\kappa\mathbf{x})| \equiv |\lambda^{(0)}(\kappa\mathbf{y})| \pmod{n}$, so adding a common determinant column $(c^n)$ to the smaller partition yields partitions of equal degree $|\lambda| = |\mu|$ whose principal Schur ratios satisfy $R_{\mathrm{lift}}(t/\kappa) = R_{\mathbf{x}, \mathbf{y}}(t)$ for all $t > 0$.
\end{enumerate}
\end{lemma}

\begin{proof}
(i) Every positive-root height is linear in $\mathbf{x}$, so $g_\alpha(\kappa\mathbf{x}) = \kappa g_\alpha(\mathbf{x})$.
Thus $\sinh(\frac{t}{2} g_\alpha(\kappa\mathbf{x})) = \sinh(\frac{\kappa t}{2} g_\alpha(\mathbf{x}))$ and $\Phi_0(g_\alpha(\kappa\mathbf{x}) t) = \Phi_0(g_\alpha(\mathbf{x}) \kappa t)$, giving $\Delta_{\kappa\mathbf{x}, \kappa\mathbf{y}}(t) = \Delta_{\mathbf{x}, \mathbf{y}}(\kappa t)$ and dividing every positive root location by $\kappa$ while preserving multiplicities.

(ii) Adding $(c^n)$ to a partition adds $nc$ to its size and leaves all shifted gaps $x_i = \lambda_i - \lambda_{i+1} + 1$ unchanged; by~\eqref{eq:schur_qdim}, when $|\lambda| = |\mu|$ the prefactor $q^{\frac{n-1}{2}|\lambda|}$ cancels identically.
Moreover, $|\lambda^{(0)}(\mathbf{x})| = \sum_{j=1}^{n-1} j(x_j - 1) = \sum_{j=1}^{n-1} j x_j - \binom{n}{2}$, so $|\lambda^{(0)}(\kappa\mathbf{x})| - |\lambda^{(0)}(\kappa\mathbf{y})| = \kappa d$, which is divisible by $n$ if and only if $\kappa_{\min} = n/\gcd(n, d)$ divides $\kappa$.
\end{proof}

\noindent\textbf{Summary of recurring notation.} For convenience, we collect the primary symbols used across Sections~\ref{sec:prelim}--\ref{sec:homometric}:
\begin{center}
\footnotesize
\setlength{\tabcolsep}{3.5pt}
\begin{tabular}{@{}ll@{}}
\toprule
Symbol & Meaning \\
\midrule
$q = e^t > 1$, $x = 2\cosh(t/2) - 2$ & Principal-ray parameter ($t > 0$) and Chebyshev variable ($x > 0$) \\
$\mathbf{x}(\lambda) \in \mathbb{Z}_{\ge 1}^r$ & Shifted simple-coroot coordinate (or shifted gap) vector \\
$\chi_\lambda^{\mathrm{pr}}(q)$, $\dim_q V(\lambda)$ & Kac principal specialization along $\rho^\vee$ and $U_q(\mathfrak{g})$ quantum dimension along $h_\rho$ \\
$G(\lambda)$, $\widetilde{G}(\lambda)$ & Positive root height multisets $\{g_\alpha(\lambda)\}$ and $\{\tilde{g}_\alpha(\lambda) = d_\alpha g_\alpha(\lambda)\}$ \\
$\Sigma, Q_{\mathrm{tot}}, D_P(\lambda)$ & $\sum g_\alpha$ and $\sum g_\alpha^2$ (with tildes for $\tilde{g}_\alpha$), and height product $\prod \ell_\alpha$ \\
$S, Q, D$ (\S\ref{sec:rank2_sl}) & Rank-$2$ invariants: $S = a + b$, $Q = \frac{1}{2}Q_{\mathrm{tot}}$ in $A_2$ ($Q_{\mathrm{tot}}$ in $A_1 \times A_1$), $D = D_P$ \\
$\Delta_{\mathrm{unnorm}}, \Delta_{\mathrm{norm}}, \Runnorm, \Rnorm$ & Unnormalized and normalized log-ratios and character ratios \\
$\Phi_0(u), \psi(u), \phi(u)$ & $\log(\sinh(u/2)/(u/2))$, elasticity $u\Phi_0'(u)$, and $\psi(\sqrt{u})$ \\
$t^*, t_*, t_{\min}, \mathcal{K}(t, v)$ (\S\ref{sec:rank2_sl}) & Unique unnorm./norm.\ crossings, interior minimum, and kernel $-\phi''(t^2 v)$ \\
$N_G(y)$, $\Psi(G_1, G_2)(u)$ & Floor-counting function $\sum_{g \in G} \lfloor g/y \rfloor$ and difference $N_{G_1}(\sqrt{u}) - N_{G_2}(\sqrt{u})$ \\
$\mathsf{n}(\lambda), \mathsf{n}_{\mathrm{short}}(\lambda), \mathsf{Q}, \mathsf{Q}^\vee$ & Nonzero Dynkin-label counts (Thm.~\ref{thm:endpoints}(ii)), root/coroot lattices \\
$\Cwsub, \Csq, \Cfloor, \Cesym$ & Weak submaj., squared supermaj., Landau floor, and Sra $e_k$ positivity criteria \\
$M_{\mathrm{hom}}, K, C_{\max}^{\mathrm{un/norm}}(A_{n-1})$ & Homometric incidence matrix, its rank $K$, and max $\mathrm{SU}(n)$ crossings \\
\bottomrule
\end{tabular}
\end{center}

\section{Floor-counting integral identity and the equal-sum obstruction}\label{sec:stieltjes}

To connect Landau's floor sum criterion~\cite{Landau1900,Bober2009} to normalized quantum dimension comparisons across all Lie types, we express $\Delta_{\mathrm{norm}}(t)$ and its derivative as Cauchy--Stieltjes integrals~\cite{Widder1941} of a floor-counting step function.
For any finite positive multiset $G \subset (0, \infty)$, define the locally finite-jump floor-counting function
\[
  N_G(y) := \sum_{g \in G} \left\lfloor \frac{g}{y} \right\rfloor \qquad \text{for } y > 0,
\]
which vanishes identically for $y > \max G$.
For a pair of finite positive multisets $(G_1, G_2)$ with $R := \max(G_1 \cup G_2)^2$, set $\Psi(G_1, G_2)(u) := N_{G_1}(\sqrt{u}) - N_{G_2}(\sqrt{u})$ on $(0, R]$.
Recall $\Phi_0(x) = \log\frac{\sinh(x/2)}{x/2}$ and define the elasticity $\psi(x) := x\Phi_0'(x) = \frac{x}{2}\coth(\frac{x}{2}) - 1$.

\begin{proposition}[Weierstrass floor-counting Cauchy--Stieltjes identity]\label{prop:stieltjes_integral}
Let $G_1, G_2 \subset (0, \infty)$ be finite positive real multisets of equal cardinality, in particular positive root height multisets ($G$ or $\widetilde{G}$) of dominant integral weights $\lambda, \nu \in P_+(\mathfrak{g})$ for a complex semisimple Lie algebra $\mathfrak{g}$, with $\Delta_{\mathrm{norm}}(t) := \sum_{g \in G_1} \Phi_0(gt) - \sum_{g \in G_2} \Phi_0(gt)$, $R := \max(G_1 \cup G_2)^2$, and $s := (2\pi/t)^2$.
Then $\Psi(G_1, G_2) \in L^1([0, R], du)$, and for every $t > 0$,
\begin{equation}\label{eq:stieltjes_pair}
  \Delta_{\mathrm{norm}}(t) = \int_0^R \frac{\Psi(G_1, G_2)(u)}{u + s}\,du, \qquad \frac{t^3}{8\pi^2}\,\Delta_{\mathrm{norm}}'(t) = \int_0^R \frac{\Psi(G_1, G_2)(u)}{(u + s)^2}\,du.
\end{equation}
In particular, pointwise floor dominance $N_{G_1}(y) \ge N_{G_2}(y)$ for all $y > 0$ implies both $\Delta_{\mathrm{norm}}(t) \ge 0$ and $\Delta_{\mathrm{norm}}'(t) \ge 0$ for all $t > 0$.
\end{proposition}

\begin{proof}
For any single height $g > 0$, the Weierstrass infinite product for $\sinh(z)/z$ gives
\[
  \Phi_0(gt) = \sum_{k=1}^\infty \log\!\left(1 + \frac{g^2 t^2}{4\pi^2 k^2}\right) = \sum_{k=1}^\infty \log\!\left(1 + \frac{g^2}{k^2 s}\right).
\]
Since $\lfloor g/\sqrt{u} \rfloor = \sum_{k=1}^\infty \mathbf{1}_{(0, g^2/k^2]}(u)$ identically for all $u > 0$, Tonelli's theorem yields
\[
  \int_0^\infty \frac{\lfloor g/\sqrt{u} \rfloor}{u + s}\,du = \sum_{k=1}^\infty \int_0^{g^2/k^2} \frac{du}{u + s} = \sum_{k=1}^\infty \log\!\left(1 + \frac{g^2}{k^2 s}\right) = \Phi_0(gt).
\]
On any compact interval $s \in [s_0, s_1] \subset (0, \infty)$, the integrand derivative is bounded by $g u^{-1/2}(u + s_0)^{-2} \in L^1((0, g^2], du)$.
Differentiating under the integral sign with $ds/dt = -8\pi^2/t^3$ gives $\frac{t^2}{8\pi^2}\psi(gt) = \int_0^\infty \frac{\lfloor g/\sqrt{u} \rfloor}{(u + s)^2}\,du$.
Summing over $G_1$ and subtracting $G_2$ proves~\eqref{eq:stieltjes_pair}, and $0 \le N_{G_i}(\sqrt{u}) \le \Sigma_i u^{-1/2}$ ensures $\Psi(G_1, G_2) \in L^1([0, R], du)$.
\end{proof}

\begin{remark}[Equal-sum breakdown of naive Karlin variation diminution]\label{rem:karlin_equal_sum}
Because the Cauchy kernel $(u + s)^{-1}$ is extended strictly totally positive of infinite order, written $\mathrm{ESTP}_\infty$, on $(0, \infty) \times [0, R]$~\cite[Ch.~3, \S1 and Ch.~5]{Karlin1968}, Karlin's variation-diminishing theorem applied to the finite signed Radon measure $\Psi(G_1, G_2)(u)\,du$ yields $Z_{(0, \infty)}^*(\Delta_{\mathrm{norm}}) \le S^-(N_{G_1} - N_{G_2})$ whenever $\Delta_{\mathrm{norm}} \not\equiv 0$.
Writing $v = 1/y > 0$ and $\lfloor gv \rfloor = gv - \{gv\}$ gives
\[
  N_{G_1}(1/v) - N_{G_2}(1/v) = (\Sigma_1 - \Sigma_2)v - \sum_{j=1}^{|\Phi^+|} \bigl(\{g_{1,j} v\} - \{g_{2,j} v\}\bigr),
\]
whose fractional part sum has magnitude strictly less than $|\Phi^+|$.
Thus $S^-(N_{G_1} - N_{G_2}) < \infty$ whenever $\Sigma_1 \neq \Sigma_2$, because all sign changes are confined to $y \in (|\Sigma_1 - \Sigma_2|/|\Phi^+|, \sqrt{R}]$.
When $\Sigma_1 = \Sigma_2$ with integer heights, however, $v \mapsto N_{G_1}(1/v) - N_{G_2}(1/v)$ is $1$-periodic for $v > 0$, so any sign reversal repeats in every unit interval $(n, n+1]$ and forces $S^-(N_{G_1} - N_{G_2}) = +\infty$.
Example~\ref{ex:sra_contrast} shows that this bound blows up even on globally positive type~$A_2$ pairs; this equal-sum obstruction motivates the transformed elasticity kernel $-\phi''(t^2 v)$ developed in Section~\ref{sec:rank2_sl}.
\end{remark}

\begin{example}[Principal-ray dominance strictly coarsens full-orthant Schur dominance]\label{ex:sra_contrast}
Consider the partitions $\lambda = (5, 1, 1)$ and $\mu = (4, 3, 0)$ of degree $7$ in $\mathrm{SU}(3)$, which are incomparable in dominance order.
Off the principal ray, exact evaluation yields $S_\lambda(10, 9, 1) - S_\mu(10, 9, 1) = -5{,}436{,}613/12 < 0$, consistent with~\cite{Sra2016}.
Along the principal ray, however, their positive root height multisets are $G(\lambda) = \{6, 5, 1\}$ and $G(\mu) = \{6, 4, 2\}$, which satisfy exact majorization $G(\lambda) \succ G(\mu)$ with equal sum $\Sigma_1 = \Sigma_2 = 12$.
Since $\Phi_0''(u) = u^{-2} - (2\sinh(u/2))^{-2} > 0$ for $u > 0$, Karamata's majorization inequality~\cite{MarshallOlkinArnold2011} immediately gives $S_\lambda(1, q, q^2) > S_\mu(1, q, q^2)$ for every $q > 1$.
Meanwhile, $N_{G(\lambda)}(1/(n + 11/50)) - N_{G(\mu)}(1/(n + 11/50)) = +1$ and $N_{G(\lambda)}(1/(n + 11/20)) - N_{G(\mu)}(1/(n + 11/20)) = -1$ for every $n \in \mathbb{Z}_{\ge 0}$, realizing $S^-(N_{G(\lambda)} - N_{G(\mu)}) = +\infty$ despite $Z_{(0, \infty)}^*(\Delta_{\mathrm{norm}}) = 0$.
\end{example}

We conclude this section by analyzing when pointwise floor dominance implies weak submajorization, guided by the first sign change of the truncated M\"obius density $\sum_{d \le t} \mu_{\mathrm{M\ddot{o}b}}(d)/d$ past $t = 5$, where $\mu_{\mathrm{M\ddot{o}b}}$ denotes the classical M\"obius function to avoid confusion with partitions $\mu$.

\begin{lemma}[Floor dominance versus weak submajorization: positive M\"obius kernel and breakdown by $m = 5$]\label{lem:k2_floor}
\mbox{}
\begin{enumerate}[label=(\roman*), leftmargin=1.8em]
  \item \emph{Two-term and type~$A_2$ implication.} For $2$-element positive multisets $\{a_1, a_2\}$ and $\{b_1, b_2\}$ with $a_1 \ge a_2 > 0$ and $b_1 \ge b_2 > 0$, pointwise floor dominance $N_{\{a_1, a_2\}}(y) \ge N_{\{b_1, b_2\}}(y)$ for all $y > 0$ implies weak submajorization $(b_1, b_2) \prec_w (a_1, a_2)$.
  The same implication holds for every pair of type~$A_2$ positive root height multisets $G_j = \{a_j + b_j, a_j, b_j\}$ with $a_j \ge b_j > 0$ for $j \in \{1, 2\}$.

  \item \emph{Positive M\"obius kernel up to $5c$.} For any cardinality $m \ge 1$, any positive real multisets $G_1, G_2$ satisfying $N_{G_1}(y) \ge N_{G_2}(y)$ for all $y > 0$, and any threshold $c > 0$ with $\max(G_1 \cup G_2) \le 5c$,
  \[
    \sum_{g \in G_1} (g - c)_+ \ge \sum_{g \in G_2} (g - c)_+.
  \]
  In particular, writing sorted multisets $h_1 \ge \dots \ge h_m$ for $G_1$ and $k_1 \ge \dots \ge k_m$ for $G_2$, the $j$-th prefix sum obeys $\sum_{i=1}^j h_i \ge \sum_{i=1}^j k_i$ whenever $h_1 \le 5 h_{j+1}$.

  \item \emph{Breakdown by $m = 5$.} On general $5$-element positive integer multisets, floor dominance does not imply weak submajorization: the pair $G_1 = \{180, 75, 50, 30, 30\}$ versus $G_2 = \{150, 90, 60, 36, 1\}$ satisfies $N_{G_1}(y) \ge N_{G_2}(y)$ for all $y > 0$, yet violates weak submajorization at prefix $4$, since $180 + 75 + 50 + 30 = 335 < 336 = 150 + 90 + 60 + 36$.
\end{enumerate}
\end{lemma}

\begin{proof}
(i) For $m = 2$, evaluating at $y = b_1$ yields $\lfloor a_1/b_1 \rfloor + \lfloor a_2/b_1 \rfloor \ge 1 + \lfloor b_2/b_1 \rfloor \ge 1$, so $a_1 \ge b_1$; multiplying by $y$ and letting $y \to 0^+$ yields $a_1 + a_2 \ge b_1 + b_2$.
For type $A_2$ ($S_j := a_j + b_j \le 2 a_j$, $j \in \{1, 2\}$), evaluating at $y = S_2$ gives $S_1 \ge S_2$ and $y \to 0^+$ gives $2S_1 \ge 2S_2$.
If $a_1 < a_2$, then $S_1 \le 2a_1 < 2a_2$ and $b_1 \le a_1 < a_2$, yielding $N_{G_1}(a_2) = \lfloor S_1/a_2 \rfloor \le 1 < 2 \le N_{G_2}(a_2)$, a contradiction; hence $a_1 \ge a_2$ and $S_1 + a_1 \ge S_2 + a_2$.

(ii) Define the piecewise-constant strictly positive weight $w_c(y) := \sum_{d \le y/c} \mu_{\mathrm{M\ddot{o}b}}(d)/d$ on $[c, 5c)$, which takes exact values $1$ on $[c, 2c)$, $\frac{1}{2}$ on $[2c, 3c)$, and $\frac{1}{6}$ on $[3c, 5c)$.
For every real $x \in (0, 5c]$, each upper endpoint $x/n$ already satisfies $x/n \le 5c$, so expanding $\lfloor x/y \rfloor = \sum_{n \ge 1} \mathbf{1}_{y \le x/n}$ and switching the finite sums gives
\[
  \int_c^{5c} \left\lfloor \frac{x}{y} \right\rfloor w_c(y)\,dy
  = \sum_{n, d \ge 1:\; nd \le x/c} \frac{\mu_{\mathrm{M\ddot{o}b}}(d)}{d}\!\left(\frac{x}{n} - dc\right)
  = \sum_{k \le x/c} \left(\frac{x}{k} - c\right) \sum_{d \mid k} \mu_{\mathrm{M\ddot{o}b}}(d)
  = (x - c)_+.
\]
Integrating $N_{G_1}(y) - N_{G_2}(y) \ge 0$ against $w_c(y)\,dy > 0$ on $[c, 5c)$ yields $\sum_{g \in G_1}(g - c)_+ \ge \sum_{g \in G_2}(g - c)_+$.
For any $1 \le j \le m - 1$ with $h_1 \le 5 h_{j+1}$, noting $\max(G_1 \cup G_2) = h_1$ (by $y = k_1$) and setting $c = h_{j+1}$ yields
\[
  \sum_{i=1}^j (h_i - h_{j+1}) = \sum_{i=1}^m (h_i - h_{j+1})_+ \ge \sum_{i=1}^m (k_i - h_{j+1})_+ \ge \sum_{i=1}^j (k_i - h_{j+1}),
\]
giving $\sum_{i=1}^j h_i \ge \sum_{i=1}^j k_i$.

(iii) Right past $5c$, the truncated M\"obius density turns negative ($\sum_{d \le 5} \mu_{\mathrm{M\ddot{o}b}}(d)/d = -30^{-1} < 0$).
Choosing $c = 30$ and balancing the $d = 5$ defect against $d = 6$ produces $G_1 = \{180, 75, 50, 30, 30\}$ ($\Sigma_1 = 365$) and $G_2 = \{150, 90, 60, 36, 1\}$ ($\Sigma_2 = 337$).
Writing $v = \lfloor v \rfloor + \{v\}$, integer-shift periodicity $\lfloor (k + v) g \rfloor = kg + \lfloor vg \rfloor$ together with $\Sigma_1 > \Sigma_2$ reduces global floor dominance $N_{G_1}(1/v) \ge N_{G_2}(1/v)$ over $v > 0$ to the finite breakpoint set $\{0\} \cup \{m/g : g \in G_1 \cup G_2,\; 1 \le m < g\} \subset [0, 1)$, where direct integer checking confirms nonnegativity while the prefix-sum differences are $(30, 15, 5, -1, 28)$.
\end{proof}

Whether $\Cfloor \subseteq \Cwsub$ holds universally on general positive real multisets of cardinalities $m = 3$ and $m = 4$ outside the $h_1 \le 5 h_{j+1}$ positive kernel regime of Part~(ii) is not settled by Part~(ii); Section~\ref{sec:su4} and Appendix~\ref{app:floor_proof} show that the additive structure of type~$A_3$ height multisets forces $\Cfloor \subseteq \Cwsub$ unconditionally at cardinality $6$.

\section{Complete crossing and ratio unimodality theory in types \texorpdfstring{$A_2$}{A2} and \texorpdfstring{$A_1 \times A_1$}{A1 x A1}}\label{sec:rank2_sl}

Throughout this section, we parameterize irreducible representations of $\mathrm{SU}(3)$, as well as continuously generalized positive triples in type $A_2$, by sorted real shifted simple root gaps $a \ge b > 0$, with positive root height multiset $\{a, b, S\}$ and invariants
\[
  S := a + b, \qquad Q := a^2 + ab + b^2 = \frac{1}{2}Q_{\mathrm{tot}} = \frac{1}{2}(a^2 + b^2 + S^2), \qquad D := abS.
\]
Here we index $\mathrm{SU}(3)$ weights by their Dynkin labels $(\lambda_1, \lambda_2) \in \mathbb{Z}_{\ge 0}^2$ rather than $3$-part partitions, and write $C(\lambda) := C_{\mathrm{short}}(\lambda)$ in simply laced type $A_2$.
With this convention, $a = \max(\lambda_1 + 1, \lambda_2 + 1)$, $b = \min(\lambda_1 + 1, \lambda_2 + 1)$, $\dim V(\lambda) = D/2$, $S = (\lambda, \rho) + 2 = \langle \lambda, \rho^\vee \rangle + 2$, and $Q = \frac{3}{2} C(\lambda) + 3$.
Dualizing $(\lambda_1, \lambda_2) \mapsto (\lambda_2, \lambda_1)$ leaves $(a, b)$ and $\dim_q V(\lambda)$ unchanged; two weights have identical specializations if and only if their sorted pairs $(a, b)$ coincide, equivalently $(S, Q)$ coincide.

\begin{lemma}[Exact $A_2$ Weierstrass factorization and vanishing of order six under equal Casimirs]\label{lem:a2_weierstrass}
For all real $a \ge b > 0$ and $z \in \mathbb{R}$,
\begin{equation}\label{eq:a2_weierstrass_poly}
  (1 + a^2 z)(1 + b^2 z)\bigl(1 + (a + b)^2 z\bigr) = (1 + Qz)^2 + D^2 z^3 =: W_{Q, D}(z).
\end{equation}
Consequently, $a^4 + b^4 + (a + b)^4 = 2Q^2$, $a^6 + b^6 + (a + b)^6 = 2Q^3 + 3D^2$, and for all $t > 0$,
\[
  \frac{\dim_{e^t} V(a, b)}{\dim V(a, b)} = \prod_{k=1}^\infty \frac{\bigl(1 + \frac{Q t^2}{4\pi^2 k^2}\bigr)^2 + \frac{D^2 t^6}{64\pi^6 k^6}}{\bigl(1 + \frac{3 t^2}{4\pi^2 k^2}\bigr)^2 + \frac{t^6}{16\pi^6 k^6}}.
\]
Whenever two distinct pairs $(a_1, b_1) \neq (a_2, b_2)$ satisfy $Q_1 = Q_2$, we automatically have $D_1 \neq D_2$, the $t^2$ and $t^4$ coefficients of $\Delta_{\mathrm{norm}}(t)$ vanish identically, and $\ord_{t=0}\Delta_{\mathrm{norm}} = 6$ with
\[
  \Delta_{\mathrm{norm}}(t) = \frac{D_1^2 - D_2^2}{60480}\,t^6 + O(t^8) \quad \text{as } t \to 0^+, \qquad \sgn(D_1 - D_2) = \sgn(S_1 - S_2) \neq 0.
\]
\end{lemma}

\begin{proof}
Expanding the left-hand side of~\eqref{eq:a2_weierstrass_poly} yields $1 + 2Qz + (a^2 b^2 + (a^2 + b^2)(a + b)^2)z^2 + D^2 z^3$.
Because $a^2 b^2 + (a^2 + b^2)(a^2 + 2ab + b^2) = (a^2 + ab + b^2)^2 = Q^2$, identity~\eqref{eq:a2_weierstrass_poly} follows.
Substituting $z = z_k := t^2/(4\pi^2 k^2)$ into the Weierstrass product for $\prod_{g \in \{a, b, S\}} \frac{\sinh(gt/2)}{gt/2}$ and dividing by the trivial weight $(1, 1)$ ($Q = 3, D = 2$) gives the infinite product.

Comparing coefficients of $z, z^2, z^3$ in $\log W_{Q, D}(z) = \sum_{g \in \{a, b, S\}} \log(1 + g^2 z)$ yields $p_2 = 2Q$, $p_4 = 2Q^2$, and $p_6 = 2Q^3 + 3D^2$ for $p_{2m} := a^{2m} + b^{2m} + S^{2m}$, consistent with the cyclotomic cumulant framework of~\cite{BilleySwanson2024}.
Since $\Phi_0(u) = \frac{u^2}{24} - \frac{u^4}{2880} + \frac{u^6}{181440} + O(u^8)$, summing over $\{a, b, S\}$ gives
\[
  \sum_{g \in \{a, b, S\}} \Phi_0(gt) = \frac{Q}{12}\,t^2 - \frac{Q^2}{1440}\,t^4 + \frac{2Q^3 + 3D^2}{181440}\,t^6 + O(t^8).
\]
When $Q_1 = Q_2$, the $t^2$ and $t^4$ terms cancel identically, leaving $\frac{3(D_1^2 - D_2^2)}{181440} t^6 = \frac{D_1^2 - D_2^2}{60480} t^6$.
Along the ellipse $a^2 + ab + b^2 = Q$ with $a \ge b > 0$, setting $u := ab \in (0, Q/3]$ determines $(a, b)$ uniquely and gives $S = \sqrt{Q + u}$ and $D = u\sqrt{Q + u}$, both strictly increasing in $u$.
Hence $(a_1, b_1) \neq (a_2, b_2)$ forces $u_1 \neq u_2$, giving $D_1 \neq D_2$ and $\sgn(D_1 - D_2) = \sgn(S_1 - S_2) \neq 0$.
\end{proof}

\begin{lemma}[Elasticity convexity and Weierstrass $D^2$-monotonicity]\label{lem:psi_convex}
\mbox{}
\begin{enumerate}[label=(\roman*), leftmargin=1.8em]
  \item The elasticity function $\psi(x) = \frac{x}{2}\coth(\frac{x}{2}) - 1$ satisfies $\psi'(x) > 0$ and $\psi''(x) > 0$ for all $x > 0$.

  \item For $W_{Q, D}(z) = (1 + Qz)^2 + D^2 z^3$ with $z, Q, D > 0$,
  \[
    \frac{\partial}{\partial(D^2)}\!\left(\frac{W'_{Q, D}(z)}{W_{Q, D}(z)}\right) = \frac{z^2(1 + Qz)(3 + Qz)}{\bigl((1 + Qz)^2 + D^2 z^3\bigr)^2} > 0.
  \]
\end{enumerate}
\end{lemma}

\begin{proof}
(i) Direct differentiation gives $\psi'(x) = \frac{e^x(\sinh x - x)}{(e^x - 1)^2} > 0$ and
\[
  \psi''(x) = \frac{e^x\bigl((x - 2)e^x + x + 2\bigr)}{(e^x - 1)^3} > 0 \qquad (x > 0),
\]
because $(x - 2)e^x + x + 2 = \sum_{n=3}^\infty \frac{n - 2}{n!} x^n > 0$ termwise for $x > 0$.

(ii) Differentiating $\frac{W'_{Q,D}(z)}{W_{Q,D}(z)} = \frac{2Q(1+Qz) + 3D^2 z^2}{(1+Qz)^2 + D^2 z^3}$ with respect to $D^2$ gives
\[
  \frac{3z^2 W_{Q,D}(z) - z^3\bigl(2Q(1+Qz) + 3D^2 z^2\bigr)}{W_{Q,D}(z)^2} = \frac{z^2(1+Qz)(3+Qz)}{W_{Q,D}(z)^2} > 0. \qedhere
\]
\end{proof}

The key analytic ingredient behind strict ratio unimodality is an exact sign regularity property of order two for the transformed elasticity kernel.

\begin{lemma}[Strict $\mathrm{SSR}_2$ sign regularity of $-\phi''(t^2 v)$]\label{lem:neg_phi_d2_ssr2}
Define $\phi(u) := \psi(\sqrt{u}) = \frac{\sqrt{u}}{2}\coth(\frac{\sqrt{u}}{2}) - 1$ for $u > 0$, and set $f(u) := -\phi''(u)$.
Then $f(u) > 0$ for all $u > 0$, and its logarithmic elasticity $E_f(u) := u f'(u)/f(u)$ is strictly decreasing for $u > 0$:
\[
  \frac{d}{du}\!\left(u\,\frac{f'(u)}{f(u)}\right) < 0 \qquad \text{for all } u > 0.
\]
Equivalently, the multiplicative kernel $\mathcal{K}(t, v) := -\phi''(t^2 v)$, invariant under the anisotropic scaling $(t, v) \mapsto (\lambda t, \lambda^{-2} v)$, is strictly sign regular of order $2$, written $\mathrm{SSR}_2$, with signature $\varepsilon_1 = +1$ and $\varepsilon_2 = -1$: we have $\mathcal{K}(t, v) > 0$, $\partial_t \partial_v \log \mathcal{K}(t, v) < 0$, and for every $0 < v_1 < v_2$ the ratio $t \mapsto f(t^2 v_2)/f(t^2 v_1)$ is strictly decreasing for $t > 0$.
\end{lemma}

\begin{proof}
From $\psi(x) = \sum_{k=1}^\infty \frac{2x^2}{x^2 + 4\pi^2 k^2}$ we have $\phi(u) = \sum_{k=1}^\infty \frac{2u}{u + 4\pi^2 k^2}$, so termwise differentiation, uniformly convergent on compact subsets of $(0, \infty)$, gives
\[
  \phi'(u) = \sum_{k=1}^\infty \frac{8\pi^2 k^2}{(u + 4\pi^2 k^2)^2} > 0, \qquad f(u) = -\phi''(u) = \sum_{k=1}^\infty \frac{16\pi^2 k^2}{(u + 4\pi^2 k^2)^3} > 0 \qquad \text{for } u > 0.
\]
Write $u = 4x^2$ with $x > 0$ and $E := e^{2x} > 1$, so $u\frac{d}{du} = \frac{x}{2}\frac{d}{dx}$ and $\phi(4x^2) = x\frac{E+1}{E-1} - 1$.
Applying $\frac{d}{du} = \frac{1}{8x}\frac{d}{dx}$ twice yields
\[
  64 f(4x^2) = \frac{(E + 1)(E - 1)^2 + 4x E(E - 1) - 8x^2 E(E + 1)}{x^3 (E - 1)^3} = \frac{B(x)}{x^3 \sinh^3(x)} =: \tilde{f}(x),
\]
where $B(x) := \cosh(x)\sinh^2(x) + x\sinh(x) - 2x^2\cosh(x) > 0$ for all $x > 0$ since $f(4x^2) > 0$.
Note that $(E + 1)(E - 1)^2 + 4xE(E - 1) - 8x^2 E(E + 1) = 8 e^{3x} B(x)$ and $(E - 1)^2 = 4 e^{2x}\sinh^2(x)$.
Since $u\frac{d}{du}\bigl(u\frac{f'(u)}{f(u)}\bigr) = \frac{x}{4}\frac{d}{dx}\bigl(x\frac{\tilde{f}'(x)}{\tilde{f}(x)}\bigr)$, it suffices to show $\frac{d}{dx}\bigl(x\frac{\tilde{f}'(x)}{\tilde{f}(x)}\bigr) < 0$ for all $x > 0$.

Although $\phi''(u)$ has poles at $u = -4\pi^2 k^2$, differentiating $\log\tilde{f}(x) = \log B(x) - 3\log x - 3\log\sinh x$ gives
\[
  \frac{d}{dx}\!\left(x\,\frac{\tilde{f}'(x)}{\tilde{f}(x)}\right)
  = \frac{B B' + x B B'' - x (B')^2}{B^2} + \frac{3\bigl(x - \sinh x \cosh x\bigr)}{\sinh^2 x}
  = -\frac{x\,\mathcal{H}(x)}{16\sinh^2(x)\,B(x)^2},
\]
where clearing the positive hyperbolic denominator $16\sinh^2(x)\,B(x)^2 > 0$, after cancelling the common factor $16 E^4$ in $E = e^{2x}$, yields the \emph{entire} even numerator $\mathcal{H}(x)$ defined by
\begin{equation}\label{eq:Hx_from_B}
  -x\,\mathcal{H}(x) = 16\sinh^2(x)\bigl(B B' + x B B'' - x (B')^2\bigr) + 48\bigl(x - \sinh x \cosh x\bigr) B^2.
\end{equation}
Expanding the right-hand side of~\eqref{eq:Hx_from_B} into hyperbolic harmonics produces the explicit seven-term formula
\begin{align*}
  \mathcal{H}(x) &= (4x^2 + 6)\cosh(6x) - 12x\sinh(6x) + (16x^2 - 12)\cosh(4x) + 16x^3\sinh(4x) \\
       &\quad - (128x^4 + 100x^2 + 6)\cosh(2x) + (160x^3 + 36x)\sinh(2x) - 64x^4 + 80x^2 + 12.
\end{align*}
Since $\tilde{f}(x) = 64 f(4x^2)$ is even and positive at $x = 0$ with $\tilde{f}(0) = 64\sum_{k=1}^\infty 16\pi^2 k^2/(4\pi^2 k^2)^3 = \frac{16}{\pi^4}\zeta(4) = \frac{8}{45}$, we have $B(x) = x^3\sinh^3(x)\,\tilde{f}(x) = \frac{8}{45}x^6 + O(x^8)$, so $16\sinh^2(x)\,B(x)^2$ vanishes to exact order $14$ at $x = 0$.
Meanwhile, evenness and positivity of $\tilde{f}$ at $0$ give $\tilde{f}'(x)/\tilde{f}(x) = O(x)$ and hence $\frac{d}{dx}(x\tilde{f}'(x)/\tilde{f}(x)) = O(x)$, forcing $x\,\mathcal{H}(x) = O(x^{15})$ and therefore $c_0 = c_2 = \dots = c_{12} = 0$ a priori in $\mathcal{H}(x) = \sum_{m=0}^\infty \frac{c_{2m}}{(2m)!} x^{2m}$.

For every even integer $k = 2m \ge 14$, expanding each hyperbolic term yields the closed-form coefficient
\[
  c_k = \frac{k^2 - 19k + 54}{9}\,6^k + \frac{k^3 + k^2 - 2k - 48}{4}\,4^k - (8k^4 - 68k^3 + 173k^2 - 131k + 6)\,2^k.
\]
Direct arithmetic gives $c_{14} = 50{,}381{,}979{,}648 > 0$ and $c_{16} = 6{,}448{,}893{,}394{,}944 > 0$.
For every even $k \ge 18$:
\begin{itemize}[leftmargin=1.5em]
  \item $k^2 - 19k + 54 = (k - 18)(k - 1) + 36 \ge 36 > 0$, so the $6^k$ term is strictly positive;
  \item $k^3 + k^2 - 2k - 48 = k^3 + (k - 8)(k + 6) > k^3$, so the $4^k$ term exceeds $\frac{1}{4}k^3 4^k$;
  \item $68k^3 - 173k^2 + 131k - 6 = k\bigl(68(k-3)^2 + 235(k-3) + 224\bigr) - 6 > 0$, so the subtracted $2^k$ term is strictly less than $8 k^4 2^k$.
\end{itemize}
Since $2^k > 32k$ for all $k \ge 9$ (checked at $k = 9$ where $512 > 288$ and inductively because incrementing $k$ doubles $2^k$ while multiplying $32k$ by $(k+1)/k \le 10/9$), we obtain $\frac{1}{4}k^3 4^k > 8k^4 2^k$ and thus $c_k > 0$ for all even $k \ge 14$.
Therefore $\mathcal{H}(x) > 0$ for all $x > 0$, proving $E_f'(u) < 0$ on $(0, \infty)$ and $\frac{t}{2}\frac{d}{dt}\log\frac{f(t^2 v_2)}{f(t^2 v_1)} = E_f(t^2 v_2) - E_f(t^2 v_1) < 0$ for $0 < v_1 < v_2$.
\end{proof}

\begin{figure}[htbp]
\centering
\includegraphics[width=\textwidth]{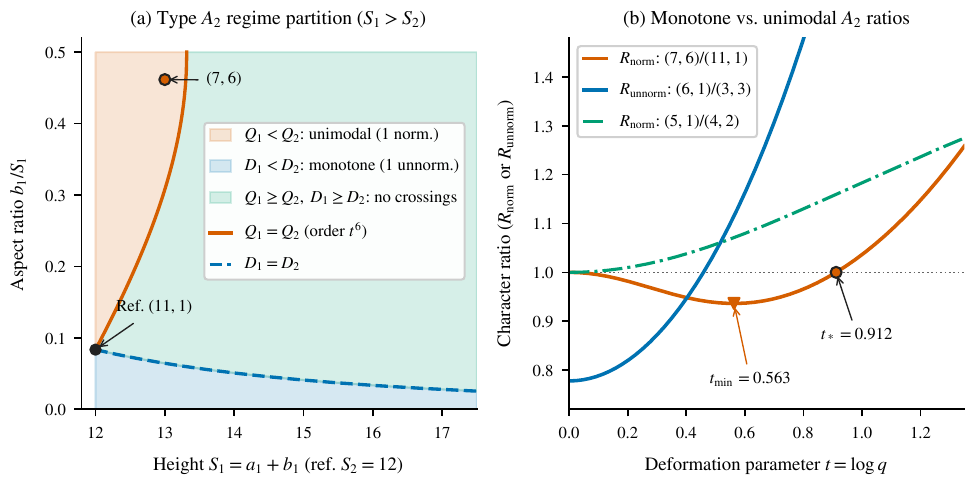}
\caption{Type $A_2$ crossing phase diagram and strict ratio unimodality from Theorems~\ref{thm:a2_unnorm} and~\ref{thm:a2_norm_unimodal}. Panel~(a): exact partition of the half-plane $S_1 > S_2$ relative to reference $(a_2, b_2) = (11, 1)$ by the equal-Casimir curve $Q_1 = Q_2$, where vanishing has order six, and the equal-dimension curve $D_1 = D_2$. Panel~(b): three representative curves illustrating the dichotomy, namely the strictly unimodal normalized ratio $\Rnorm$ for $(7, 6)$ versus $(11, 1)$ attaining its unique interior minimum at $t_{\min} \approx \ATwoUnimodalTMin$ with $\Runnorm(t_{\min}) \approx \ATwoUnimodalRMin \in (1, 91/22)$ and $\Rnorm(t_{\min}) \approx \ATwoUnimodalRNormMin \in (22/91, 1)$ before its unique upcrossing at $t_* \approx \ATwoUnimodalTCross$; the strictly monotone unnormalized ratio $\Runnorm$ for $(6, 1)$ versus $(3, 3)$, crossing once at $t^* > 0$; and the globally positive strictly monotone normalized ratio $\Rnorm > 1$ for $(5, 1)$ versus $(4, 2)$ from Example~\ref{ex:sra_contrast}.}
\label{fig:a2_phase}
\end{figure}

We now establish the complete unnormalized and normalized crossing laws in type $A_2$, writing $t^*$ for a unique unnormalized crossing and $t_*$ for a unique normalized crossing throughout this section (and Figure~\ref{fig:a2_phase}).

\begin{theorem}[Complete unnormalized single crossing law in type $A_2$]\label{thm:a2_unnorm}
Let $a_1 \ge b_1 > 0$ and $a_2 \ge b_2 > 0$ be distinct real shifted gaps in type $A_2$, so $(a_1, b_1) \neq (a_2, b_2)$, ordered so that $S_1 \ge S_2$.
Set $P_{a, b}(t) := \sinh(at/2)\sinh(bt/2)\sinh((a + b)t/2)$ for $t > 0$.
\begin{enumerate}[label=(\roman*), leftmargin=1.8em]
  \item If $S_1 = S_2$ and $b_1 > b_2$, then $P_{a_1, b_1}(t) > P_{a_2, b_2}(t)$ for all $t > 0$ with no crossings; if $S_1 = S_2$ and $b_1 < b_2$, then $P_{a_1, b_1}(t) < P_{a_2, b_2}(t)$ for all $t > 0$, again with no crossings.

  \item If $S_1 > S_2$ and $D_1 \ge D_2$, including the classical dimension tie $D_1 = D_2$, then $P_{a_1, b_1}(t) > P_{a_2, b_2}(t)$ for all $t > 0$, with no crossings.

  \item If $S_1 > S_2$ and $D_1 < D_2$, then $P_{a_1, b_1}(t) - P_{a_2, b_2}(t)$ has exactly one zero $t^* > 0$, and this zero is a simple upcrossing.
\end{enumerate}
Reversing the pair $(1, 2)$ in Case~(iii) yields a unique simple downcrossing.
In particular, for every pair of irreducible representations of $\mathrm{SU}(3)$ with distinct quantum dimensions, $\dim_q V(\lambda) - \dim_q V(\mu)$ has at most one positive zero on $q > 1$, counted with multiplicity.
\end{theorem}

\begin{proof}
Rescaling $t \mapsto 2t$, consider $\widetilde{P}_{a, b}(t) := 4\sinh(at)\sinh(bt)\sinh((a+b)t)$.
By hyperbolic addition identities and two integrations by parts on $[0, S]$,
\[
  \widetilde{P}_{a, b}(t) = \sinh(2St) - \sinh(2at) - \sinh(2bt) = (2t)^2 \int_0^\infty k_{S, b}(u)\,\sinh(2tu)\,du,
\]
where $k_{S, b}(u) := \max(0, \min(u, b, S - u)) = (S - u)_+ - (a - u)_+ - (b - u)_+$ is the symmetric trapezoid of height $b$ supported on $[0, S]$.

If $S_1 = S_2$ and $b_1 > b_2$, or if $S_1 > S_2$ and $b_1 \ge b_2$, then $k_{S_1, b_1}(u) \ge k_{S_2, b_2}(u)$ for all $u \ge 0$ with strict inequality on a nonempty open interval, giving $\widetilde{P}_{a_1, b_1}(t) > \widetilde{P}_{a_2, b_2}(t)$ for all $t > 0$.
When $S_1 = S_2$ and $b_1 < b_2$, swapping the two pairs gives $\widetilde{P}_{a_1, b_1}(t) < \widetilde{P}_{a_2, b_2}(t)$ for all $t > 0$.

In the remaining regime $S_1 > S_2$ and $b_1 < b_2$, put $\kappa(u) := k_{S_1, b_1}(u) - k_{S_2, b_2}(u)$ and $z := S_2 - b_1$.
Since $b_2 \le S_2/2 < S_2 - b_1 < S_1 - b_1$, direct inspection of the two trapezoids shows: $\kappa(u) = 0$ on $[0, b_1]$; $\kappa(u) < 0$ on $(b_1, z)$; $\kappa(u) > 0$ on $(z, S_1)$; and $\kappa(u) = 0$ on $[S_1, \infty)$.
Define for $t > 0$
\[
  \Upsilon(t) := \frac{\widetilde{P}_{a_1, b_1}(t) - \widetilde{P}_{a_2, b_2}(t)}{(2t)^2 \sinh(2tz)} = \int_0^{S_1} \kappa(u)\,\frac{\sinh(2tu)}{\sinh(2tz)}\,du.
\]
Differentiating under the integral sign, justified by compact support of $\kappa$, yields
\[
  \Upsilon'(t) = 2\int_0^{S_1} \kappa(u)\,\frac{\sinh(2tu)}{\sinh(2tz)}\,\frac{2tu\coth(2tu) - 2tz\coth(2tz)}{2t}\,du.
\]
Because $v \mapsto v\coth v$ is strictly increasing on $(0, \infty)$ via $\frac{d}{dv}(v\coth v) = \frac{\sinh(2v) - 2v}{2\sinh^2 v} > 0$, the factor $2tu\coth(2tu) - 2tz\coth(2tz)$ has the exact sign of $u - z$, matching the sign of $\kappa(u)$ everywhere on $(b_1, S_1) \setminus \{z\}$.
Hence $\Upsilon'(t) > 0$ for all $t > 0$.
Since $\lim_{t \to 0^+} \Upsilon(t) = (D_1 - D_2)/(2z)$ and $\lim_{t \to \infty} \Upsilon(t) = +\infty$, we conclude that $\Upsilon(t) > 0$ for all $t > 0$ when $D_1 \ge D_2$, whereas $\Upsilon$ has a unique positive zero $t^*$, necessarily a simple upcrossing, when $D_1 < D_2$.
\end{proof}

By Theorem~\ref{thm:endpoints}(i), the order-$t^2$ coefficient of the unnormalized specialization $\dim_{e^t} V(\lambda)$ in $\mathrm{SU}(3)$ is proportional to $\dim V(\lambda)\,C(\lambda)$.
The next proposition rules out a Casimir overtake at order two whenever both $\dim V(\lambda)$ and $(\lambda, \rho)$ are weakly ordered; this inequality is nontrivial because $\dim V(\lambda) \le \dim V(\nu)$ and $(\lambda, \rho) \le (\nu, \rho)$ still permit $C(\lambda) > C(\nu)$ (for example, whenever $(\lambda, \rho) = (\nu, \rho)$), so the dimension and Casimir factors pull in opposite directions.

\begin{proposition}[$\mathrm{SU}(3)$ algebraic obstruction to Casimir overtake]\label{prop:a2_casimir_obstruction}
For any two irreducible representations $V(\lambda), V(\nu)$ of $\mathrm{SU}(3)$ that are neither identical nor dual, so $\lambda \neq \nu$ and $\lambda \neq \nu^*$, if $\dim V(\lambda) \le \dim V(\nu)$ and $(\lambda, \rho) \le (\nu, \rho)$, then strictly
\[
  \dim V(\lambda)\,C(\lambda) < \dim V(\nu)\,C(\nu).
\]
\end{proposition}

\begin{proof}
Write Dynkin labels $(\lambda_1, \lambda_2)$ and $(\nu_1, \nu_2)$, setting $h(\lambda) := \lambda_1 + \lambda_2 = (\lambda, \rho) \ge 0$, $p(\lambda) := \lambda_1\lambda_2 \in [0, h(\lambda)^2/4]$, and $D(\lambda) := 2\dim V(\lambda) = (h(\lambda) + 2)(p(\lambda) + h(\lambda) + 1) \le (h(\lambda) + 2)^3/4$, and analogously for $\nu$.
Eliminating $p$ from $\frac{3}{2} C = h^2 + 3h - p$ yields
\[
  F(D, h) := 3\dim V \cdot C = D\!\left(h^2 + 4h + 1 - \frac{D}{h + 2}\right).
\]
For $h \ge 1$ and $0 < D \le (h + 2)^3/4$, $\frac{\partial F}{\partial D} \ge \frac{1}{2}h^2 + 2h - 1 > 0$, while $\frac{\partial F}{\partial h} > 0$ for all $h \ge 0, D > 0$.
If $h(\lambda) = h(\nu) = h$, then $h \ge 1$ and non-identity/non-duality forces $p(\lambda) < p(\nu)$ and $D(\lambda) < D(\nu)$, so $F(D(\lambda), h) < F(D(\nu), h)$.
If $h(\lambda) < h(\nu)$, then $h(\nu) \ge 1$ and $F(D(\lambda), h(\lambda)) < F(D(\lambda), h(\nu)) \le F(D(\nu), h(\nu))$.
\end{proof}

\begin{theorem}[Complete $A_2$ normalized equivalence, strict ratio unimodality, and normalized single crossing]\label{thm:a2_norm_unimodal}
Let $a_1 \ge b_1 > 0$ and $a_2 \ge b_2 > 0$ be distinct real shifted gaps in type $A_2$ with $(a_1, b_1) \neq (a_2, b_2)$, or equivalently $(S_1, Q_1) \neq (S_2, Q_2)$.
For $t > 0$, define both the unnormalized ratio and the normalized ratio
\[
  R_{\mathrm{unnorm}}(t) := \frac{P_{a_1, b_1}(t)}{P_{a_2, b_2}(t)}, \qquad R_{\mathrm{norm}}(t) := \exp\bigl(\Delta_{\mathrm{norm}}(t)\bigr) = \frac{D_2}{D_1}\,R_{\mathrm{unnorm}}(t).
\]
\begin{enumerate}[label=(\roman*), leftmargin=1.8em]
  \item \emph{Fourfold equivalence.} The following four conditions are equivalent:
  \begin{enumerate}[label=(\alph*), leftmargin=2.0em]
    \item $\Delta_{\mathrm{norm}}(t) > 0$, equivalently $R_{\mathrm{norm}}(t) > 1$, for all $t > 0$;

    \item $\Delta_{\mathrm{norm}}'(t) > 0$ for all $t > 0$, meaning strict monotonicity of $R_{\mathrm{unnorm}}$ and $R_{\mathrm{norm}}$;

    \item $\Delta_{\mathrm{norm}}(t) > 0$ near both endpoints $t \to 0^+$ and $t \to \infty$;

    \item $S_1 \ge S_2$ and $Q_1 \ge Q_2$, with at least one inequality strict.
  \end{enumerate}

  \item \emph{Strict ratio unimodality and normalized single crossing.} Order the pair so that $S_1 \ge S_2$.
  If $S_1 = S_2$ and $Q_1 < Q_2$, then $\Delta_{\mathrm{norm}}'(t) < 0$ for all $t > 0$ by Part~(i) applied to $(2, 1)$.
  If $S_1 > S_2$ and $Q_1 < Q_2$, then:
  \begin{itemize}[leftmargin=1.4em]
    \item the six positive root heights interlace as $0 < b_2 < b_1 \le a_1 < a_2 < S_2 < S_1$, and $D_1 > D_2$;

    \item $\Delta_{\mathrm{norm}}'(t)$ has a unique zero $t_{\min} > 0$, which is simple with $\Delta_{\mathrm{norm}}''(t_{\min}) > 0$;

    \item $R_{\mathrm{unnorm}}(t)$ is strictly unimodal for $t > 0$, decreasing strictly from $D_1/D_2 > 1$ to a minimum value $R_{\mathrm{unnorm}}(t_{\min}) \in (1, D_1/D_2)$ before increasing strictly to $+\infty$; equivalently, $R_{\mathrm{norm}}(t)$ decreases strictly from $1$ to $R_{\mathrm{norm}}(t_{\min}) \in (D_2/D_1, 1)$ before increasing strictly to $+\infty$;

    \item $\Delta_{\mathrm{norm}}(t)$ has a unique positive zero $t_* > t_{\min}$, which is a simple upcrossing.
  \end{itemize}
\end{enumerate}
\end{theorem}

\begin{proof}
\emph{Part (i).} Implications (b) $\Rightarrow$ (a) $\Rightarrow$ (c) follow by integrating $\Delta_{\mathrm{norm}}' > 0$ from $\Delta_{\mathrm{norm}}(0) = 0$.
For (c) $\Rightarrow$ (d), $\Delta_{\mathrm{norm}}(t) = (S_1 - S_2)t - \log(D_1/D_2) + o(1) > 0$ as $t \to \infty$ forces $S_1 \ge S_2$, while $\Delta_{\mathrm{norm}}(t) = \frac{Q_1 - Q_2}{12}t^2 + O(t^4) > 0$ as $t \to 0^+$ by Lemma~\ref{lem:a2_weierstrass} forces $Q_1 \ge Q_2$.

For (d) $\Rightarrow$ (b), recall $t\,\Delta_{\mathrm{norm}}'(t) = \sum_{g \in \{a_1, b_1, S_1\}} \psi(gt) - \sum_{g \in \{a_2, b_2, S_2\}} \psi(gt)$, and split into two exhaustive cases:
\begin{itemize}[leftmargin=1.4em]
  \item \emph{Case 1: $a_1 \ge a_2$.} Since $S_1 \ge S_2$, $S_1 + a_1 \ge S_2 + a_2$, and $S_1 + a_1 + b_1 = 2S_1 \ge 2S_2 = S_2 + a_2 + b_2$, with at least one strict inequality because $(a_1, b_1) \neq (a_2, b_2)$, we have $(S_2, a_2, b_2) \prec_w (S_1, a_1, b_1)$ strictly.
  Because $\psi$ is strictly increasing and strictly convex on $(0, \infty)$ by Lemma~\ref{lem:psi_convex}(i), Karamata's weak submajorization inequality~\cite{MarshallOlkinArnold2011} yields $t\,\Delta_{\mathrm{norm}}'(t) > 0$ for all $t > 0$.

  \item \emph{Case 2: $a_1 < a_2$.} Set $r := \sqrt{Q_1/Q_2} \ge 1$ and $(a_1', b_1') := (a_1/r, b_1/r)$.
  Since $\psi$ is strictly increasing, $\sum_{g \in \{a_1, b_1, S_1\}} \psi(gt) \ge \sum_{g \in \{a_1', b_1', S_1'\}} \psi(gt)$.
  Now $Q(a_1', b_1') = Q_2$ and $a_1' \le a_1 < a_2$.
  On the ellipse $a^2 + ab + b^2 = Q_2$ with $u = ab \in (0, Q_2/3]$, $a = \frac{1}{2}(\sqrt{Q_2 + u} + \sqrt{Q_2 - 3u})$ has derivative $\frac{1}{4}((Q_2 + u)^{-1/2} - 3(Q_2 - 3u)^{-1/2}) < 0$ on $(0, Q_2/3)$, so $a_1' < a_2$ forces $u_1' > u_2$ and $D(a_1', b_1') > D_2$.
  By Lemma~\ref{lem:a2_weierstrass},
  \[
    \Delta_{\mathrm{norm}}'(t) \ge \sum_{k=1}^\infty \frac{t}{2\pi^2 k^2}\left(\frac{W'_{Q_2, D(a_1', b_1')}(z_k)}{W_{Q_2, D(a_1', b_1')}(z_k)} - \frac{W'_{Q_2, D_2}(z_k)}{W_{Q_2, D_2}(z_k)}\right) > 0
  \]
  termwise for every $k \ge 1$ by Lemma~\ref{lem:psi_convex}(ii).
\end{itemize}

\emph{Part (ii).} Assume $S_1 > S_2$ and $Q_1 < Q_2$.
If $a_1 \ge a_2$, then $(S_2, a_2, b_2) \prec_w (S_1, a_1, b_1)$ would imply $2Q_1 \ge 2Q_2$, a contradiction; hence $a_1 < a_2$ and $b_1 = S_1 - a_1 > S_2 - a_2 = b_2$, proving $0 < b_2 < b_1 \le a_1 < a_2 < S_2 < S_1$.
Moreover, $S_1^2 - a_1 b_1 = Q_1 < Q_2 = S_2^2 - a_2 b_2$ with $S_1 > S_2$ forces $a_1 b_1 > a_2 b_2$ and $D_1 > D_2$.

Set $\phi(u) := \psi(\sqrt{u})$ and define the continuous piecewise-linear function
\[
  \eta(v) := \sum_{g \in \{a_1, b_1, S_1\}} (g^2 - v)_+ - \sum_{g \in \{a_2, b_2, S_2\}} (g^2 - v)_+ \qquad (v \ge 0).
\]
Then $\eta(0) = 2(Q_1 - Q_2) < 0$, $\eta(v) = 0$ for $v \ge S_1^2$, and in the sense of distributions $\eta'' = \tilde{\sigma} := \delta_{S_1^2} - \delta_{S_2^2} - \delta_{a_2^2} + \delta_{a_1^2} + \delta_{b_1^2} - \delta_{b_2^2}$.
Because $\phi(0) = 0$, $\phi'(u) = O(u^{-1/2}) \to 0$, and $\phi''(u) = O(u^{-3/2})$ as $u \to \infty$, two integrations by parts yield
\[
  t\,\Delta_{\mathrm{norm}}'(t) = \int_0^\infty \phi(t^2 v)\,d\tilde{\sigma}(v) = t^2 \phi'(0) \eta(0) + t^4 \int_0^{S_1^2} \phi''(t^2 v)\,\eta(v)\,dv.
\]
Substituting $\phi'(0) = -\int_0^\infty t^2 \phi''(t^2 v)\,dv$ and dividing by $t^2$ yields the exact integral identity
\begin{equation}\label{eq:a2_ibp}
  \frac{\Delta_{\mathrm{norm}}'(t)}{t} = t^2 \int_0^\infty \bigl(-\phi''(t^2 v)\bigr)\,\mathcal{N}(v)\,dv, \qquad \mathcal{N}(v) := \eta(0) - \eta(v).
\end{equation}
From the interlacing $0 < b_2 < b_1 \le a_1 < a_2 < S_2 < S_1$, direct slope evaluation of $\mathcal{N}(v)$ across each subinterval shows:
\begin{itemize}[leftmargin=1.4em]
  \item $\mathcal{N}(v) \equiv 0$ on $[0, b_2^2]$;

  \item $\mathcal{N}(v) = v - b_2^2 > 0$ on $(b_2^2, b_1^2]$ and $\mathcal{N}(v) \equiv b_1^2 - b_2^2 > 0$ on $[b_1^2, a_1^2]$;

  \item on the open interval $(a_1^2, a_2^2)$, $\mathcal{N}'(v) = -1$ and $\mathcal{N}(a_2^2) = 2(Q_1 - Q_2) - (S_1^2 - S_2^2) < 0$, so $\mathcal{N}$ has a unique sign-change root $w_* := a_1^2 + b_1^2 - b_2^2 \in (a_1^2, a_2^2)$ on $(b_2^2, \infty)$;

  \item on $[a_2^2, \infty)$, $\mathcal{N}(v)$ stays constant at $\mathcal{N}(a_2^2) < 0$ on $[a_2^2, S_2^2]$, increases linearly to $2(Q_1 - Q_2) < 0$ on $[S_2^2, S_1^2]$, and remains constant at $2(Q_1 - Q_2) < 0$ on $[S_1^2, \infty)$.
\end{itemize}
Thus $\mathcal{N}(v) > 0$ on $(b_2^2, w_*)$ and $\mathcal{N}(v) < 0$ on $(w_*, \infty)$.
Writing $f(u) := -\phi''(u) > 0$ and normalizing~\eqref{eq:a2_ibp} by $t^2 f(t^2 w_*)$ gives
\[
  \mathcal{J}(t) := \frac{\Delta_{\mathrm{norm}}'(t)}{t^3 f(t^2 w_*)} = \int_{b_2^2}^\infty \frac{f(t^2 v)}{f(t^2 w_*)}\,\mathcal{N}(v)\,dv \qquad (t > 0).
\]
Since $f(u)$ and $|u f'(u)|$ are $O(u^{-3/2})$ as $u \to \infty$ while $\mathcal{N}(v)$ is bounded, differentiating under the integral sign yields
\[
  \frac{t}{2}\,\mathcal{J}'(t) = \int_{b_2^2}^\infty \frac{f(t^2 v)}{f(t^2 w_*)}\,\bigl(E_f(t^2 v) - E_f(t^2 w_*)\bigr)\,\mathcal{N}(v)\,dv.
\]
By Lemma~\ref{lem:neg_phi_d2_ssr2}, $E_f(t^2 v) - E_f(t^2 w_*)$ has the exact same sign as $\mathcal{N}(v)$ on $(b_2^2, \infty) \setminus \{w_*\}$, so $\mathcal{J}'(t) > 0$ for all $t > 0$.
Because $\Delta_{\mathrm{norm}}'(t) = \frac{Q_1 - Q_2}{6}t + O(t^3) < 0$ as $t \to 0^+$ and $\Delta_{\mathrm{norm}}'(t) \to S_1 - S_2 > 0$ as $t \to \infty$, $\mathcal{J}$ has a unique positive zero $t_{\min}$, which is simple with $\Delta_{\mathrm{norm}}''(t_{\min}) > 0$.
Consequently $\Delta_{\mathrm{norm}}(t)$ decreases strictly from $0$ to $\Delta_{\mathrm{norm}}(t_{\min}) < 0$ and then increases strictly to $+\infty$, yielding a unique simple upcrossing $t_* \in (t_{\min}, \infty)$.
Since $S_1 > S_2$ and $D_1 > D_2$, Theorem~\ref{thm:a2_unnorm} guarantees $\Runnorm(t) > 1$ for all $t > 0$, giving $1 < \Runnorm(t_{\min}) < D_1/D_2$ and $D_2/D_1 < \Rnorm(t_{\min}) < 1$.
\end{proof}

Figure~\ref{fig:a2_phase} illustrates the three exact $A_2$ regimes alongside the unimodal witness $(7, 6)$ versus $(11, 1)$ and two monotone comparison curves; exhaustive secondary verification checks are summarized under Reproducibility in Section~\ref{sec:open}.

\begin{proposition}[Complete single crossing and ratio unimodality law in $A_1 \times A_1$]\label{prop:a1xa1_complete}
Consider $\mathfrak{g} = \mathfrak{sl}_2 \oplus \mathfrak{sl}_2$ of type $A_1 \times A_1$ with distinct real positive root heights $a_1 \ge b_1 > 0$ and $a_2 \ge b_2 > 0$, so that $(a_1, b_1) \neq (a_2, b_2)$ and equivalently $(S_1, Q_1) \neq (S_2, Q_2)$.
Here set $S_j := a_j + b_j$, $Q_j := Q_{\mathrm{tot}}(a_j, b_j) = a_j^2 + b_j^2$, $D_j := a_j b_j$ for $j \in \{1, 2\}$, and $P_{a, b}^{\mathrm{red}}(t) := \sinh(at/2)\sinh(bt/2)$, ordered so that $S_1 \ge S_2$.
\begin{enumerate}[label=(\roman*), leftmargin=1.8em]
  \item \emph{Unnormalized comparison.} If $S_1 = S_2$ and $b_1 > b_2$, or if $S_1 > S_2$ and $D_1 \ge D_2$, then $P_{a_1, b_1}^{\mathrm{red}}(t) > P_{a_2, b_2}^{\mathrm{red}}(t)$ for all $t > 0$.
  If $S_1 = S_2$ and $b_1 < b_2$, the reverse strict inequality holds for all $t > 0$.
  If $S_1 > S_2$ and $D_1 < D_2$, then $P_{a_1, b_1}^{\mathrm{red}} - P_{a_2, b_2}^{\mathrm{red}}$ has a unique positive zero, which is a simple upcrossing.

  \item \emph{Normalized comparison and ratio unimodality.} Global positivity $\Delta_{\mathrm{norm}}(t) > 0$ for all $t > 0$ holds iff $\Delta_{\mathrm{norm}}'(t) > 0$ for all $t > 0$, iff $\Delta_{\mathrm{norm}}(t) > 0$ near both endpoints, and iff $S_1 \ge S_2$ and $Q_1 \ge Q_2$ with at least one inequality strict.

  \item If $S_1 > S_2$ and $Q_1 < Q_2$, then $\Delta_{\mathrm{norm}}'$ has a unique simple zero $t_{\min} > 0$, $R_{\mathrm{unnorm}} = P_1^{\mathrm{red}}/P_2^{\mathrm{red}}$ is strictly unimodal with $1 < R_{\mathrm{unnorm}}(t_{\min}) < D_1/D_2$, equivalently $D_2/D_1 < R_{\mathrm{norm}}(t_{\min}) < 1$, and $\Delta_{\mathrm{norm}}$ has a unique simple upcrossing $t_* > t_{\min}$.
\end{enumerate}
\end{proposition}

\begin{proof}
(i) Rescaling $t \mapsto 2t$, write $4\sinh(at)\sinh(bt) = 2\cosh(St) - 2\cosh(dt) = 2t\int_d^S \sinh(tu)\,du$ with $d := a - b \ge 0$ (and $d_j := a_j - b_j$).
If $S_1 = S_2$ and $b_1 < b_2$, swap the two pairs; if $d_1 \le d_2$, after which $S_1 \ge S_2$ and $d_1 \le d_2$ cannot both be equalities since $(a_1, b_1) \neq (a_2, b_2)$, then $[d_2, S_2] \subsetneq [d_1, S_1]$ gives strict positivity.
If $S_1 > S_2$ and $d_1 > d_2$, then $\kappa(u) := \mathbf{1}_{[d_1, S_1]}(u) - \mathbf{1}_{[d_2, S_2]}(u)$ equals $-1$ on $(d_2, z)$ where $z := \min(d_1, S_2) > 0$, vanishes on $(z, \max(d_1, S_2))$, and equals $+1$ on $(\max(d_1, S_2), S_1)$.
Dividing by $2t\sinh(tz)$ produces a strictly increasing function by monotonicity of $v\coth v$, with limit $2(D_1 - D_2)/z$ as $t \to 0^+$ and $+\infty$ as $t \to \infty$.

(ii)--(iii) The small-$t$ and large-$t$ expansions are
\[
  \Delta_{\mathrm{norm}}(t) = \frac{Q_1 - Q_2}{24}\,t^2 - \frac{Q_1^2 - Q_2^2 - 2(D_1^2 - D_2^2)}{2880}\,t^4 + O(t^6),
\]
so $\Delta_{\mathrm{norm}}'(t) = \frac{Q_1 - Q_2}{12}t + O(t^3)$ as $t \to 0^+$ and $\lim_{t \to \infty} \Delta_{\mathrm{norm}}'(t) = \frac{S_1 - S_2}{2}$; in particular, when $Q_1 = Q_2$, $\Delta_{\mathrm{norm}}(t) = \frac{D_1^2 - D_2^2}{1440}t^4 + O(t^6)$ with $\sgn(D_1 - D_2) = \sgn(S_1 - S_2)$.
For $S_1 \ge S_2$ and $Q_1 \ge Q_2$, Case~1 where $a_1 \ge a_2$ yields $(a_2, b_2) \prec_w (a_1, b_1)$ and strict Karamata positivity on $\psi$, which is strictly increasing and strictly convex by Lemma~\ref{lem:psi_convex}(i).
Case~2 where $a_1 < a_2$ rescales to $Q(a_1', b_1') = Q_2$ with $a_1' \le a_1 < a_2$.
Along the quarter-circle $a^2 + b^2 = Q_2$ parametrized by $u = ab \in (0, Q_2/2]$, we have $a = \frac{1}{2}(\sqrt{Q_2 + 2u} + \sqrt{Q_2 - 2u})$ with $\frac{da}{du} = \frac{1}{2}((Q_2 + 2u)^{-1/2} - (Q_2 - 2u)^{-1/2}) < 0$ on $(0, Q_2/2)$, so $a_1' < a_2$ forces $D(a_1', b_1') > D_2$.
Since $W(z) = (1 + a^2 z)(1 + b^2 z) = 1 + Qz + D^2 z^2$ satisfies $\frac{\partial}{\partial(D^2)}(W'(z)/W(z)) = z(2 + Qz)/W(z)^2 > 0$, termwise positivity follows.

For Part~(iii), if $S_1 > S_2$ and $Q_1 < Q_2$, then $0 < b_2 < b_1 \le a_1 < a_2$ and $D_1 > D_2$.
Setting $\eta(v) := (a_1^2 - v)_+ + (b_1^2 - v)_+ - (a_2^2 - v)_+ - (b_2^2 - v)_+$, the two-fold integration by parts~\eqref{eq:a2_ibp} from the proof of Theorem~\ref{thm:a2_norm_unimodal} applies verbatim with $\mathcal{N}(v) := \eta(0) - \eta(v)$, which vanishes on $[0, b_2^2]$, is positive on $(b_2^2, w_*)$ with $w_* := a_1^2 + b_1^2 - b_2^2 \in (a_1^2, a_2^2)$, and is negative on $(w_*, \infty)$.
By Lemma~\ref{lem:neg_phi_d2_ssr2}, $\mathcal{J}(t) := \Delta_{\mathrm{norm}}'(t)/(t^3 f(t^2 w_*))$ satisfies $\mathcal{J}'(t) > 0$ on $(0, \infty)$; since $\Delta_{\mathrm{norm}}'(t) \sim \frac{Q_1 - Q_2}{12}t < 0$ as $t \to 0^+$ and $\Delta_{\mathrm{norm}}'(t) \to \frac{S_1 - S_2}{2} > 0$ as $t \to \infty$, $\mathcal{J}$ has a unique positive zero $t_{\min}$, which is simple with $\Delta_{\mathrm{norm}}''(t_{\min}) = t_{\min}^3 f(t_{\min}^2 w_*)\mathcal{J}'(t_{\min}) > 0$, giving strict unimodality of $\Runnorm$ with $\Runnorm(t_{\min}) > 1$ by Part~(i) and a unique simple upcrossing $t_* \in (t_{\min}, \infty)$ of $\Delta_{\mathrm{norm}}$.
\end{proof}

\section{Universal semisimple sign words, rank~\texorpdfstring{$2$}{2} breakdown, and complete classification}\label{sec:classification}

We now determine precisely which complex semisimple Lie algebras obey the single-crossing and endpoint-dominance properties established for $A_2$ and $A_1 \times A_1$ in Section~\ref{sec:rank2_sl}.
We establish the general rank-$r$ sign-word and rank $\ge 3$ obstruction theorem, analyze the multiply laced rank-$2$ algebras $B_2 \cong C_2$ and $G_2$, and combine them into the complete classification.

\begin{theorem}[Universal semisimple sign words and rank $\ge 3$ endpoint failure]\label{thm:semisimple_sign_words}
Let $\mathfrak{g}$ be any complex semisimple Lie algebra of rank $r \ge 1$.
Fix either Kac's principal specialization $\chi_\lambda^{\mathrm{pr}}$ or the $U_q(\mathfrak{g})$ quantum dimension $\dim_q V(\lambda)$, and fix either unnormalized or normalized comparison.
\begin{enumerate}[label=(\roman*), leftmargin=1.8em]
  \item \emph{Prescribed sign words.} For any $r$ distinct positive real numbers $0 < \tau_1 < \dots < \tau_r$ and any sign word $(\epsilon_1, \dots, \epsilon_r) \in \{-1, +1\}^r$, there exists an integer threshold $M_0 = M_0(\mathfrak{g}, \tau, \epsilon) > 0$ such that for every integer $M \ge M_0$, there exist dominant integral weights $\lambda_M, \nu_M \in P_+(\mathfrak{g})$ whose comparison difference $\Delta_M(t)$ satisfies
  \[
    \sgn \Delta_M(\tau_i / M) = \epsilon_i \qquad \text{for } 1 \le i \le r.
  \]
  Consequently, $Z_{\mathrm{cross}}(\Delta_M) \ge \sum_{i=1}^{r-1} \mathbf{1}_{\{\epsilon_i \neq \epsilon_{i+1}\}}$; choosing an alternating sign word yields at least $r - 1$ sign reversals, one in each interval $(\tau_i/M, \tau_{i+1}/M)$.

  \item \emph{Linear constraints and equal-degree Schur lifts.} Given any rational matrix $C \in \mathbb{Q}^{k \times r}$ of rank $k < r$, one can enforce $C \mathbf{x}(\lambda_M) = C \mathbf{x}(\nu_M)$ and still realize any sign word of length $r - k$ at scaled points $\tau_i/M$ for every positive integer multiple $M$ of a suitable common denominator $D_0 = D_0(\mathfrak{g}, \tau, \epsilon, C) \ge 1$.
  In type $A_{n-1}$, for $\mathfrak{sl}_n$, every integer $M \ge M_0$ realizes the full sign word of length $r = n - 1$, giving $n - 2$ reversals for alternating signs, at $\tau_i/M$ by partitions of equal degree $|\lambda_M| = |\nu_M|$.

  \item \emph{Simple crossings on scaled compact intervals.} In the unconstrained construction of Part~(i), for any compact interval $I \Subset (0, \infty)$ containing $[\tau_1, \tau_r]$, the weights $\lambda_M, \nu_M$ can be chosen so that for all sufficiently large $M$, every zero of $\Delta_M$ on the scaled interval $I/M$ is simple.

  \item \emph{Failure of endpoint-sign and leading-invariant dominance for every rank $r \ge 3$.} Suppose $r = \rank(\mathfrak{g}) \ge 3$, whether $\mathfrak{g}$ is reducible or irreducible.
  Then for both $\chi^{\mathrm{pr}}$ and $\dim_q$ and both normalizations, there exist an interior point $t_0 > 0$, a threshold $M_0 > 0$, and for every integer $M \ge M_0$ dominant integral weights $\lambda_M, \nu_M \in P_+(\mathfrak{g})$ such that:
  \begin{itemize}[leftmargin=1.4em]
    \item in the normalized case, $Q_{\mathrm{tot}}(\lambda_M) > Q_{\mathrm{tot}}(\nu_M)$ and $\Sigma(\lambda_M) > \Sigma(\nu_M)$, using $\widetilde{Q}_{\mathrm{tot}}$ and $\widetilde{\Sigma}$ for $\dim_q$, so $\Delta_{\mathrm{norm}, M}(t) > 0$ near both $t \to 0^+$ and $t \to \infty$, yet $\Delta_{\mathrm{norm}, M}(t_0/M) < 0$;

    \item in the unnormalized case, $\dim V(\lambda_M) > \dim V(\nu_M)$ and $\Sigma(\lambda_M) > \Sigma(\nu_M)$, or $\widetilde{\Sigma}$ for $\dim_q$, so $\Delta_{\mathrm{unnorm}, M}(t) > 0$ near both $t \to 0^+$ and $t \to \infty$, yet $\Delta_{\mathrm{unnorm}, M}(t_0/M) < 0$.
  \end{itemize}
  In both cases, $\Delta_M$ has at least two positive crossings despite strict positive dominance near both endpoints.
\end{enumerate}
\end{theorem}

\begin{proof}
Parameterize the open shifted dominant cone by simple-coroot coordinate vectors $\mathbf{x} = (x_1, \dots, x_r) \in \mathbb{R}_{>0}^r$, identified with $\xi(\mathbf{x}) := \sum_{i=1}^r x_i \varpi_i \in \mathfrak{h}^*_{\mathbb{R}}$ where $x_i = \langle \lambda + \rho, \alpha_i^\vee \rangle$; integral tuples $\mathbf{x} \in \mathbb{Z}_{\ge 1}^r$ correspond bijectively to dominant integral weights $\lambda = \xi(\mathbf{x}) - \rho = \sum_{i=1}^r (x_i - 1)\varpi_i \in P_+(\mathfrak{g})$.
Each $\alpha \in \Phi^+$ defines a positive linear functional $\ell_\alpha(\mathbf{x}) := \langle \xi(\mathbf{x}), \alpha^\vee \rangle$ for $\chi^{\mathrm{pr}}$ or $\ell_\alpha(\mathbf{x}) := d_\alpha \langle \xi(\mathbf{x}), \alpha^\vee \rangle$ for $\dim_q$ on $\mathbb{R}^r$.
Dropping the $\lambda$-independent denominator, define
\[
  F(\mathbf{x}, t) := \sum_{\alpha \in \Phi^+} \log\sinh\!\left(\frac{t}{2}\,\ell_\alpha(\mathbf{x})\right), \qquad F_{\mathrm{norm}}(\mathbf{x}, t) := \sum_{\alpha \in \Phi^+} \Phi_0\bigl(t\,\ell_\alpha(\mathbf{x})\bigr).
\]
Both satisfy the exact scaling invariance $F(M\mathbf{x}, t/M) = F(\mathbf{x}, t)$ and $F_{\mathrm{norm}}(M\mathbf{x}, t/M) = F_{\mathrm{norm}}(\mathbf{x}, t)$ for all $M > 0$.

\emph{Step 1 (Full gradient span).} Because $\Phi$ is reduced, distinct positive roots $\alpha \neq \beta \in \Phi^+$ are non-proportional, so $\ell_\alpha \neq \ell_\beta$.
Thus $\bigcup_{\alpha \neq \beta} \{\ell_\alpha(\mathbf{x}) = \ell_\beta(\mathbf{x})\}$ is a proper Zariski-closed subset of $\mathbb{R}^r$, and we fix $\mathbf{u} \in \mathbb{Q}_{>0}^r$ at which $\{\ell_\alpha(\mathbf{u}) : \alpha \in \Phi^+\}$ are pairwise distinct.
Set $g(t) := \nabla_{\mathbf{x}} F(\mathbf{u}, t)$ ($\iota = 0$) or $g(t) := \nabla_{\mathbf{x}} F_{\mathrm{norm}}(\mathbf{u}, t)$ ($\iota = 1$).
We claim $\spn\{g(t) : t > 0\} = \mathbb{R}^r$.
If $\mathbf{v} \in \mathbb{R}^r$ satisfies $\langle \mathbf{v}, g(t) \rangle = 0$ for all $t > 0$, then writing $v_\alpha := \ell_\alpha(\mathbf{v})$ yields
\[
  \sum_{\alpha \in \Phi^+} v_\alpha \left(\frac{t}{2}\coth\!\left(\frac{t}{2}\,\ell_\alpha(\mathbf{u})\right) - \frac{\iota}{\ell_\alpha(\mathbf{u})}\right) = 0 \qquad (\forall\, t > 0).
\]
Using $\coth w = 1 + 2\sum_{m=1}^\infty e^{-2mw}$: dividing by $t/2$ and letting $t \to \infty$ forces $\sum_\alpha v_\alpha = 0$; when $\iota = 1$, letting $t \to \infty$ next forces $\sum_\alpha v_\alpha/\ell_\alpha(\mathbf{u}) = 0$.
The remainder is $t\sum_{\alpha \in \Phi^+} v_\alpha \sum_{m=1}^\infty e^{-m t \ell_\alpha(\mathbf{u})} = 0$.
If some $v_\alpha \neq 0$, let $\alpha_0$ minimize $\ell_\alpha(\mathbf{u})$ uniquely among roots with $v_\alpha \neq 0$; multiplying by $t^{-1} e^{t\ell_{\alpha_0}(\mathbf{u})}$ and letting $t \to \infty$ gives $v_{\alpha_0} = 0$, a contradiction.
Hence $v_\alpha = 0$ for all $\alpha \in \Phi^+$, and restricting to simple roots gives $\mathbf{v} = 0$.

\emph{Step 2 (Generalized Vandermonde nonsingularity).} Note that $\frac{1}{2}\coth(\frac{t}{2}L)$ carries a simple Laurent pole $\frac{1}{tL}$ at $t = 0$, which is removed by the factor $t$ in $g(t)$:
\[
  \frac{t}{2}\coth\!\left(\frac{t}{2}L\right) - \frac{\iota}{L} = \frac{1 - \iota}{L} + \sum_{m=1}^\infty \frac{B_{2m} L^{2m-1}}{(2m)!}\,t^{2m}.
\]
Hence $g(t) = \sum_{m=0}^\infty c_m t^{2m}$ converges near $t = 0$, and $\{c_m\}_{m \ge 0}$ spans $\mathbb{R}^r$ by real-analyticity and Step~1.
Select the earliest pivot indices $0 \le k_1 < \dots < k_r$ at which $\dim\spn\{c_0, \dots, c_m\}$ increases.
Expanding $\det[g(\sigma \tau_i)]_{i=1}^r$ in powers of $\sigma$, the unique lowest nonzero power is $\sigma^{2(k_1 + \dots + k_r)}$, with coefficient
\[
  \det[\tau_i^{2 k_j}]_{i,j=1}^r \cdot \det[c_{k_1}, \dots, c_{k_r}] \neq 0,
\]
where the generalized Vandermonde determinant is nonzero by Descartes' rule of signs on the positive points $\tau_1^2, \dots, \tau_r^2$.

\emph{Step 3 (Proof of Parts (i)--(iii)).} Write $\mathcal{F} := F$ in the unnormalized case and $\mathcal{F} := F_{\mathrm{norm}}$ in the normalized case.
Fix a small rational $\sigma > 0$ so that $\det[g(\sigma\tau_i)]_{i=1}^r \neq 0$, and put $\mathbf{x} := \sigma \mathbf{u} \in \mathbb{Q}_{>0}^r$.
Since $\nabla_{\mathbf{x}} \mathcal{F}(\sigma \mathbf{u}, t) = \sigma^{-1} g(\sigma t)$, obtained by differentiating $\mathcal{F}(\sigma \mathbf{x}, t) = \mathcal{F}(\mathbf{x}, \sigma t)$ at $\mathbf{u}$, the gradients $\nabla_{\mathbf{x}} \mathcal{F}(\mathbf{x}, \tau_i)$ form an invertible $r \times r$ matrix.
Solve $\langle \nabla_{\mathbf{x}} \mathcal{F}(\mathbf{x}, \tau_i), \mathbf{v} \rangle = \epsilon_i$ for $1 \le i \le r$, choose small $\varepsilon > 0$ so that $\mathbf{y} := \mathbf{x} + \varepsilon\mathbf{v} \in \mathbb{R}_{>0}^r$ preserves all $r$ strict signs of $\mathcal{F}(\mathbf{y}, \tau_i) - \mathcal{F}(\mathbf{x}, \tau_i)$, and round $\mathbf{a}_M := \lfloor M\mathbf{y} \rfloor$, $\mathbf{b}_M := \lfloor M\mathbf{x} \rfloor$.
For all $M \ge M_0(\mathfrak{g}, \tau, \epsilon)$, $\mathbf{a}_M, \mathbf{b}_M \in \mathbb{Z}_{\ge 1}^r$ satisfy $(\mathbf{a}_M/M, \mathbf{b}_M/M) \to (\mathbf{y}, \mathbf{x})$; scaling invariance preserves all $r$ strict signs at $\tau_i/M$, proving Part~(i).

For Part~(ii), set $V := \ker C$ ($\dim V = r - k$), project $g(t)$ onto $V$, and select the earliest pivot indices $0 \le k_1 < \dots < k_{r-k}$ within $V$ so that $\det[\langle \nabla_{\mathbf{x}} \mathcal{F}(\mathbf{x}, \tau_i), e_j \rangle]_{i,j=1}^{r-k} \neq 0$ for a basis of $V$.
Solving inside $V$, approximating $\mathbf{v}$ in $V \cap \mathbb{Q}^r$, choosing a small rational $\varepsilon \in \mathbb{Q}_{>0}$, and letting $D_0 \ge 1$ be a common denominator of $\mathbf{x}, \mathbf{y} \in \mathbb{Q}_{>0}^r$ yields integral weights $M\mathbf{y}, M\mathbf{x} \in \mathbb{Z}_{\ge 1}^r$ satisfying $C(M\mathbf{y}) = C(M\mathbf{x})$ for every positive multiple $M \in D_0 \mathbb{Z}_{\ge 1}$.
In type $A_{n-1}$, to obtain equal-degree Schur partitions at $\tau_i/M$ for \emph{every} integer $M \ge M_0$, round onto the lattice $n\mathbb{Z}$ via $\mathbf{a}_M := n\lfloor M \mathbf{y}/n \rfloor$ and $\mathbf{b}_M := n\lfloor M \mathbf{x}/n \rfloor$: since $\|\mathbf{a}_M/M - \mathbf{y}\|_\infty, \|\mathbf{b}_M/M - \mathbf{x}\|_\infty < n/M$, all $r$ strict signs persist for every $M \ge M_0$, while divisibility by $n$ yields $|\lambda^{(0)}(\mathbf{a}_M)| \equiv |\lambda^{(0)}(\mathbf{b}_M)| \pmod{n}$ and Lemma~\ref{lem:gap_scaling}(ii) gives equal-degree partitions at $\kappa = 1$.

For Part~(iii), if the sign word is constant with $\epsilon_1 = \dots = \epsilon_r = \epsilon$, choosing a proportional pair $\mathbf{y} = 2^\epsilon \mathbf{x}$ yields a strictly signed difference with zero roots on $(0, \infty)$, and $C^0(I)$ convergence under rounding preserves zero roots on $I/M$ for all large $M$.
Otherwise, the sign word takes both $+1$ and $-1$, so the pair $(\mathbf{x}, \mathbf{y})$ from Part~(i) satisfies $\partial_s \mathcal{F}(s\mathbf{y}, t) > 0$ for all $s, t > 0$, with $s \mapsto F(s\mathbf{y}, t)$ mapping $(0, \infty)$ onto $\mathbb{R}$ and $s \mapsto F_{\mathrm{norm}}(s\mathbf{y}, t)$ mapping $(0, \infty)$ onto $(0, \infty)$.

By the implicit function theorem, $\mathcal{F}(s(t) \mathbf{y}, t) = \mathcal{F}(\mathbf{x}, t)$ defines a unique global real-analytic function $s(t) > 0$ on $(0, \infty)$, which takes values both above and below $1$ and is therefore nonconstant.
Hence $s'(t)$ has finitely many zeros on any compact interval $I \Subset (0, \infty)$ containing $[\tau_1, \tau_r]$, so its critical values on $I$ are finite.
Choosing a rational $\gamma > 0$ close to $1$ outside that finite set preserves all $r$ strict signs at $\tau_i$ and makes $d(t) := \mathcal{F}(\gamma \mathbf{y}, t) - \mathcal{F}(\mathbf{x}, t)$ satisfy $d'(t) = -\partial_s \mathcal{F}(s \mathbf{y}, t)\big|_{s=\gamma} s'(t) \neq 0$ at every zero $t \in I$, so $\min_{t \in I}(|d(t)| + |d'(t)|) > 0$.
Setting $\mathbf{a}_M := \lfloor M\gamma \mathbf{y} \rfloor$ and $\mathbf{b}_M := \lfloor M \mathbf{x} \rfloor$, $u \mapsto \Delta_M(u/M)$ converges to $d(u)$ in $C^1(I)$, ensuring every zero of $\Delta_M$ on $I/M$ is simple for all sufficiently large $M$.

\emph{Step 4 (Proof of Part (iv)).} Assume $r \ge 3$ and define on $\mathbb{R}_{>0}^r$, for either specialization and without tildes, the three smooth functionals
\[
  \Sigma(\mathbf{x}) := \sum_{\alpha \in \Phi^+} \ell_\alpha(\mathbf{x}), \qquad Q_{\mathrm{tot}}(\mathbf{x}) := \sum_{\alpha \in \Phi^+} \ell_\alpha(\mathbf{x})^2, \qquad L_{\mathrm{dim}}(\mathbf{x}) := \sum_{\alpha \in \Phi^+} \log \ell_\alpha(\mathbf{x}).
\]
Here $\nabla \Sigma \in \mathbb{R}_{>0}^r$ is constant and nonzero.
Because the simple-root forms $\ell_{\alpha_1}, \dots, \ell_{\alpha_r}$ span $(\mathbb{R}^r)^*$, $Q_{\mathrm{tot}}(\mathbf{x}) = \mathbf{x}^\top A \mathbf{x}$ has positive-definite matrix $A$, so $\nabla Q_{\mathrm{tot}}(\mathbf{u}) = 2A\mathbf{u}$ is collinear with $\nabla \Sigma$ only on a $1$-dimensional line.
Likewise, $L_{\mathrm{dim}}$ has strictly negative-definite Hessian $-\sum_\alpha \ell_\alpha(\mathbf{x})^{-2}\nabla\ell_\alpha\nabla\ell_\alpha^\top$ everywhere on $\mathbb{R}_{>0}^r$, so $\nabla L_{\mathrm{dim}}$ is a local diffeomorphism whose image cannot lie in $\mathbb{R}\cdot\nabla\Sigma$ on any open set.

Since $r \ge 3 > 1$, choose $\mathbf{u} \in \mathbb{Q}_{>0}^r$ outside $\bigcup_{\alpha \neq \beta} \{\ell_\alpha(\mathbf{u}) = \ell_\beta(\mathbf{u})\}$ so that $\nabla Q_{\mathrm{tot}}(\mathbf{u})$ and $\nabla \Sigma$ are linearly independent (normalized case), and likewise $\nabla L_{\mathrm{dim}}(\mathbf{u})$ and $\nabla \Sigma$ (unnormalized case).
In the normalized case, $W_2 := \spn\{\nabla Q_{\mathrm{tot}}(\mathbf{u}), \nabla \Sigma\}$ has dimension $2 < r$, so Step~1 supplies $t_0 > 0$ with $\nabla_{\mathbf{x}} F_{\mathrm{norm}}(\mathbf{u}, t_0) \notin W_2$.
Hence there exists $\mathbf{v} \in \mathbb{R}^r$ satisfying
\[
  \langle \nabla Q_{\mathrm{tot}}(\mathbf{u}), \mathbf{v} \rangle > 0, \qquad \langle \nabla \Sigma, \mathbf{v} \rangle > 0, \qquad \langle \nabla_{\mathbf{x}} F_{\mathrm{norm}}(\mathbf{u}, t_0), \mathbf{v} \rangle < 0.
\]
Choosing small $\varepsilon > 0$ so $\mathbf{y} := \mathbf{u} + \varepsilon\mathbf{v} \in \mathbb{R}_{>0}^r$ satisfies $Q_{\mathrm{tot}}(\mathbf{y}) > Q_{\mathrm{tot}}(\mathbf{u})$, $\Sigma(\mathbf{y}) > \Sigma(\mathbf{u})$, and $F_{\mathrm{norm}}(\mathbf{y}, t_0) < F_{\mathrm{norm}}(\mathbf{u}, t_0)$, the rounded integral weights $\mathbf{a}_M := \lfloor M\mathbf{y} \rfloor$ and $\mathbf{b}_M := \lfloor M\mathbf{u} \rfloor$ satisfy $Q_{\mathrm{tot}}(\mathbf{a}_M) > Q_{\mathrm{tot}}(\mathbf{b}_M)$, $\Sigma(\mathbf{a}_M) > \Sigma(\mathbf{b}_M)$, and $F_{\mathrm{norm}}(\mathbf{a}_M, t_0/M) < F_{\mathrm{norm}}(\mathbf{b}_M, t_0/M)$ for all $M \ge M_0$.
By Theorem~\ref{thm:endpoints}(i), $\Delta_{\mathrm{norm}, M}(t) > 0$ near both $0^+$ and $+\infty$ yet $\Delta_{\mathrm{norm}, M}(t_0/M) < 0$.
Replacing $(Q_{\mathrm{tot}}, F_{\mathrm{norm}})$ by $(L_{\mathrm{dim}}, F)$ yields the unnormalized case, and the Intermediate Value Theorem gives at least two positive crossings.
\end{proof}

We now resolve the two multiply laced rank~$2$ simple Lie algebras $B_2 \cong C_2$ and $G_2$.

\begin{lemma}[Multiply laced rank~$2$ breakdown and tie separation in $B_2 \cong C_2$ and $G_2$]\label{lem:nsl_rank2_fiber}
Let $\mathfrak{g} \in \{B_2 \cong C_2,\; G_2\}$.
\begin{enumerate}[label=(\roman*), leftmargin=1.8em]
  \item \emph{Certified double crossings.} For both Kac's principal specialization $\chi_\lambda^{\mathrm{pr}}$ and the $U_q(\mathfrak{g})$ quantum dimension $\dim_q V(\lambda)$, and for both unnormalized and normalized comparisons, there exist explicit dominant integral weight pairs, listed in Table~\ref{tab:rank2_nsl}, that satisfy strict leading-invariant inequalities at both endpoints ($\Sigma_1 > \Sigma_2$ with $D_1 > D_2$ or $Q_{\mathrm{tot}, 1} > Q_{\mathrm{tot}, 2}$, up to swapping the two weights) and hence have agreeing strict signs near $t \to 0^+$ and $t \to \infty$, yet admit exactly two simple positive crossings on $q > 1$.

  \item \emph{Pointwise separation of leading invariants from endpoint signs on ties.} For a height multiset $G$, write $\Sigma(G) := \sum_{g \in G} g$, $p_{2m}(G) := \sum_{g \in G} g^{2m}$, and $D(G) := \prod_{g \in G} g$.
  In the Kac parameterizations $G_{B_2}(a, b) = \{a, b, a+b, a+2b\}$ and $G_{G_2}(a, b) = \{a, b, a+b, a+2b, a+3b, 2a+3b\}$, writing $\Sigma_i, p_{2m, i}, D_i$ for $G_i$:
  \begin{itemize}[leftmargin=1.4em]
    \item \emph{$B_2$ normalized Casimir tie:} $(a_1, b_1) = (11, 6)$ versus $(a_2, b_2) = (17, 1)$ satisfies $\Sigma_1 = 57 > 55 = \Sigma_2$ and $p_{2,1} = p_{2,2} = 975$, yet $p_{4,1} - p_{4,2} = 60{,}480$ yields $\Delta_{\mathrm{norm}}(t) = -21 t^4 + O(t^6) < 0$ for all sufficiently small $t > 0$.

    \item \emph{$B_2$ unnormalized height tie:} $(a_1, b_1) = (10, 5)$ versus $(a_2, b_2) = (6, 8)$ satisfies $\Sigma_1 = \Sigma_2 = 50$ and $D_1 = 15{,}000 > 14{,}784 = D_2$, yet $\min G_1 = 5 < 6 = \min G_2$ yields $\Runnorm(t) = 1 - e^{-5t} + e^{-6t} + O(e^{-8t}) < 1$ as $t \to \infty$.

    \item \emph{$G_2$ normalized Casimir tie of order six:} $(a_1, b_1) = (23, 7)$ versus $(a_2, b_2) = (31, 2)$ satisfies $\Sigma_1 = 208 > 206 = \Sigma_2$, $p_{2,1} = p_{2,2} = 9{,}272$, and $p_{4,1} = p_{4,2} = 26{,}865{,}620$, yet $p_{6,1} - p_{6,2} = -4{,}292{,}870{,}400$ yields $\Delta_{\mathrm{norm}}(t) = -23{,}660\,t^6 + O(t^8) < 0$ near $0^+$.

    \item \emph{$G_2$ unnormalized height tie:} $(a_1, b_1) = (8, 2)$ versus $(a_2, b_2) = (3, 5)$ satisfies $\Sigma_1 = \Sigma_2 = 68$ and $D_1 = 591{,}360 > 589{,}680 = D_2$, yet $\min G_1 = 2 < 3 = \min G_2$ yields $\Runnorm(t) = 1 - e^{-2t} + e^{-3t} + O(e^{-6t}) < 1$ as $t \to \infty$.
  \end{itemize}
\end{enumerate}
\end{lemma}

\begin{proof}
In simple-coroot coordinates $(x_1, x_2) \in \mathbb{Z}_{\ge 1}^2$, both specializations embed into a single two-parameter positive-root family in each rank-$2$ non-simply-laced type:
\begin{itemize}[leftmargin=1.4em]
  \item For $B_2$ with $\alpha_1$ long ($d_1 = 2$) and $\alpha_2$ short ($d_2 = 1$), setting $(a, b) = (x_2, x_1)$ for $G$ and $(a, b) = (2x_1, x_2)$ with $2 \mid a$ for $\widetilde{G}$ yields $G_{B_2}(a, b) := \{a, b, a+b, a+2b\}$; type $C_2$ agrees after swapping $x_1 \leftrightarrow x_2$.

  \item For $G_2$ with $\alpha_1$ short ($d_1 = 1$) and $\alpha_2$ long ($d_2 = 3$), setting $(a, b) = (x_1, x_2)$ for $G$ and $(a, b) = (3x_2, x_1)$ with $3 \mid a$ for $\widetilde{G}$ yields $G_{G_2}(a, b) := \{a, b, a+b, a+2b, a+3b, 2a+3b\}$.
\end{itemize}

\emph{Coxeter degree invariant separation and continuous perturbation bridge.} The three rank~$2$ simple Lie algebras separate cleanly by the fundamental degrees of their Weyl groups~\cite[\S3.7]{Humphreys1990}:
\begin{itemize}[leftmargin=1.4em]
  \item In $A_2$, where $W(A_2) \cong S_3$ has degrees $\{2, 3\}$, $p_4 = \frac{1}{2}p_2^2$ identically, and both $\det\frac{\partial(p_2, \Sigma)}{\partial(a, b)} = 4(a - b)$ and $\det\frac{\partial(p_2, p_6)}{\partial(a, b)} = 12ab(a-b)(a+b)(a+2b)(2a+b)$ vanish only on the Dynkin automorphism wall $a = b$ with identical sign everywhere on $a, b > 0$.

  \item In $B_2$, where $W(B_2) \cong I_2(4)$ of order $8$ has degrees $\{2, 4\}$, $\det\frac{\partial(p_2, \Sigma)}{\partial(a, b)} = 6(a - 2b)$ changes sign across the interior ray $a = 2b$, while the independent degree-$4$ invariant satisfies $\det\frac{\partial(p_2, p_4)}{\partial(a, b)} = 72ab(a+b)(a+2b) > 0$ on all of $\mathbb{R}_{>0}^2$.
  Thus $p_4$ varies strictly monotonically along constant-$p_2$ curves while $\Sigma$ peaks at $a = 2b$, refuting leading-invariant tests at $O(t^4)$ via $-\frac{p_{4,1} - p_{4,2}}{2880}t^4$.

  \item In $G_2$, where $W(G_2) \cong I_2(6)$ of order $12$ has degrees $\{2, 6\}$, the absence of an independent degree-$4$ $W(G_2)$-invariant forces $p_4 \equiv \frac{5}{16} p_2^2$ identically, so the $t^4$ term always vanishes under $p_{2,1} = p_{2,2}$.
  Instead, the degree-$6$ invariant satisfies
  \[
    p_6 - \frac{17}{128} p_2^3 = -78\,b^2(a+b)^2(a+2b)^2, \qquad \det\frac{\partial(p_2, p_6)}{\partial(a, b)} = -1248 \prod_{g \in G_{G_2}(a, b)} g < 0
  \]
  everywhere on $\mathbb{R}_{>0}^2$, while $\det\frac{\partial(p_2, \Sigma)}{\partial(a, b)} = 16(a - 3b)$ changes sign across $a = 3b$, refuting leading-invariant tests at $O(t^6)$.
\end{itemize}

To convert these constant-$p_2$ tie separations into conceptual $\ge 2$-crossing obstructions against \emph{endpoint sign} dominance, take either normalized tie pair in Part~(ii), namely $(11, 6)$ versus $(17, 1)$ in $B_2$ or $(23, 7)$ versus $(31, 2)$ in $G_2$, fix a small $t_0 > 0$ where $\Delta_{\mathrm{norm}}(t_0) < 0$, and scale the first parameter pair by $1 + \varepsilon \in \mathbb{Q}_{>1}$ with $\varepsilon > 0$ sufficiently small.
Then $\Sigma_1' > \Sigma_2$ and $p_{2, 1}' > p_{2, 2}$, making $\Delta_{\mathrm{norm}}(t) > 0$ near both $0^+$ and $+\infty$, while continuity preserves $\Delta_{\mathrm{norm}}(t_0) < 0$; clearing denominators, and multiplying by $2$ in $B_2$ or $3$ in $G_2$ to enforce $d_i \mid a$ for $\dim_q$, yields integral dominant weights with at least two positive crossings.
The analogous $(1 + \varepsilon)$ perturbation of either unnormalized height tie in Part~(ii), namely $(10, 5)$ versus $(6, 8)$ in $B_2$ or $(8, 2)$ versus $(3, 5)$ in $G_2$, raises $\Sigma_1' > \Sigma_2$ and $D_1' > D_2$ while keeping $\Delta_{\mathrm{unnorm}}(t_0) < 0$ at a fixed large $t_0$; clearing denominators, and multiplying by $2$ in $B_2$ or $3$ in $G_2$ for $\dim_q$, yields integral unnormalized double-crossing witnesses purely analytically across both types and both probes.
The explicit Descartes certificates below prove \emph{exact} simple root count $2$ for the eight unnormalized and normalized pairs of Table~\ref{tab:rank2_nsl}.

\emph{Proof of Part~(ii).} Direct integer arithmetic checks $(11, 6)$ versus $(17, 1)$ in $B_2$ ($H_1 = \{11, 6, 17, 23\}$, $H_2 = \{17, 1, 18, 19\}$, with $p_{4,1} - p_{4,2} = 60{,}480 = 21 \cdot 2{,}880$, giving $-21t^4$) and $(10, 5)$ versus $(6, 8)$ in $B_2$ ($H_1 = \{10, 5, 15, 20\}$, $H_2 = \{6, 8, 14, 22\}$, giving ratio $1 - e^{-5t} + e^{-6t} + O(e^{-8t})$).
In $G_2$, $(23, 7)$ versus $(31, 2)$ has height multisets $H_1 = \{23, 7, 30, 37, 44, 67\}$ and $H_2 = \{31, 2, 33, 35, 37, 68\}$, yielding $\frac{p_{6,1} - p_{6,2}}{181440}t^6 = -23{,}660\,t^6$, while $(8, 2)$ versus $(3, 5)$ has height multisets $H_1 = \{8, 2, 10, 12, 14, 22\}$ and $H_2 = \{3, 5, 8, 13, 18, 21\}$ ($\Sigma_1 = \Sigma_2 = 68$, $D_1 = 591{,}360 > 589{,}680 = D_2$), yielding $\Runnorm(t) = 1 - e^{-2t} + e^{-3t} + O(e^{-6t})$ as $t \to \infty$.

\emph{Proof of Part~(i) (exact Descartes and rational evaluation).} Under the strictly increasing bijection $x = 2\cosh(t/2) - 2 \in (0, \infty)$ ($t \in (0, \infty)$), the Chebyshev identity
\[
  \frac{\sinh(gt/2)}{\sinh(t/2)} = U_{g-1}\!\left(1 + \frac{x}{2}\right) = \sum_{j=0}^{g-1} \binom{g + j}{2j + 1} x^j \in \mathbb{Z}[x]
\]
expresses every unnormalized numerator $\prod_{g \in H_1} U_{g-1}(1+x/2) - \prod_{g \in H_2} U_{g-1}(1+x/2)$ and every normalized numerator $D_2 \prod_{g \in H_1} U_{g-1}(1+x/2) - D_1 \prod_{g \in H_2} U_{g-1}(1+x/2)$ as an exact integer polynomial $P(x) \in \mathbb{Z}[x]$.
Because $x(t) = t^2/4 + O(t^4)$ is strictly increasing with $x'(t) > 0$ on $(0, \infty)$, positive roots and their multiplicities in $x$ correspond bijectively to those in $t$, while $\ord_{x=0} P = 1$ corresponds to $\ord_{t=0} P(x(t)) = 2$.
For each of the eight witnesses in Table~\ref{tab:rank2_nsl}, exact integer expansion confirms $V_{\mathrm{Desc}}(P) = 2$ on $(0, \infty)$, while exact rational Horner evaluation at the listed midpoint $x_0 \in \mathbb{Q}_{>0}$ produces a sign strictly opposite to both $\sgn P(0^+)$ and $\sgn P(+\infty)$; complete height multisets, exact coefficient sign-transition indices, and self-contained verification code appear in Appendix~\ref{app:certs}.
The Intermediate Value Theorem guarantees at least $2$ distinct positive roots, and Descartes' rule of signs bounds the count with multiplicity above by $2$; hence every witness has exact simple positive root count $2$.
\end{proof}

\begin{table}[htbp]
\centering
\caption{Certified double-crossing witnesses in the non-simply-laced rank-$2$ simple Lie algebras $B_2 \cong C_2$ and $G_2$ (Lemma~\ref{lem:nsl_rank2_fiber}), listed in the unified height-family coordinates $(a, b)$ where $(a, b) = (x_2, x_1)$ for Kac $B_2$, $(2x_1, x_2)$ with $2 \mid a$ for $U_q(B_2)$, $(x_1, x_2)$ for Kac $G_2$, and $(3x_2, x_1)$ with $3 \mid a$ for $U_q(G_2)$ in simple-coroot coordinates $(x_1, x_2)$. Every polynomial $P(x) \in \mathbb{Z}[x]$ in $x = 2\cosh(t/2) - 2$ has exact Descartes variation $V_{\mathrm{Desc}} = 2$ and opposite sign at the rational midpoint $x_0$, proving exact simple positive root count $2$ (exact sign-transition indices and self-contained verification code appear in Appendix~\ref{app:certs}).}
\label{tab:rank2_nsl}
\small
\setlength{\tabcolsep}{3.5pt}
\begin{tabular}{@{}llllccc@{}}
\toprule
Type & Probe & $(a_1,b_1)$ vs.\ $(a_2,b_2)$ & $\deg_{\mathrm{orig}} / \deg_{\mathrm{red}}$ & $\operatorname{ord}_{x=0}$ & $x_0$ & Roots $t_1,\, t_2$ \\
\midrule
$B_2$ & Kac, unnorm & $(5,15)$ vs.\ $(20,4)$ & $72 / 72$ & $0$ & $1/200$ & $\BTwoKacUnnormRootOne,\; \BTwoKacUnnormRootTwo$ \\
$B_2$ & $U_q$, unnorm & $(4,16)$ vs.\ $(22,3)$ & $74 / 74$ & $0$ & $1/500$ & $\BTwoUqUnnormRootOne,\; \BTwoUqUnnormRootTwo$ \\
$B_2$ & Kac, norm & $(4,5)$ vs.\ $(9,1)$ & $28 / 27$ & $1$ & $1/5$ & $\BTwoKacNormRootOne,\; \BTwoKacNormRootTwo$ \\
$B_2$ & $U_q$, norm & $(8,10)$ vs.\ $(18,2)$ & $60 / 59$ & $1$ & $1/20$ & $\BTwoUqNormRootOne,\; \BTwoUqNormRootTwo$ \\
\addlinespace
$G_2$ & Kac, unnorm & $(3,12)$ vs.\ $(20,2)$ & $134 / 134$ & $0$ & $1/125$ & $\GTwoKacUnnormRootOne,\; \GTwoKacUnnormRootTwo$ \\
$G_2$ & $U_q$, unnorm & $(9,36)$ vs.\ $(60,6)$ & $414 / 414$ & $0$ & $1/1200$ & $\GTwoUqUnnormRootOne,\; \GTwoUqUnnormRootTwo$ \\
$G_2$ & Kac, norm & $(10,6)$ vs.\ $(18,1)$ & $114 / 113$ & $1$ & $1/10$ & $\GTwoKacNormRootOne,\; \GTwoKacNormRootTwo$ \\
$G_2$ & $U_q$, norm & $(30,18)$ vs.\ $(54,3)$ & $354 / 353$ & $1$ & $1/100$ & $\GTwoUqNormRootOne,\; \GTwoUqNormRootTwo$ \\
\bottomrule
\end{tabular}
\end{table}

\begin{figure}[t]
\centering
\includegraphics[width=\textwidth]{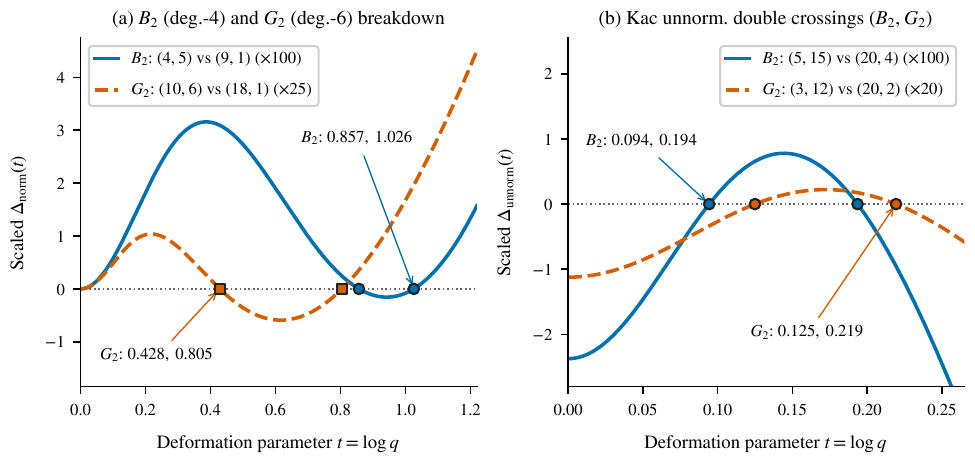}
\caption{Certified Kac principal specialization double crossings in the multiply laced rank~$2$ simple Lie algebras $B_2 \cong C_2$ and $G_2$ from Lemma~\ref{lem:nsl_rank2_fiber}, with exact simple roots certified by Descartes' rule; Table~\ref{tab:rank2_nsl} lists all eight certified Kac and $U_q(\mathfrak{g})$ witnesses.}
\label{fig:rank2_nsl}
\end{figure}

Figure~\ref{fig:rank2_nsl} plots the certified Kac $B_2$ and $G_2$ double-crossing curves.
Combining Section~\ref{sec:rank2_sl}, Theorem~\ref{thm:semisimple_sign_words}(iv), and Lemma~\ref{lem:nsl_rank2_fiber} yields our main classification theorem.

\needspace{14\baselineskip}
\begin{theorem}[Complete classification of single-crossing and endpoint-determined complex semisimple Lie algebras]\label{thm:semisimple_classification}
Let $\mathfrak{g}$ be a complex semisimple Lie algebra of rank $r \ge 1$.
Fix either Kac's principal specialization $\chi_\lambda^{\mathrm{pr}}$ or the $U_q(\mathfrak{g})$ quantum dimension $\dim_q V(\lambda)$, writing $\Sigma, Q_{\mathrm{tot}}$ for Kac and $\widetilde{\Sigma}, \widetilde{Q}_{\mathrm{tot}}$ for $\dim_q$.
The following six statements are equivalent:
\begin{enumerate}[label=(\roman*), leftmargin=1.8em]
  \item \emph{Unnormalized single-crossing law.} Every pair $\lambda, \nu \in P_+(\mathfrak{g})$ with distinct specializations has at most one unnormalized crossing on $q > 1$.

  \item \emph{Normalized single-crossing law.} Every pair $\lambda, \nu \in P_+(\mathfrak{g})$ with distinct specializations has at most one normalized crossing on $q > 1$.

  \item \emph{Endpoint-sign normalized dominance.} For all $\lambda, \nu \in P_+(\mathfrak{g})$ with distinct specializations, $\Delta_{\mathrm{norm}}(t) \ge 0$ for all $t > 0$ if and only if $s_+(\Delta_{\mathrm{norm}}, 0) = s_\infty(\Delta_{\mathrm{norm}}) = +1$.

  \item \emph{Leading-invariant normalized dominance.} For all $\lambda, \nu \in P_+(\mathfrak{g})$, $\Delta_{\mathrm{norm}}(t) \ge 0$ for all $t > 0$ if and only if $\Sigma(\lambda) \ge \Sigma(\nu)$ and $Q_{\mathrm{tot}}(\lambda) \ge Q_{\mathrm{tot}}(\nu)$.

  \item \emph{Endpoint-sign and leading-invariant unnormalized dominance.} For all $\lambda, \nu \in P_+(\mathfrak{g})$ with distinct specializations, $\Delta_{\mathrm{unnorm}}(t) \ge 0$ for all $t > 0$ holds if and only if $s_+(\Delta_{\mathrm{unnorm}}, 0) = s_\infty(\Delta_{\mathrm{unnorm}}) = +1$, and likewise for all $\lambda, \nu \in P_+(\mathfrak{g})$ if and only if $\Sigma(\lambda) \ge \Sigma(\nu)$ and $\dim V(\lambda) \ge \dim V(\nu)$.

  \item \emph{Simply laced rank at most $2$.} $\mathfrak{g} \in \{A_1,\; A_1 \times A_1,\; A_2\}$.
\end{enumerate}
\end{theorem}

\begin{proof}
(vi) $\Rightarrow$ (i)--(v): For $A_1$ ($\mathfrak{sl}_2$), $\sinh((m+1)t/2)/\sinh(t/2)$ and $\Phi_0((m+1)t)$ are strictly increasing in $m$ for all $t > 0$, giving $0$ crossings and immediate equivalence of all endpoint conditions.
For $A_2$ and $A_1 \times A_1$, Theorems~\ref{thm:a2_unnorm} and~\ref{thm:a2_norm_unimodal} and Proposition~\ref{prop:a1xa1_complete} establish (i)--(v), including all ties: in the normalized case, under $Q_1 = Q_2$ with $(S_1, Q_1) \neq (S_2, Q_2)$, the leading nonzero term as $t \to 0^+$ has sign $\sgn(S_1 - S_2)$ at order $t^6$ by Lemma~\ref{lem:a2_weierstrass} in $A_2$ and at order $t^4$ by Proposition~\ref{prop:a1xa1_complete} in $A_1 \times A_1$, while under $S_1 = S_2$ the constant term $\log(D_2/D_1)$ matches $\sgn(Q_1 - Q_2)$.
In the unnormalized height-tie case $S_1 = S_2$ with $D_1 \ge D_2$, strict monotonicity of $b(S - b)$ on $(0, S/2]$ (and of $abS = S b(S - b)$ in $A_2$) forces $b_1 > b_2$ for distinct pairs, hence $\Delta_{\mathrm{unnorm}}(t) > 0$ for all $t > 0$ by Theorem~\ref{thm:a2_unnorm}(i) and Proposition~\ref{prop:a1xa1_complete}(i).

(j) $\Rightarrow$ (vi) independently for every $j \in \{\text{(i)}, \text{(ii)}, \text{(iii)}, \text{(iv)}, \text{(v)}\}$: Suppose $\mathfrak{g} \notin \{A_1, A_1 \times A_1, A_2\}$.
If $\rank(\mathfrak{g}) \ge 3$, covering all irreducible algebras $A_r$ for $r \ge 3$, $B_r$ and $C_r$ for $r \ge 3$, $D_r$ for $r \ge 4$, $E_6$, $E_7$, $E_8$, $F_4$, and every reducible semisimple algebra of rank at least $3$, then Theorem~\ref{thm:semisimple_sign_words}(iv) constructs integral weights satisfying strict leading-invariant inequalities and strict positive dominance near both endpoints yet $\Delta_M(t_0/M) < 0$, producing at least two crossings and refuting (i)--(v) simultaneously.
If $\rank(\mathfrak{g}) = 2$ and $\mathfrak{g}$ is not simply laced, then $\mathfrak{g} \in \{B_2 \cong C_2, G_2\}$.
By the $(1 + \varepsilon)$ perturbation bridge applied to the four directly checkable tie pairs of Lemma~\ref{lem:nsl_rank2_fiber}(ii), every such algebra and specialization admits integral dominant weight pairs with strict leading-invariant inequalities and strict positive dominance near both endpoints yet a negative interior value, yielding at least two crossings and refuting (i)--(v) purely analytically; independently, the eight compact witnesses of Lemma~\ref{lem:nsl_rank2_fiber}(i) and Table~\ref{tab:rank2_nsl} (swapping the weights whenever both endpoint signs are negative) have exact simple root count $2$ and refute (i)--(v) directly.
\end{proof}

\section{Rank~\texorpdfstring{$3$}{3} geometry in \texorpdfstring{$\mathrm{SU}(4)$}{SU(4)}: criterion separation and three simple crossings}\label{sec:su4}

We now examine type $A_3$, corresponding to $\mathfrak{sl}_4$, in detail, where shifted simple root gaps $(a, b, c) \in \mathbb{Z}_{\ge 1}^3$ generate the six-element height multiset $G(a, b, c) = \{a, b, c, a+b, b+c, a+b+c\}$.
Let $\mathcal{P}_{A_3}$ denote the set of all pairs $(G_1, G_2)$ arising from dominant integral weights of $\mathrm{SU}(4)$, and define the global normalized positivity locus
\[
  \mathcal{G}^+_{A_3} := \bigl\{(G_1, G_2) \in \mathcal{P}_{A_3} : \Delta_{\mathrm{norm}}(t) \ge 0\;\;\forall\, t > 0\bigr\}.
\]
Inside $\mathcal{P}_{A_3}$, consider four classical sufficient subsets for membership in $\mathcal{G}^+_{A_3}$:
\begin{itemize}[leftmargin=1.6em]
  \item \emph{Criterion $\Cwsub$, weak submajorization:} $G_2 \prec_w G_1$.
  Since $\Phi_0$ is strictly increasing and strictly convex for $x > 0$, Karamata's inequality~\cite{MarshallOlkinArnold2011} yields $\Cwsub \subseteq \mathcal{G}^+_{A_3}$; equivalently, setting $a = G_2$ and $b = G_1$ in Albania and Nagisa~\cite[Theorem~2.8]{AlbaniaNagisa2017} shows that the normalized reciprocal product $e^{-\Delta_{\mathrm{norm}}(t)}$ is positive definite and in fact infinitely divisible, whence $e^{-\Delta_{\mathrm{norm}}(t)} \le 1$ and $\Delta_{\mathrm{norm}}(t) \ge 0$.

  \item \emph{Criterion $\Csq$, squared weak supermajorization:} $G_1^{\odot 2} \prec^w G_2^{\odot 2}$, meaning the sum of the $k$ smallest squares in $G_1$ is at least that in $G_2$ for $1 \le k \le 6$.
  Since $u \mapsto \Phi_0(\sqrt{u}) = \sum_{k=1}^\infty \log(1 + u/(4\pi^2 k^2))$ is strictly increasing and strictly concave for $u > 0$, Karamata's inequality gives $\Csq \subseteq \mathcal{G}^+_{A_3}$.

  \item \emph{Criterion $\Cfloor$, Landau pointwise floor dominance:} $N_{G_1}(y) \ge N_{G_2}(y)$ for all $y > 0$, equivalently $\Psi(G_1, G_2) \ge 0$ pointwise on $(0, R]$, following Landau's factorial-ratio criterion~\cite{Landau1900} as formulated in Bober~\cite[Theorem~3.1 and Lemma~3.2]{Bober2009}.
  Proposition~\ref{prop:stieltjes_integral} gives $\Cfloor \subseteq \mathcal{G}^+_{A_3}$.

  \item \emph{Criterion $\Cesym$, Sra elementary symmetric polynomial dominance:} setting $E_G(z) := \prod_{g \in G}(1 + g^2 z) = \sum_{k=0}^6 e_k(G^{\odot 2}) z^k$, require $e_k(G_1^{\odot 2}) \ge e_k(G_2^{\odot 2})$ for every $1 \le k \le 6$~\cite[Proposition~2.1]{Sra2018}.
  By the Weierstrass product $\exp(\Delta_{\mathrm{norm}}(t)) = \prod_{k=1}^\infty E_{G_1}(t^2/(4\pi^2 k^2))/E_{G_2}(t^2/(4\pi^2 k^2))$, termwise coefficient dominance immediately implies $\Cesym \subseteq \mathcal{G}^+_{A_3}$.
\end{itemize}

Moreover, $\Csq \subseteq \Cesym$: writing sorted squared vectors $u_1 \le \dots \le u_6$ for $G_1^{\odot 2}$ and $v_1 \le \dots \le v_6$ for $G_2^{\odot 2}$ with $\Delta_S := \sum_{j=1}^6 u_j - \sum_{j=1}^6 v_j \ge 0$, the vector $v' := (v_1, \dots, v_5, v_6 + \Delta_S)$ satisfies ordinary majorization $u \prec v'$.
Since $e_1(u) = \sum u_i$ is constant on equal-sum slices and every $e_k$ for $k \ge 2$ satisfies $(\partial_i - \partial_j) e_k(u) = (u_j - u_i) e_{k-2}(u_{\widehat{i,j}})$ on $\mathbb{R}_{>0}^6$, so that $(u_i - u_j)(\partial_i - \partial_j) e_k(u) \le 0$, each $e_k$ is Schur-concave and coordinatewise increasing on $\mathbb{R}_{>0}^6$~\cite{MarshallOlkinArnold2011}, yielding $e_k(u) \ge e_k(v') \ge e_k(v)$ for all $1 \le k \le 6$.

Whereas Lemma~\ref{lem:k2_floor} proves $\Cfloor \subseteq \Cwsub$ for $2$-element and $A_2$ multisets yet separates $\Cfloor \not\subseteq \Cwsub$ on general $5$-element multisets, inside $\mathcal{P}_{A_3}$ (and indeed on all real positive gap triples in $\mathbb{R}_{>0}^3$) the inclusion $\Cfloor \subsetneq \Cwsub$ holds without restriction alongside $\Csq \subsetneq \Cesym$, yielding two strictly nested, mutually incomparable chains inside $\mathcal{G}^+_{A_3}$.

\begin{theorem}[$\mathrm{SU}(4)$ normalized double crossings, exact two-tower poset, and closure separation]\label{thm:su4_cone_separation}
In type $A_3$, corresponding to $\mathrm{SU}(4)$:
\begin{enumerate}[label=(\roman*), leftmargin=1.8em]
  \item \emph{Normalized double crossing and equal-degree Schur lift.} The shifted gap pair $(2, 4, 4)$ versus $(1, 6, 2)$ satisfies $\Sigma_1 = 34 > 33 = \Sigma_2$ and $Q_{\mathrm{tot}, 1} = 236 > 235 = Q_{\mathrm{tot}, 2}$, yet $\Delta_{\mathrm{norm}}(t)$ has exactly two simple positive crossings on $t > 0$; via Lemma~\ref{lem:gap_scaling}(ii) with $\kappa = 4$, it lifts to degree $\SUFourNormTwoCrossDeg$ equal-degree Schur partitions crossing twice at $t/4$ (Table~\ref{tab:su4_witnesses}).

  \item \emph{Exact two-tower poset inside $\mathcal{G}^+_{A_3}$.} Across all pairs in $\mathcal{P}_{A_3}$, the four criteria form two strictly nested, mutually incomparable chains inside global normalized positivity:
  \[
    \Cfloor \subsetneq \Cwsub \subsetneq \mathcal{G}^+_{A_3}, \qquad \Csq \subsetneq \Cesym \subsetneq \mathcal{G}^+_{A_3}, \qquad \Cwsub, \Cfloor \parallel \Csq, \Cesym.
  \]
  Here $\Cfloor \subseteq \Cwsub$ holds without restriction on all positive real $A_3$ gap triples in $\mathbb{R}_{>0}^3$ (Proposition~\ref{prop:a3_floor_wsub}).
  All strict inclusions and cross-tower incomparabilities are witnessed in Table~\ref{tab:su4_witnesses} and Appendix~\ref{app:pos} by $(1, 5, 1)$ versus $(2, 1, 5)$, $(1, 3, 4)$ versus $(1, 5, 1)$, $(1, 1, 5)$ versus $(2, 2, 2)$, $(1, 5, 3)$ versus $(1, 1, 7)$, $(1, 2, 3)$ versus $(1, 1, 4)$, and the $\Cfloor$-positive pairs $(1, 1, 5)$ versus $(1, 2, 3)$ and $(1, 1, 4)$ versus $(1, 2, 2)$.

  \item \emph{Separation from the transitive closure over $\mathbb{R}_{>0}^6$.} Whereas $(1, 5, 1)$ versus $(2, 1, 5)$ admits the length-$2$ chain $G_1 \ge_{\Cwsub} \{1, 2, 5, 5, 6, 7\} \ge_{\Csq} G_2$, the equal-sum pair $(1, 4, 1)$ versus $(3, 1, 3)$ ($\Sigma = 22$, degree $\SUFourClosureLiftDeg$ lift in Table~\ref{tab:su4_witnesses}) lies strictly in $\mathcal{G}^+_{A_3}$ yet outside the transitive closure of $\Cwsub \cup \Csq \cup \Cfloor \cup \Cesym$ even over arbitrary $6$-element multisets in $\mathbb{R}_{>0}^6$.
\end{enumerate}
\end{theorem}

\begin{proof}
Convert each comparison to its exact integer polynomial $P(x) \in \mathbb{Z}[x]$ in $x = 2\cosh(t/2) - 2 > 0$ via the Chebyshev expansion of Lemma~\ref{lem:nsl_rank2_fiber}, summarized in Table~\ref{tab:su4_witnesses}; all eight exact primitive positive coefficient lists for Parts~(ii)--(iii) and the crossing certificate for Part~(i) are printed explicitly in Appendices~\ref{app:pos}--\ref{app:cross}.

(i) For $(2, 4, 4)$ versus $(1, 6, 2)$, $P(x)$ has original degree $28$, $\ord_{x=0} P = 1$, reduced degree $27$, exact Descartes variation $V_{\mathrm{Desc}}(P) = 2$, and exact signs $(+, -, +)$ at $(0^+, \frac{1}{10}, +\infty)$.
By the Intermediate Value Theorem and Descartes' rule of signs, $P$ has exact simple positive root count $2$, and Lemma~\ref{lem:gap_scaling}(ii) with $\kappa = 4$ gives the equal-degree lift $\lambda = (37, 30, 15, 0)$ versus $\mu = (36, 33, 10, 3)$ of degree $\SUFourNormTwoCrossDeg$.

(ii) \emph{Witness separation.} Membership or failure in $\Cwsub$, $\Csq$, and $\Cesym$ follows by direct integer comparison of sorted prefix sums of $G_i$, $G_i^{\odot 2}$, and the coefficients of $E_{G_i}(z)$, all computed from the gaps in Table~\ref{tab:su4_witnesses}, which records the outcomes.
Because $\Sigma_1 \ge \Sigma_2$ and all heights are positive integers, integer-shift periodicity $\lfloor (k + v) g \rfloor = kg + \lfloor vg \rfloor$ reduces global floor dominance over $v = 1/y > 0$ to the finite breakpoint set $\{0\} \cup \{k/g : g \in G_1 \cup G_2,\; 1 \le k < g\} \subset [0, 1)$.
Direct integer evaluation witnesses failure of $\Cfloor$ at $y \in \{8, 6, 2, 7, 4\}$ for the first five separation pairs and confirms $N_{G_1}(1/v) \ge N_{G_2}(1/v)$ at every breakpoint for both $(1, 1, 5)$ versus $(1, 2, 3)$ and $(1, 1, 4)$ versus $(1, 2, 2)$.
Factoring out $x$ leaves reduced integer polynomials $P(x)/x$ of degrees $\SUFourFourCritDegRed, \SUFourConeCDeg, 15, 25, 13, 15, 12$ from original degrees $\SUFourFourCritDegOrig, 21, 16, 26, 14, 16, 13$, each with zero coefficient sign changes and strictly positive coefficients in Appendix~\ref{app:pos}; for $(1, 5, 1)$ versus $(2, 1, 5)$, every unreduced coefficient of $P(x)/x$ is at least $\SUFourFourCritMinCoeffUnred$.
Hence $P(x) > 0$ for all $x > 0$, while Proposition~\ref{prop:stieltjes_integral} gives positivity for the two $\Cfloor$-positive witnesses independently.

\emph{Unconditional inclusion $\Cfloor \subseteq \Cwsub$ on $\mathcal{P}_{A_3}$ and $\mathbb{R}_{>0}^3$.}
Orienting any real positive $A_3$ gap triples $(a_s, b_s, c_s) \in \mathbb{R}_{>0}^3$ ($s \in \{1, 2\}$) so $a_s \le c_s$ gives $h_1 < 2h_2$, $h_1 \le 2h_3$, $S_4(G) = 2h_1 + \max(h_2, 2b)$, and $S_5(G) = 3h_1 + \max(b - a, 0)$.
Prefixes $1, 2, 3, 6$ follow immediately from $N_{G_1} \ge N_{G_2}$ at $k_1, k_2, k_3$ and $y \to 0^+$, and prefix $4$ follows by testing $y = b_2$.
In the sole nontrivial prefix-$5$ regime ($b_2 > a_2$ and $\min(a_1, b_1) > a_2$), rescaling by $1/b_2$ and writing $c_2 = j + \theta$ ($j = \lfloor c_2 \rfloor \in \mathbb{Z}_{\ge 0}$, $\theta \in [0, 1)$), we eliminate every candidate via five explicit test scales $y_1 = 1$, $y_2 = \min(1, k_1/(j+2))$, $y_3 = c_2/(j+1)$, $y_4 = k_1/(j+3)$, and $y_5 = h_1/(j+4) + \varepsilon$; the $j = 0$ case splits off because $y_3 = \theta$ can drop below $1/2$.
Because the argument uses no integrality, Proposition~\ref{prop:a3_floor_wsub} in Appendix~\ref{app:floor_proof} proves $\Cfloor \subseteq \Cwsub$ across all of $\mathbb{R}_{>0}^3$ (and hence $\mathcal{P}_{A_3}$), tabulating all five scales and all $\SUFourFloorIdCount$ exact linear identities for direct hand verification.

(iii) For $(1, 4, 1)$ versus $(3, 1, 3)$, direct arithmetic shows $G_1 = \{1, 1, 4, 5, 5, 6\}$, $G_2 = \{1, 3, 3, 4, 4, 7\}$, $\Sigma_1 = \Sigma_2 = 22$, and $Q_{\mathrm{tot}, 1} = 104 > 100 = Q_{\mathrm{tot}, 2}$.
Criterion $\Cwsub$ fails at prefix $1$ ($6 < 7$), $\Csq$ fails at prefix $2$ ($1^2 + 1^2 < 1^2 + 3^2$), $\Cfloor$ fails at $y = 7$ ($0 < 1$), and $\Cesym$ fails at $z^5$ ($-608{,}300$) and $z^6$ ($-656{,}064$).
In $x = 2\cosh(t/2) - 2$, $P(x)$ has $\deg_{\mathrm{orig}} = \SUFourClosureDegOrig$, $\ord_{x=0} P = 1$, $\deg_{\mathrm{red}} = \SUFourClosureDegRed$, and $V_{\mathrm{Desc}}(P) = 0$ with every unreduced coefficient of $P(x)/x$ at least $\SUFourClosureMinCoeffUnred$ (Appendix~\ref{app:pos}), proving global positivity on $(0, \infty)$.

Now suppose for contradiction that there exists a finite chain $G_1 = H^{(0)} \ge_{\mathcal{R}_1} H^{(1)} \ge_{\mathcal{R}_2} \dots \ge_{\mathcal{R}_k} H^{(k)} = G_2$ in $\mathbb{R}_{>0}^6$ with each $\mathcal{R}_j \in \{\Cwsub, \Csq, \Cfloor, \Cesym\}$.
For any finite positive real multisets $H, H'$ of equal cardinality, expanding $\Phi_0(gt) = \frac{1}{2}gt - \log(gt) + O(e^{-gt})$ gives $\Delta_{\mathrm{norm}}(t) = \frac{1}{2}(\Sigma(H) - \Sigma(H'))t - \log(D(H)/D(H')) + o(1)$ as $t \to \infty$.
Since every criterion implies $\Delta_{\mathrm{norm}} \ge 0$ on $(0, \infty)$ (by Proposition~\ref{prop:stieltjes_integral} for $\Cfloor$ on $\mathbb{R}_{>0}^6$) and hence $\Sigma(H^{(j-1)}) \ge \Sigma(H^{(j)})$, the endpoint equality $\Sigma(G_1) = \Sigma(G_2) = 22$ forces $\Sigma(H^{(j)}) = 22$ for every $0 \le j \le k$.
For any single step $H \ge_{\mathcal{R}} H'$ with $\Sigma(H) = \Sigma(H')$:
\begin{itemize}[leftmargin=1.4em]
  \item If $\mathcal{R} \in \{\Cesym, \Csq\}$ (recall $\Csq \subseteq \Cesym$), then $E_H(z) \ge E_{H'}(z)$ for all $z > 0$; integrating against $z^{-3/2}\,dz$ via the Mellin identity $\int_0^\infty \log(1 + g^2 z) z^{-3/2}\,dz = 2\pi g$ yields
  \[
    0 \le \int_0^\infty \log\!\left(\frac{E_H(z)}{E_{H'}(z)}\right) z^{-3/2}\,dz = 2\pi\bigl(\Sigma(H) - \Sigma(H')\bigr) = 0,
  \]
  forcing $E_H \equiv E_{H'}$ and hence $H = H'$.

  \item If $\mathcal{R} = \Cfloor$, then $f(v) := N_H(1/v) - N_{H'}(1/v) \ge 0$ on $(0, \infty)$.
  Writing $\lfloor gv \rfloor = gv - \{gv\}$ and using $\Sigma(H) = \Sigma(H')$, termwise integration gives
  \[
    \int_0^T f(v)\,dv = \sum_{h' \in H'} \frac{\beta(h' T)}{h'} - \sum_{h \in H} \frac{\beta(h T)}{h}, \qquad \beta(u) := \frac{1}{2}\bigl(\{u\}^2 - \{u\}\bigr),
  \]
  where $\beta$ is the $0$-anchored periodic Bernoulli antiderivative satisfying $\beta'(u) = \{u\} - \frac{1}{2}$ almost everywhere, and the constant terms cancel because $|H| = |H'| = 6$.

  By Dirichlet's simultaneous approximation theorem applied to the finite real tuple $H \cup H'$ of cardinality $d \le 12$, for every integer $M \ge 1$ there exists $1 \le T_M \le M^d$ with $\max_{g \in H \cup H'} \|T_M g\|_{\mathbb{R}/\mathbb{Z}} \le 1/M$.
  Either some integer $T \ge 1$ satisfies $\|T g\|_{\mathbb{R}/\mathbb{Z}} = 0$ for all $g$, giving $\int_0^{MT} f(v)\,dv = 0$ as $M \to \infty$, or the approximating integers diverge $T_M \to \infty$ as $M \to \infty$; in either case $\int_0^{T_M} f(v)\,dv \to 0$ along a divergent sequence $T_M \to \infty$.
  Since $f \ge 0$ is right-continuous, $N_H(y) = N_{H'}(y)$ for all $y > 0$, and inductively peeling the largest positive jump yields $H = H'$.
\end{itemize}
Therefore every nontrivial step in the chain must belong to $\Cwsub$; by transitivity of weak submajorization, $G_2 \prec_w G_1$, contradicting $\max G_1 = 6 < 7 = \max G_2$.
\end{proof}

Because Theorem~\ref{thm:semisimple_sign_words}(i) guarantees $r - 1 = 2$ reversals in rank $3$ while Paget and Wildon~\cite{PagetWildon2021} showed that no nondual equalities exist for $n \le 5$, it is natural to ask both whether $A_3$ can exceed two crossings and what geometric mechanism drives any such excess.
The next theorem answers both questions: first by a purely analytic three-invariant unfolding across four scales, and second by exact Descartes certificates establishing exact simple positive root count $3$ in both normalizations.

\begin{theorem}[Three positive crossings in $\mathrm{SU}(4)$ surpassing $r - 1 = 2$]\label{thm:su4_triple_crossings}
In type $A_3$, corresponding to $\mathrm{SU}(4)$:
\begin{enumerate}[label=(\roman*), leftmargin=1.8em]
  \item \emph{Purely analytic triple-crossing unfolding via three-invariant collisions.} Even without nondual homometric pairs, $A_3$ admits distinct nondual shifted gap pairs matching three independent asymptotic invariants with nonvanishing $3 \times 3$ Jacobian:
  \begin{itemize}[leftmargin=1.4em]
    \item \emph{Normalized collision:} $\mathbf{x}^{(0)} = (5, 4, 13)$ versus $\mathbf{y} = (10, 1, 12)$ matches $\Sigma = 70$, $p_2 = 1{,}064$, and $p_4 = 353{,}780$, separates at order $t^6$ via $p_{6, 1} - p_{6, 2} = -15{,}724{,}800$ giving $\Delta_{\mathrm{norm}}(t) = -\frac{260}{3} t^6 + O(t^8) < 0$, and has Jacobian $\det\frac{\partial(\Sigma, p_2, p_4)}{\partial(a, b, c)}\big|_{\mathbf{x}^{(0)}} = \SUFourJetNormJac \neq 0$.

    \item \emph{Unnormalized collision:} $\mathbf{x}^{(0)} = (3, 11, 4)$ versus $\mathbf{y} = (9, 2, 10)$ matches $D = 498{,}960$, $\Sigma = 65$, and $p_2 = 891$, separates at order $t^4$ via $p_{4, 1} - p_{4, 2} = -37{,}440$ giving $\Delta_{\mathrm{unnorm}}(t) = 13 t^4 + O(t^6) > 0$, and has Jacobian $\det\frac{\partial(D, \Sigma, p_2)}{\partial(a, b, c)}\big|_{\mathbf{x}^{(0)}} = \SUFourJetUnnormJac \neq 0$.
  \end{itemize}
  Unfolding either collision in three nested stages via the Inverse Function Theorem yields integral dominant weights and equal-degree Schur partitions with at least three positive crossings on $q > 1$.

  \item \emph{Certified exact simple unnormalized triple crossing.} The shifted gap pair $(18, 78, 3)$ versus $(67, 43, 2)$ lifts directly with $\kappa = 1$ to the equal-degree Schur partitions $\lambda = (96, 79, 2, 0)$ versus $\mu = (115, 49, 7, 6)$ of degree $177$, with exact simple positive root count $3$ at $t \approx \SUFourTripleUnnormRootOne, \SUFourTripleUnnormRootTwo, \SUFourTripleUnnormRootThree$.

  \item \emph{Certified exact simple normalized triple crossing.} The primitive shifted gap pair $(27, 50, 67)$ versus $(55, 22, 76)$ has exact simple positive root count $3$ at $t \approx \SUFourTripleNormRootOne, \SUFourTripleNormRootTwo, \SUFourTripleNormRootThree$, and lifts via Lemma~\ref{lem:gap_scaling}(ii) with $\kappa = 4$ to equal-degree Schur partitions $\lambda = (573, 466, 267, 0)$ versus $\mu = (610, 391, 304, 1)$ of degree $1{,}306$ crossing at $t/4$.
\end{enumerate}
\end{theorem}

\begin{proof}
(i) Recall the convergent Maclaurin series $\Phi_0(u) = \sum_{m=1}^\infty \frac{B_{2m}}{(2m)(2m)!} u^{2m} = \frac{u^2}{24} - \frac{u^4}{2880} + \frac{u^6}{181440} + O(u^8)$, with alternating Bernoulli signs $B_2 = \frac{1}{6}$, $B_4 = -\frac{1}{30}$, and $B_6 = \frac{1}{42}$.
For $\mathbf{x} = (a, b, c) \in \mathbb{R}_{>0}^3$ with height multiset $G(\mathbf{x}) = \{a, b, c, a+b, b+c, a+b+c\}$, set $\Sigma(\mathbf{x}) := \sum g$, $p_{2m}(\mathbf{x}) := \sum g^{2m}$, and $D(\mathbf{x}) := \prod g$.

In the normalized case, $G(5, 4, 13) = \{4, 5, 9, 13, 17, 22\}$ and $G(10, 1, 12) = \{1, 10, 11, 12, 13, 23\}$ share $p_0 := (\Sigma, p_2, p_4) = (70, 1{,}064, 353{,}780)$ while $p_{6, 1} = 142{,}895{,}444$ and $p_{6, 2} = 158{,}620{,}244$, giving $\Delta_{\mathrm{norm}}(\mathbf{x}^{(0)}, \mathbf{y}; t) = -\frac{260}{3} t^6 + O(t^8) < 0$ near $0^+$.
Fix a small $t_2 > 0$ with $\Delta_{\mathrm{norm}}(\mathbf{x}^{(0)}, \mathbf{y}; t_2) < 0$.
Since $\Psi_{\mathrm{norm}} := (\Sigma, p_2, p_4)$ has $\det D\Psi_{\mathrm{norm}}(\mathbf{x}^{(0)}) = \SUFourJetNormJac \neq 0$, the Inverse Function Theorem gives a smooth local inverse $\Psi_{\mathrm{norm}}^{-1}$ near $p_0$.
Hold $\mathbf{y}$ fixed and perturb $\mathbf{x}^{(0)}$ in three nested stages with $0 < \varepsilon_3 \ll \varepsilon_2 \ll \varepsilon_1 \ll 1$:
\begin{enumerate}[label=\arabic*., leftmargin=1.6em]
  \item Set $\mathbf{x}^{(1)} := \Psi_{\mathrm{norm}}^{-1}\bigl(p_0 + (\varepsilon_1, 0, 0)\bigr)$ so continuity preserves $\Delta_{\mathrm{norm}}(\mathbf{x}^{(1)}, \mathbf{y}; t_2) < 0$.
  Since $\Sigma(\mathbf{x}^{(1)}) - \Sigma(\mathbf{y}) = \varepsilon_1 > 0$, we have $\Delta_{\mathrm{norm}}(\mathbf{x}^{(1)}, \mathbf{y}; t) \to +\infty$ as $t \to \infty$; fix $t_3 > t_2$ with $\Delta_{\mathrm{norm}}(\mathbf{x}^{(1)}, \mathbf{y}; t_3) > 0$.

  \item Set $\mathbf{x}^{(2)} := \Psi_{\mathrm{norm}}^{-1}\bigl(p_0 + (\varepsilon_1, 0, -\varepsilon_2)\bigr)$ preserving the strict signs at $t_2, t_3$.
  Because $p_2(\mathbf{x}^{(2)}) = p_2(\mathbf{y})$ and $p_4(\mathbf{x}^{(2)}) - p_4(\mathbf{y}) = -\varepsilon_2$, we have $\Delta_{\mathrm{norm}}(\mathbf{x}^{(2)}, \mathbf{y}; t) = \frac{\varepsilon_2}{2880} t^4 + O(t^6) > 0$ near $0^+$; fix $t_1 \in (0, t_2)$ with $\Delta_{\mathrm{norm}}(\mathbf{x}^{(2)}, \mathbf{y}; t_1) > 0$.

  \item Set $\mathbf{x}^{(3)} := \Psi_{\mathrm{norm}}^{-1}\bigl(p_0 + (\varepsilon_1, -\varepsilon_3, -\varepsilon_2)\bigr)$, preserving the signs at $t_1, t_2, t_3$.
  Now $\Delta_{\mathrm{norm}}(\mathbf{x}^{(3)}, \mathbf{y}; t) = -\frac{\varepsilon_3}{24} t^2 + O(t^4) < 0$ near $0^+$, giving $t_0 \in (0, t_1)$ with $\Delta_{\mathrm{norm}}(\mathbf{x}^{(3)}, \mathbf{y}; t_0) < 0$.
\end{enumerate}
Thus $(\mathbf{x}^{(3)}, \mathbf{y})$ attains four strict alternating signs $(-, +, -, +)$ at $t_0 < t_1 < t_2 < t_3$.
Approximating $\mathbf{x}^{(3)}$ in $\mathbb{Q}_{>0}^3$, clearing denominators, and applying Lemma~\ref{lem:gap_scaling}(ii) yields equal-degree Schur partitions with at least three crossings.

In the unnormalized case, $G(3, 11, 4) = \{3, 4, 11, 14, 15, 18\}$ and $G(9, 2, 10) = \{2, 9, 10, 11, 12, 21\}$ share $q_0 := (D, \Sigma, p_2) = (498{,}960, 65, 891)$.
Since $p_{4, 1} = 208{,}995 < 246{,}435 = p_{4, 2}$, we get $\Delta_{\mathrm{unnorm}}(\mathbf{x}^{(0)}, \mathbf{y}; t) = 13 t^4 + O(t^6) > 0$ near $0^+$.
Fix a small $t_2 > 0$ with $\Delta_{\mathrm{unnorm}}(\mathbf{x}^{(0)}, \mathbf{y}; t_2) > 0$.
Since $\Psi_{\mathrm{unnorm}} := (D, \Sigma, p_2)$ has $\det D\Psi_{\mathrm{unnorm}}(\mathbf{x}^{(0)}) = \SUFourJetUnnormJac \neq 0$, unfolding via $q_0 + (0, -\varepsilon_1, 0)$, then $q_0 + (0, -\varepsilon_1, -\varepsilon_2)$, and finally $q_0 + (\varepsilon_3, -\varepsilon_1, -\varepsilon_2)$ with $0 < \varepsilon_3 \ll \varepsilon_2 \ll \varepsilon_1 \ll 1$ produces four alternating signs $(+, -, +, -)$ at $0 < t_0 < t_1 < t_2 < t_3$, yielding equal-degree Schur partitions with at least three unnormalized crossings.

(ii)--(iii) In $x = 2\cosh(t/2) - 2 > 0$, exact integer polynomial expansion and exact rational Horner evaluation, summarized in Table~\ref{tab:su4_witnesses} and Appendix~\ref{app:cross}, yield:
\begin{itemize}[leftmargin=1.4em]
  \item For $(18, 78, 3)$ versus $(67, 43, 2)$ unnormalized: $\deg_{\mathrm{orig}} = \deg_{\mathrm{red}} = \SUFourTripleUnnormDeg$, $\ord_{x=0} P = 0$, exact Descartes variation $V_{\mathrm{Desc}}(P) = 3$, and exact signs $(+, -, +, -)$ at $(0^+, 10^{-3}, 400^{-1}, +\infty)$.
  \item For $(27, 50, 67)$ versus $(55, 22, 76)$ normalized: original degree $\deg_{\mathrm{orig}} = \SUFourTripleNormOrigDeg$, $\ord_{x=0} P = 1$, reduced degree $\deg_{\mathrm{red}} = \SUFourTripleNormDeg$, exact Descartes variation $V_{\mathrm{Desc}}(P) = 3$, and exact signs $(-, +, -, +)$ at $(0^+, 1600^{-1}, 400^{-1}, +\infty)$.
\end{itemize}
In each case, the Intermediate Value Theorem gives at least $3$ distinct positive roots while Descartes' rule of signs bounds the multiplicity-weighted root count above by $3$, proving exact simple positive root count $3$.
\end{proof}

\FloatBarrier
\begin{table}[htbp]
\centering
\caption{Certified rank-$3$ ($\mathrm{SU}(4)$) witnesses in $x = 2\cosh(t/2) - 2$ (Theorems~\ref{thm:su4_cone_separation} and~\ref{thm:su4_triple_crossings}). The top eight rows certify strict global positivity ($V_{\mathrm{Desc}} = 0$, every nonzero coefficient positive; exact primitive coefficient lists appear in Appendix~\ref{app:pos}, while the four lower bounds $\ge 408, 1{,}440, 540, 240$ refer to unreduced coefficients before dividing by $\gcd(D_1, D_2)$) separating criteria $\Cwsub$, $\Csq$, $\Cfloor$, $\Cesym$, their union $\mathcal{U} := \Cwsub \cup \Csq \cup \Cfloor \cup \Cesym$, and their transitive closure $\mathcal{U}^*$ over $\mathbb{R}_{>0}^6$ inside $\mathcal{G}^+_{A_3}$. Both $\Csq \setminus (\Cwsub \cup \Cfloor)$ rows are included because $(1, 5, 3); (1, 1, 7)$ lifts with $\kappa = 1$ to degree $|\lambda| = 18$ (Figure~\ref{fig:su4_cones_triple}(a)), whereas $(1, 2, 3); (1, 1, 4)$ has the smaller reduced degree ($13$ vs.\ $25$). The bottom three rows certify exact simple double and triple crossings via $V_{\mathrm{Desc}}$ and rational Horner evaluations. Column~4 records pass/fail (T/F) for $\Cwsub/\Csq/\Cfloor/\Cesym$; Lift $(\kappa, |\lambda|)$ denotes the scale factor $\kappa$ and equal partition size $|\lambda| = |\mu|$ from Lemma~\ref{lem:gap_scaling}.}
\label{tab:su4_witnesses}
\scriptsize
\setlength{\tabcolsep}{2.2pt}
\begin{tabular}{@{}llcccc>{\raggedright\arraybackslash}p{3.25cm}@{}}
\toprule
Role & Gaps $(\mathbf{x}; \mathbf{y})$ & Lift $(\kappa,|\lambda|)$ & w/s/f/e & $\deg_{\mathrm{o}}/\deg_{\mathrm{r}}$ & $\operatorname{ord}_0, V$ & Check / roots $t$ \\
\midrule
$\mathcal{G}^+ \setminus \mathcal{U}^*$ & $(1,4,1);\,(3,1,3)$ & $(2,\SUFourClosureLiftDeg)$ & F/F/F/F & $\SUFourClosureDegOrig / \SUFourClosureDegRed$ & $1, 0$ & $\ge \SUFourClosureMinCoeffUnred$;\; \mbox{$\Cfloor$: $y=7$} \\
$\mathcal{G}^+ \setminus \mathcal{U}$ & $(1,5,1);\,(2,1,5)$ & $(4,70)$ & F/F/F/F & $\SUFourFourCritDegOrig / \SUFourFourCritDegRed$ & $1, 0$ & $\ge \SUFourFourCritMinCoeffUnred$;\; \mbox{$\Cfloor$: $y=8$} \\
$\Cesym \setminus (\Cwsub\cup\Csq\cup\Cfloor)$ & $(1,3,4);\,(1,5,1)$ & $(4,70)$ & F/F/F/T & $21 / \SUFourConeCDeg$ & $1, 0$ & Pos.\ $x>0$;\; \mbox{$\Cfloor$: $y=6$} \\
$\Cwsub \setminus (\Csq\cup\Cfloor\cup\Cesym)$ & $(1,1,5);\,(2,2,2)$ & $(2,30)$ & T/F/F/F & $16 / 15$ & $1, 0$ & Pos.\ $x>0$;\; \mbox{$\Cfloor$: $y=2$} \\
$\Csq \setminus (\Cwsub\cup\Cfloor)$ & $(1,5,3);\,(1,1,7)$ & $(1,18)$ & F/T/F/T & $26 / 25$ & $1, 0$ & Pos.\ $x>0$;\; \mbox{$\Cfloor$: $y=7$} \\
$\Csq \setminus (\Cwsub\cup\Cfloor)$ & $(1,2,3);\,(1,1,4)$ & $(4,54)$ & F/T/F/T & $14 / 13$ & $1, 0$ & Pos.\ $x>0$;\; \mbox{$\Cfloor$: $y=4$} \\
$(\Cfloor\cap\Cwsub) \setminus (\Csq\cup\Cesym)$ & $(1,1,5);\,(1,2,3)$ & $(1,12)$ & T/F/T/F & $16 / 15$ & $1, 0$ & $\ge \SUFourBAOneNotATwoSMinCoeff$;\; $\Cfloor$ holds \\
$(\Cfloor\cap\Cwsub\cap\Cesym) \setminus \Csq$ & $(1,1,4);\,(1,2,2)$ & $(1,9)$ & T/F/T/T & $13 / 12$ & $1, 0$ & $\ge \SUFourBAOneSNotATwoMinCoeff$;\; $\Cfloor$ holds \\
\addlinespace
Norm.\ $2$-cross & $(2,4,4);\,(1,6,2)$ & $(4,\SUFourNormTwoCrossDeg)$ & F/F/F/F & $28 / 27$ & $1, 2$ & $x_0 = \frac{1}{10}$; $t \approx \SUFourNormTwoCrossRootOne, \SUFourNormTwoCrossRootTwo$ \\
Unnorm.\ $3$-cross & $(18,78,3);\,(67,43,2)$ & $(1,177)$ & n/a & $\SUFourTripleUnnormDeg / \SUFourTripleUnnormDeg$ & $0, 3$ & $\frac{1}{1000}, \frac{1}{400}$; $\SUFourTripleUnnormRootOne$, $\SUFourTripleUnnormRootTwo$, $\SUFourTripleUnnormRootThree$ \\
Norm.\ $3$-cross & $(27,50,67);\,(55,22,76)$ & $(4,1306)$ & F/F/F/F & $\SUFourTripleNormOrigDeg / \SUFourTripleNormDeg$ & $1, 3$ & $\frac{1}{1600}, \frac{1}{400}$; $\SUFourTripleNormRootOne$, $\SUFourTripleNormRootTwo$, $\SUFourTripleNormRootThree$ \\
\bottomrule
\end{tabular}
\end{table}

\begin{figure}[htbp]
\centering
\includegraphics[width=\textwidth]{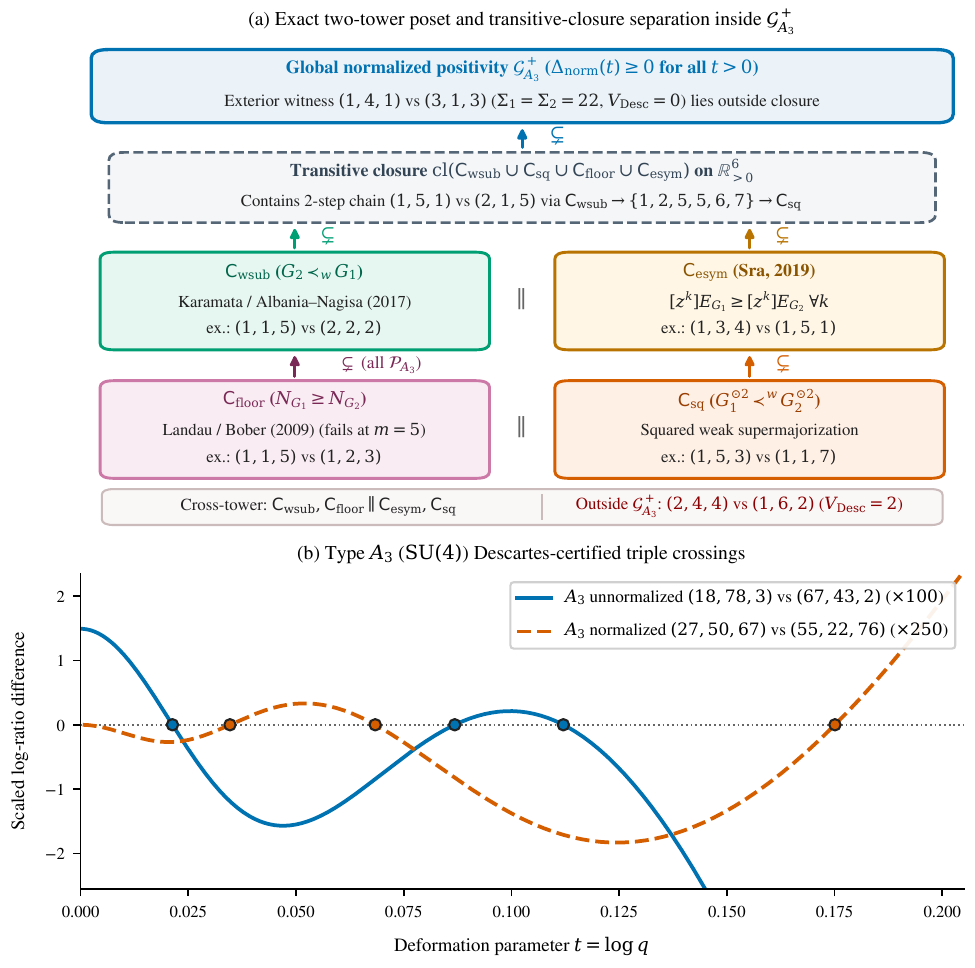}
\caption{Rank~$3$ geometry in $\mathrm{SU}(4)$ from Theorems~\ref{thm:su4_cone_separation} and~\ref{thm:su4_triple_crossings} and Table~\ref{tab:su4_witnesses}. Panel~(a): exact symmetric two-tower poset ($\Cfloor \subsetneq \Cwsub$ across all of $\mathcal{P}_{A_3}$ parallel to $\Csq \subsetneq \Cesym$) and transitive-closure separation inside $\mathcal{G}^+_{A_3}$, displaying one separating witness per criterion box and the exterior equal-sum witness $(1, 4, 1)$ versus $(3, 1, 3)$ above the closure; the closure is taken over $\mathbb{R}_{>0}^6$, and the arrow to $\mathcal{G}^+_{A_3}$ refers to its intersection with $\mathcal{P}_{A_3}$. Panel~(b): exact unnormalized and normalized triple crossings in $\mathrm{SU}(4)$ certified by Descartes' rule.}
\label{fig:su4_cones_triple}
\end{figure}

Figure~\ref{fig:su4_cones_triple} displays the proved two-tower poset of the four criteria alongside both $\mathrm{SU}(4)$ triple-crossing curves.

\section{Levi lifting, homometric perturbation doubling, and Weyl alternant upper bounds}\label{sec:homometric}

Let $C_{\max}^{\mathrm{un}}(A_{n-1})$ and $C_{\max}^{\mathrm{norm}}(A_{n-1})$ denote the supremum of the number of crossings for $q > 1$ over all pairs of dominant integral weights $\lambda, \nu \in P_+(\mathfrak{sl}_n)$ with distinct quantum dimensions $\dim_q V(\lambda) \not\equiv \dim_q V(\nu)$ in unnormalized and normalized comparisons, respectively; finiteness is established at the end of this section.
Theorem~\ref{thm:semisimple_sign_words}(i) yields the single-point lower bound $C_{\max}^{\mathrm{un}}(A_{n-1}), C_{\max}^{\mathrm{norm}}(A_{n-1}) \ge n - 2$.
We now show that perturbing around \emph{homometric} pairs of unequal weights sharing identical principal specializations asymptotically doubles this single-point lower bound to $2n - 4\sqrt{n} + 1$.

We establish a monotonicity lemma in rank via Levi embedding in type $A$.

\begin{lemma}[Type~$A$ Levi lifting and rank monotonicity]\label{lem:levi_lifting}
Let $n_0 \ge 2$.
If a pair of positive shifted-gap vectors in $\mathrm{SU}(n_0)$ realizes strict signs $(\epsilon_1, \dots, \epsilon_K) \in \{\pm 1\}^K$ at $0 < t_1 < \dots < t_K$, either unnormalized or normalized, then for every $n \ge n_0$ there exists a pair of integral shifted-gap vectors in $\mathrm{SU}(n)$ realizing the same strict signs at scaled points $t_i/(n_0 d)$ for a suitable integer denominator $d \in \mathbb{Z}_{\ge 1}$.
In particular, both $C_{\max}^{\mathrm{un}}(A_{n-1})$ and $C_{\max}^{\mathrm{norm}}(A_{n-1})$ are nondecreasing in $n$.
\end{lemma}

\begin{proof}
After a small rational approximation preserving the $K$ strict signs and clearing a common positive integer denominator $d$, which scales the sample points to $t_i/d$, convert the integral $\mathrm{SU}(n_0)$ gap vectors to strictly increasing integer point sets $X_0, Y_0 \subset \mathbb{Z}$ of size $n_0$.
Apply the affine shifts $u \mapsto n_0 u - \sum_{a \in X_0} a$ to $X_0$ and $v \mapsto n_0 v - \sum_{b \in Y_0} b$ to $Y_0$ to obtain strictly increasing centered integer sets $X = \{p_1 < \dots < p_{n_0}\}$ and $Y = \{q_1 < \dots < q_{n_0}\}$ with $\sum_{i=1}^{n_0} p_i = \sum_{i=1}^{n_0} q_i = 0$, scaling $t_i/d$ to $t_i/(n_0 d)$.

For an integer $L > M_0 := \max_i(|p_i|, |q_i|)$, set $C_L := \{L, 2L, \dots, (n - n_0)L\}$ and $\widetilde{X}_L := X \cup C_L$, $\widetilde{Y}_L := Y \cup C_L$, each of size $n$.
In the $\mathrm{SU}(n)$ ratio at any fixed $t > 0$, pairs within $X$ versus $Y$ reproduce the exact $\mathrm{SU}(n_0)$ ratio, pairs within $C_L$ cancel identically, and cross pairs with $c \in C_L$ satisfy $c - p_i, c - q_i \ge L - M_0 > 0$, so as $L \to \infty$,
\[
  \prod_{i=1}^{n_0} \frac{\sinh\!\big(\frac{t}{2}(c - p_i)\big)}{\sinh\!\big(\frac{t}{2}(c - q_i)\big)} = \exp\!\left(\frac{t}{2}\sum_{i=1}^{n_0} (q_i - p_i)\right) \prod_{i=1}^{n_0} \frac{1 - e^{-t(c - p_i)}}{1 - e^{-t(c - q_i)}} = 1 + O\bigl(e^{-t(L - M_0)}\bigr) \longrightarrow 1,
\]
while in the normalized case the extra factor $\prod_{i=1}^{n_0} \frac{c - q_i}{c - p_i} \to 1$.
Taking $L$ sufficiently large preserves all $K$ strict signs on $\widetilde{X}_L, \widetilde{Y}_L$.
\end{proof}

Two $n$-element sets $X, Y \subset \mathbb{R}$ are \emph{homometric} if their multisets of positive pairwise differences coincide.
Writing a strictly increasing integer set $X = \{0 = X_1 < X_2 < \dots < X_n\}$ via its consecutive gaps $x_j = X_{j+1} - X_j \ge 1$ ($1 \le j \le n - 1$), its positive pairwise differences form precisely the consecutive-sum multiset $\Delta_{n-1}(\lambda) = G(\lambda)$ of the associated partition $\lambda$~\cite[Definition~2.13 and Corollary~2.15, pp.~36--37]{PagetWildon2021}.
By~\cite[Theorem~3.4(d,i) and \S11.1, pp.~38--39 and~62]{PagetWildon2021} for integer sets, and by the smallest-exponential argument in Definition~\ref{def:probes} for positive real sets, homometricity of $(X, Y)$ is equivalent to identical centered principal specializations in $\mathrm{SU}(n)$, where complementation $\lambda^{\circ n}$ reverses the gap vector and corresponds to reflection $Y = -X + c$.

The classical $A + B$ versus $A - B$ construction of noncongruent homometric sets is due to Patterson~\cite{Patterson1944} and was characterized algebraically by Rosenblatt and Seymour~\cite{RosenblattSeymour1982}.
For any homometric pair $(X, Y)$ of $n$-element sets in $\mathbb{R}$, identify perturbation vectors $v = (v_X, v_Y)$ modulo $\mathbb{R}(\mathbf{1}, 0) \oplus \mathbb{R}(0, \mathbf{1})$ with $\mathbb{R}^{2(n-1)}$ via the gauge $v_X(1) = v_Y(1) = 0$ (equivalently via $\mathbb{R}^n / \mathbb{R}\mathbf{1} \cong \mathbb{R}^{n-1}$).
Define the \emph{linearized distance incidence matrix} $M_{\mathrm{hom}}(X, Y)$ to send $v = (v_X, v_Y) \in \mathbb{R}^{2(n-1)}$ to the linear height-sum variations
\begin{equation}\label{eq:mhom_def}
  c_L(v) := \sum_{x' - x = L} \bigl(v_X(x') - v_X(x)\bigr) - \sum_{y' - y = L} \bigl(v_Y(y') - v_Y(y)\bigr),
\end{equation}
indexed by all distinct positive distances $L$ in $X$.
Below we compute $\rank M_{\mathrm{hom}}(X, Y)$ for base-$4$ Minkowski pairs, establish the universal rank bound $\rank M_{\mathrm{hom}}(X, Y) \le 2n - 3$, and lift $\rank M_{\mathrm{hom}}(X, Y)$ to prescribed sign words.

\begin{lemma}[Exact incidence kernel of base-$4$ Minkowski homometric pairs]\label{lem:minkowski_kernel}
For integers $p \ge 3$ and $k \ge 3$, define $A := \{4^{i-1} : 1 \le i \le p\}$ and $B := \{4^{p+j-1} : 1 \le j \le k\}$, and set $X := A + B$ and $Y := A - B$, each of size $n = pk$.
\begin{enumerate}[label=(\roman*), leftmargin=1.8em]
  \item $X$ and $Y$ are nondual homometric sets, meaning $Y$ is neither a translate of $X$ nor of $-X$.

  \item For the distance incidence matrix $M_{\mathrm{hom}}(X, Y)$ of~\eqref{eq:mhom_def} on $\mathbb{R}^{2(pk - 1)}$,
  \[
    \ker M_{\mathrm{hom}}(X, Y) = \bigl\{(\alpha_i + \beta_j,\; \alpha_i - \beta_j) : \alpha \in \mathbb{R}^p,\; \beta \in \mathbb{R}^k\bigr\} \big/\bigl(\mathbb{R}(\mathbf{1}, 0) \oplus \mathbb{R}(0, \mathbf{1})\bigr)
  \]
  has exact dimension $p + k - 2$, and hence
  \[
    \rank M_{\mathrm{hom}}(X, Y) = 2(pk - 1) - (p + k - 2) = 2pk - p - k.
  \]
\end{enumerate}
\end{lemma}

\begin{proof}
(i) Write $u_i := 4^{i-1} \in A$ ($1 \le i \le p$) and $w_j := 4^{p+j-1} \in B$ ($1 \le j \le k$).
The bijection $(u_i + w_j) - (u_{i'} + w_{j'}) = (u_i - w_{j'}) - (u_{i'} - w_j)$ preserves positive pairwise differences.
Define the Laurent polynomials $P_A(z) := \sum_{u \in A} z^u$ and $P_B(z) := \sum_{w \in B} z^w$, so $P_X(z) = P_A(z) P_B(z)$ and $P_Y(z) = P_A(z) P_{-B}(z)$.
If $Y$ were a translate $X + c$, then $P_A(z) P_{-B}(z) = z^c P_A(z) P_B(z)$; cancelling $P_A(z)$ in the integral domain $\mathbb{Z}[z^{\pm 1}]$ would force $-B = B + c$, contradicting that the first gap $3 \cdot 4^p$ of $B$ differs from its last gap $3 \cdot 4^{p+k-2}$ for $k \ge 3$.
Likewise, if $Y$ were a translate $-X + c$, cancelling $P_{-B}(z)$ from $P_A(z) P_{-B}(z) = z^c P_{-A}(z) P_{-B}(z)$ would force $A = -A + c$, contradicting that the first gap $3$ of $A$ differs from its last gap $3 \cdot 4^{p-2}$ for $p \ge 3$.

(ii) Fix $j > j'$ and $i \neq i'$.
Because $w_j - w_{j'} \ge 3 \cdot 4^p$ while $|u_i - u_{i'}| < 4^{p-1}$, the mixed distance $L(i, i'; j, j') := (w_j - w_{j'}) + (u_i - u_{i'})$ is strictly positive.
Reducing modulo $4^p$ uniquely recovers $u_i - u_{i'}$ since $|u_i - u_{i'}| < 4^p/2$, and base-$4$ uniqueness recovers $(i, i')$ and then $(j, j')$.
Moreover, $L(i, i'; j, j') > 2 \cdot 4^p > |u_m - u_{m'}|$ cannot equal a pure $A$-distance, and $u_i - u_{i'} \not\equiv 0 \pmod{4^p}$ ensures it cannot equal a pure $B$-distance.
Thus each mixed distance $L(i, i'; j, j')$ occurs with multiplicity $1$ in $X$ via $(i, j) - (i', j')$ and multiplicity $1$ in $Y$ via $(i, j') - (i', j)$.

Fix the two additive constants by $v_X(1, 1) = v_Y(1, 1) = 0$.
For $(v_X, v_Y) \in \ker M_{\mathrm{hom}}(X, Y)$, the condition $c_{L(i, i'; j, j')}(v) = 0$ reads
\begin{equation}\label{eq:mink_star}
  v_X(i, j) - v_X(i', j') = v_Y(i, j') - v_Y(i', j) \qquad (\forall\, i \neq i' \in \{1, \dots, p\},\; \forall\, j > j' \in \{1, \dots, k\}).
\end{equation}
Setting $i' = 1, j' = 1$ in~\eqref{eq:mink_star} yields $v_X(i, j) = v_Y(i, 1) - v_Y(1, j)$ for all $i, j \ge 2$, and setting $i = 1, j' = 1$ yields $v_Y(i', j) = v_X(i', 1) - v_X(1, j)$ for all $i', j \ge 2$.

Since $p \ge 3$, picking distinct $i, i' \ge 2$ and any $j \ge 2$ with $j' = 1$ in~\eqref{eq:mink_star} and substituting both formulas gives $v_X(1, j) = -v_Y(1, j)$ for all $j \ge 2$.
Since $k \ge 3$, picking any $i \ge 2$ with $i' = 1$ and $j > j' \ge 2$ in~\eqref{eq:mink_star} gives $v_X(i, 1) = v_Y(i, 1)$ for all $i \ge 2$.
Setting $\alpha_i := v_X(i, 1) = v_Y(i, 1)$ ($\alpha_1 = 0$) and $\beta_j := v_X(1, j) = -v_Y(1, j)$ ($\beta_1 = 0$) gives $v_X(i, j) = \alpha_i + \beta_j$ and $v_Y(i, j) = \alpha_i - \beta_j$ for all $(i, j)$.
Conversely, every such pair cancels every mixed, pure-$A$, and pure-$B$ distance sum identically, so $\dim \ker M_{\mathrm{hom}}(X, Y) = p + k - 2$ and $\rank M_{\mathrm{hom}}(X, Y) = 2pk - p - k$.
\end{proof}

\begin{theorem}[Homometric perturbation doubling and rank bound for prescribed sign words in $\mathrm{SU}(n)$]\label{thm:homometric_perturbation}
\mbox{}
\begin{enumerate}[label=(\roman*), leftmargin=1.8em]
  \item \emph{General homometric perturbation, simplicity, and length of prescribed sign words.} Let $n \ge 2$ and let $(X, Y)$ be any homometric pair of $n$-element rational point sets in $\mathrm{SU}(n)$ of rank $r = n - 1$ (each consisting of $n$ distinct rationals, determined up to translation by its strictly positive consecutive gap vector), with combined incidence rank $K := \rank M_{\mathrm{hom}}(X, Y)$.
  Then the dilation vector $(X, Y)$ lies in $\ker M_{\mathrm{hom}}(X, Y)$, so universally $\dim \ker M_{\mathrm{hom}}(X, Y) \ge 1$ and $K \le 2n - 3$, capping the dimension of the first-order perturbation space, and hence the length of arbitrary prescribed first-order sign words, at $2n - 3$.
  For both unnormalized and normalized quantum dimensions, as well as Schur partitions of equal degree, given any $0 < \tau_1 < \dots < \tau_K$, any compact interval $I \subset (0, \infty)$ containing $\{\tau_1, \dots, \tau_K\}$, and any sign word $(\epsilon_1, \dots, \epsilon_K) \in \{-1, +1\}^K$, there exists $M_0 > 0$ such that every integer $M \ge M_0$ admits dominant integral weights satisfying $\sgn\Delta_M(\tau_i/M) = \epsilon_i$ for $1 \le i \le K$ with every zero of $\Delta_M$ on $I/M$ simple.
  Consequently,
  \[
    Z_{\mathrm{cross}}(\Delta_M) \ge \sum_{i=1}^{K-1} \mathbf{1}_{\{\epsilon_i \neq \epsilon_{i+1}\}};
  \]
  in particular, choosing an alternating sign word yields at least $K - 1$ simple sign reversals on $I/M$, and arbitrarily prescribed first-order sign words guarantee at most $K - 1 \le 2n - 4$ reversals; the bound $K \le 2n - 3$ limits the length of such words, and not the number of reversals of an individual perturbation.

  \item \emph{Paget--Wildon exceptional instances.} Applying Part~(i) to the two-parameter exceptional plethystic family $(\lambda_m^\ell, \mu_m^\ell)$ of~\cite[Definition~11.2 and Proposition~11.3, pp.~63--66]{PagetWildon2021} yields exact rational ranks $K_{\mathrm{PW}}(n) := \rank M_{\mathrm{hom}}(X, Y)$ equal to $\PagetWildonRank$, $\PagetWildonSevenRank$, $\PagetWildonEightRank$, $\PagetWildonTenRank$, $\PagetWildonElevenRank$ at $(\ell, m) = (5, 0)$, $(6, 0)$, $(7, 2)$, $(9, 1)$, $(10, 11)$, giving at least $\PagetWildonReversals$, $\PagetWildonSevenReversals$, $\PagetWildonEightReversals$, $\PagetWildonTenReversals$, $\PagetWildonElevenReversals$ sign reversals in $\mathrm{SU}(6)$, $\mathrm{SU}(7)$, $\mathrm{SU}(8)$, $\mathrm{SU}(10)$, $\mathrm{SU}(11)$ respectively, strictly exceeding our single-point lower bound $n - 2$; see Table~\ref{tab:homometric_ranks} and Appendix~\ref{app:pw} for all five explicit point sets $(X, Y)$ and integer kernel bases.

  \item \emph{All-$n$ asymptotic doubling of the lower bound.} For every integer $n \ge 6$, writing $K_{\mathrm{PW}}(6) = \PagetWildonRank$, $K_{\mathrm{PW}}(7) = \PagetWildonSevenRank$, $K_{\mathrm{PW}}(8) = \PagetWildonEightRank$, $K_{\mathrm{PW}}(10) = \PagetWildonTenRank$, and $K_{\mathrm{PW}}(11) = \PagetWildonElevenRank$ from Part~(ii),
  \begin{multline*}
    C_{\max}^{\mathrm{un}}(A_{n-1}),\; C_{\max}^{\mathrm{norm}}(A_{n-1}) \ge \max\Bigl(\bigl\{K_{\mathrm{PW}}(n_0) - 1 : n_0 \in \{6, 7, 8, 10, 11\},\; n_0 \le n\bigr\} \\
    \cup \bigl\{2pk - p - k - 1 : p, k \ge 3,\; pk \le n\bigr\}\Bigr),
  \end{multline*}
  and in particular for every integer $n \ge 9$,
  \begin{equation}\label{eq:hom_double}
    C_{\max}^{\mathrm{un}}(A_{n-1}),\; C_{\max}^{\mathrm{norm}}(A_{n-1}) \ge 2n - 4\sqrt{n} + 1 > 2n - 4\sqrt{n}.
  \end{equation}
  By the universal rank bound $K \le 2n - 3$ of Part~(i), this lower bound lies within $O(\sqrt{n})$ of $2n - 4$, a ceiling on what arbitrarily prescribed first-order sign words around a single homometric pair of size at most $n$ can guarantee, with or without subsequent Levi lifting.
\end{enumerate}
\end{theorem}

\begin{proof}
(i) Since $n \ge 2$, the dilation vector $v = (X, Y) \notin \mathbb{R}(\mathbf{1}, 0) \oplus \mathbb{R}(0, \mathbf{1})$ is nonzero modulo constant shifts, and homometricity implies $\operatorname{mult}_X(L) = \operatorname{mult}_Y(L)$ for every positive distance $L$.
Evaluating~\eqref{eq:mhom_def} gives
\[
  c_L(X, Y) = \sum_{x' - x = L}(x' - x) - \sum_{y' - y = L}(y' - y) = L\bigl(\operatorname{mult}_X(L) - \operatorname{mult}_Y(L)\bigr) = 0
\]
for every $L > 0$, proving $(X, Y) \in \ker M_{\mathrm{hom}}(X, Y)$, $\dim \ker M_{\mathrm{hom}}(X, Y) \ge 1$, and $K \le 2(n - 1) - 1 = 2n - 3$.

Fix the translation gauge $v_X(1) = v_Y(1) = 0$, identifying a sorted point vector $X$ modulo $\mathbb{R}\mathbf{1}$ with its consecutive gap vector in $\mathbb{R}^{r}$, and equip $\mathbb{R}^{2r}$ with the standard Euclidean inner product in these gauge-fixed point coordinates.
Write $F(X, t)$ and $F_{\mathrm{norm}}(X, t)$ for the unnormalized and normalized log-specializations, set $g_{\mathrm{comb}}(t) := (\nabla_X F(X, t),\, -\nabla_Y F(Y, t)) \in \mathbb{R}^{2r}$ (or with $F_{\mathrm{norm}}$), and put $W := (\ker M_{\mathrm{hom}}(X, Y))^\perp \subset \mathbb{R}^{2r}$; its dimension $K = \rank M_{\mathrm{hom}}(X, Y)$ (as well as the annihilator of $\ker M_{\mathrm{hom}}(X, Y)$ in $(\mathbb{R}^{2r})^*$) is independent of the inner-product choice because $M_{\mathrm{hom}}$ and its kernel are coordinate-intrinsic.
For any $v = (v_X, v_Y) \in \mathbb{R}^{2r}$,
\[
  \langle v, g_{\mathrm{comb}}(t) \rangle = \sum_{L > 0} c_L(v)\left(\frac{t}{2}\coth\!\left(\frac{tL}{2}\right) - \frac{\iota}{L}\right), \qquad \iota \in \{0, 1\}.
\]
By Theorem~\ref{thm:semisimple_sign_words} Step~1, the functions $t \mapsto \frac{t}{2}\coth(\frac{tL}{2}) - \frac{\iota}{L}$ for distinct $L > 0$ are linearly independent on $(0, \infty)$, so $\langle v, g_{\mathrm{comb}}(t) \rangle \equiv 0$ iff $v \in \ker M_{\mathrm{hom}}(X, Y)$, proving $\spn\{g_{\mathrm{comb}}(t) : t > 0\} = W$ of dimension $K$.
In particular, at any $K + 1$ points there is a nontrivial relation $\sum_i c_i\, g_{\mathrm{comb}}(\tau_i) = 0$, so no $v$ satisfies $\sgn\langle v, g_{\mathrm{comb}}(\tau_i) \rangle = \sgn c_i$ at every $i$ with $c_i \ne 0$; hence at most $K$ first-order signs can be prescribed arbitrarily.

Because homometricity forces $F(X, \sigma \tau_i) = F(Y, \sigma \tau_i)$ and $F_{\mathrm{norm}}(X, \sigma \tau_i) = F_{\mathrm{norm}}(Y, \sigma \tau_i)$, write $X$ and $Y$ in strictly increasing order.
If the sign word is constant ($\epsilon_1 = \dots = \epsilon_K = \epsilon$), the proportional pair $(X', Y') = (2^\epsilon X, Y)$ already achieves a strictly signed difference with no zeros on $(0, \infty)$, and $C^0(I)$ convergence under rounding onto $n\mathbb{Z}$ preserves zero roots on $I/M$ for all large $M$.
Otherwise, the sign word takes both $+1$ and $-1$; applying the coefficient-pivot generalized Vandermonde argument of Theorem~\ref{thm:semisimple_sign_words} Steps~2--3 inside $W$ with small rational $\sigma > 0$ and small $\varepsilon > 0$ preserving strict ordering yields $(X', Y') = (\sigma X + \varepsilon v_X, \sigma Y + \varepsilon v_Y)$ realizing $\epsilon_i$ at $\tau_i$ for $1 \le i \le K$.

By the same implicit-function and critical-value argument as in Theorem~\ref{thm:semisimple_sign_words}(iii), an arbitrarily small generic rescaling $(\gamma X', Y')$ with $\gamma > 0$ close to $1$ makes every zero on $I$ simple while preserving all $K$ strict signs at $\tau_i$ and strict ordering of $\gamma X'$.
Rounding onto the lattice $n\mathbb{Z}$ via $X_M := n\lfloor M \gamma X'/n \rfloor$ and $Y_M := n\lfloor M Y'/n \rfloor$ preserves strict ordering, all strict signs at $\tau_i/M$, and simplicity of all zeros on $I/M$ for every integer $M \ge M_0$; since every consecutive gap is divisible by $n$, Lemma~\ref{lem:gap_scaling}(ii) yields equal-degree Schur partitions at $\kappa = 1$.

(ii) Exact rational rank computation in Table~\ref{tab:homometric_ranks} and Appendix~\ref{app:pw} verifies that $\rank M_{\mathrm{hom}}$ equals $\PagetWildonRank$, $\PagetWildonSevenRank$, $\PagetWildonEightRank$, $\PagetWildonTenRank$, $\PagetWildonElevenRank$, with kernel dimensions $2, 2, 2, 4, 3$, for all five Paget--Wildon exceptional pairs at $n = 6, 7, 8, 10, 11$.
Specifically, the shifted gap vectors are $(2, 6, 1, 3, 1)$ vs.\ $(3, 4, 4, 1, 1)$ at $n = 6$, $(3, 2, 1, 1, 4, 1)$ vs.\ $(4, 1, 1, 3, 2, 1)$ at $n = 7$, $(3, 1, 2, 1, 3, 4, 1)$ vs.\ $(4, 1, 3, 3, 1, 2, 1)$ at $n = 8$, $(2, 2, 1, 1, 1, 2, 3, 2, 1)$ vs.\ $(3, 2, 1, 2, 2, 2, 1, 1, 1)$ at $n = 10$, and $(2, 2, 1, 1, 1, 12, 3, 1, 2, 1)$ vs.\ $(3, 1, 2, 1, 12, 2, 2, 1, 1, 1)$ at $n = 11$; full point sets $(X, Y)$ and explicit integer kernel bases are printed in Appendix~\ref{app:pw}.
Part~(i) converts all five exact ranks analytically into sign-reversal lower bounds for both normalizations and equal-degree Schur partitions.

(iii) Translating $Y = A - B$ by a constant greater than $\max B$ produces positive integer point sets with identical pairwise differences.
Combining Parts~(i)--(ii), Lemma~\ref{lem:minkowski_kernel}, which yields $2pk - p - k - 1$ reversals in $\mathrm{SU}(pk)$ for all $p, k \ge 3$, and Lemma~\ref{lem:levi_lifting} immediately establishes the displayed maximum, alongside $C_{\max}^{\mathrm{un}}(A_{n-1}), C_{\max}^{\mathrm{norm}}(A_{n-1}) \ge 3$ for $n \ge 4$ from Theorem~\ref{thm:su4_triple_crossings} and Lemma~\ref{lem:levi_lifting}.
For any $n \ge 9$, set $p := \lfloor \sqrt{n} \rfloor \ge 3$ and $k := \lfloor n/p \rfloor \ge p \ge 3$, and write $n = pk + s$ with $0 \le s \le p - 1$ and $p = \sqrt{n} - \theta$ with $\theta \in [0, 1)$.
Then
\[
  2pk - p - k - 1 = 2n - 2s - p - k - 1 \ge 2n - 3p - \frac{n}{p} + 1 = 2n - 4\sqrt{n} + 1 + \theta\,\frac{2\sqrt{n} - 3\theta}{\sqrt{n} - \theta} \ge 2n - 4\sqrt{n} + 1,
\]
because $2\sqrt{n} - 3\theta \ge 6 - 3 = 3 > 0$ for all $n \ge 9$.
\end{proof}

\FloatBarrier
\begin{table}[htbp]
\centering
\caption{Exact rational incidence-matrix ranks $\operatorname{rank} M_{\mathrm{hom}}(X, Y)$ and analytically proved sign-reversal lower bounds for alternating sign words around homometric pairs in $\mathrm{SU}(n)$ (Lemma~\ref{lem:minkowski_kernel} and Theorem~\ref{thm:homometric_perturbation}), compared against our single-point lower bound $n - 2$ (Theorem~\ref{thm:semisimple_sign_words}). Top block: five instances of the exceptional plethystic equivalence family of Paget and Wildon~\cite[Definition~11.2 and Proposition~11.3, pp.~63--66]{PagetWildon2021}; all five explicit partition pairs, gap vectors, point sets $(X, Y)$, and primitive integer kernel bases are printed in Appendix~\ref{app:pw}. Bottom block: base-$4$ Minkowski pairs $A \pm B$ of size $n = pk$, whose exact rank $2pk - p - k$ is proved analytically in Lemma~\ref{lem:minkowski_kernel}. Theorem~\ref{thm:homometric_perturbation}(i) converts every listed rank analytically into sign-reversal lower bounds for both normalizations and equal-degree Schur partitions.}
\label{tab:homometric_ranks}
\small
\setlength{\tabcolsep}{4.5pt}
\begin{tabular}{@{}lcccccc@{}}
\toprule
Homometric pair family & $n$ & $2(n-1)$ & $\dim \ker$ & $\operatorname{rank} M_{\mathrm{hom}}$ & Reversals & $n - 2$ \\
\midrule
Paget--Wildon $(5, 0)$ in $A_5$ & $6$ & $10$ & $2$ & $\PagetWildonRank$ & $\PagetWildonReversals$ & $4$ \\
Paget--Wildon $(6, 0)$ in $A_6$ & $7$ & $12$ & $2$ & $\PagetWildonSevenRank$ & $\PagetWildonSevenReversals$ & $5$ \\
Paget--Wildon $(7, 2)$ in $A_7$ & $8$ & $14$ & $2$ & $\PagetWildonEightRank$ & $\PagetWildonEightReversals$ & $6$ \\
Paget--Wildon $(9, 1)$ in $A_9$ & $10$ & $18$ & $4$ & $\PagetWildonTenRank$ & $\PagetWildonTenReversals$ & $8$ \\
Paget--Wildon $(10, 11)$ in $A_{10}$ & $11$ & $20$ & $3$ & $\PagetWildonElevenRank$ & $\PagetWildonElevenReversals$ & $9$ \\
\addlinespace
Base-$4$ Minkowski ($3 \times 3$) & $9$ & $16$ & $4$ & $\MinkowskiNineRank$ & $\MinkowskiNineReversals$ & $7$ \\
Base-$4$ Minkowski ($3 \times 4$) & $12$ & $22$ & $5$ & $\MinkowskiTwelveRank$ & $\MinkowskiTwelveReversals$ & $10$ \\
Base-$4$ Minkowski ($3 \times 5$) & $15$ & $28$ & $6$ & $\MinkowskiFifteenRank$ & $\MinkowskiFifteenReversals$ & $13$ \\
Base-$4$ Minkowski ($4 \times 4$) & $16$ & $30$ & $6$ & $\MinkowskiSixteenRank$ & $\MinkowskiSixteenReversals$ & $14$ \\
\bottomrule
\end{tabular}
\end{table}

\begin{figure}[htbp]
\centering
\includegraphics[width=0.88\textwidth]{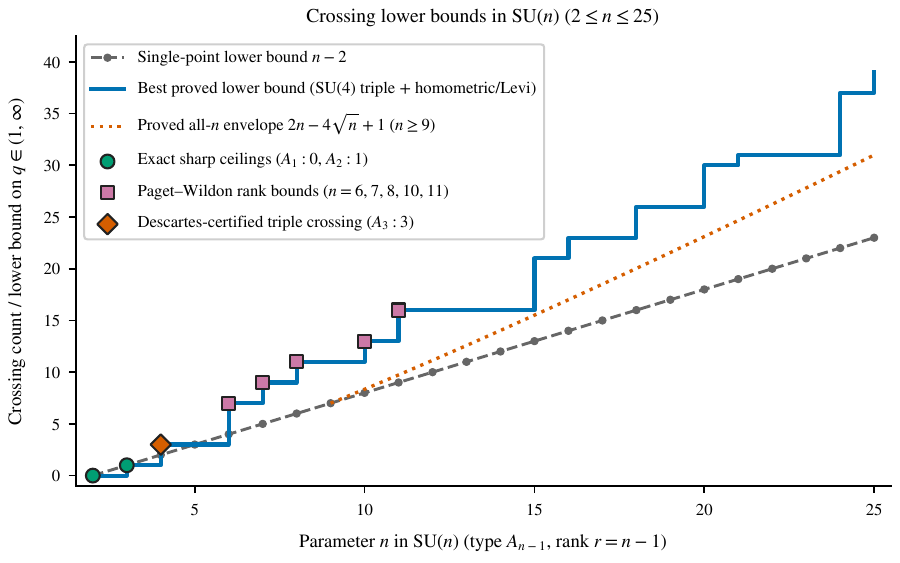}
\caption{Crossing lower bound scaling versus parameter $n$ in $\mathrm{SU}(n)$ (type $A_{n-1}$, rank $r = n - 1$) across $2 \le n \le 25$: comparison of our single-point lower bound $n - 2$ (Theorem~\ref{thm:semisimple_sign_words}), the best proved lower bound combining Theorem~\ref{thm:su4_triple_crossings} with Paget--Wildon, base-$4$ Minkowski, and Levi lifting bounds (Theorem~\ref{thm:homometric_perturbation} and Table~\ref{tab:homometric_ranks}), the proved all-$n$ envelope $2n - 4\sqrt{n} + 1$ ($n \ge 9$), exact sharp ceilings for $A_1$ and $A_2$, Paget--Wildon rank bounds $K - 1$ for $n \in \{6, 7, 8, 10, 11\}$, and the Descartes-certified $A_3$ triple crossing.}
\label{fig:homometric_scaling}
\end{figure}

Figure~\ref{fig:homometric_scaling} compares our single-point bound $n - 2$ against the homometric bound~\eqref{eq:hom_double} over $2 \le n \le 25$.
To frame the open gap above~\eqref{eq:hom_double} and verify finiteness of $C_{\max}$, we record the uniform Weyl alternant upper bounds and show why a uniform root-location bound holds only without normalization.

\needspace{8\baselineskip}
\begin{proposition}[Weyl alternant zero ceilings and unnormalized root-location bounds]\label{prop:weyl_upper_bounds}
Let $\mathfrak{g}$ be a complex semisimple Lie algebra with Weyl group $W$ and $N := |\Phi^+|$.
Fix one specialization $P \in \{\chi^{\mathrm{pr}}, \dim_q\}$, and let $\lambda, \nu \in P_+(\mathfrak{g})$ satisfy $P_\lambda \not\equiv P_\nu$.
Since every $P_\lambda(q)$ has leading coefficient $1$ as $q \to \infty$, this also forces the normalized specializations $P_\lambda/\dim V(\lambda)$ and $P_\nu/\dim V(\nu)$ to be distinct.
\begin{enumerate}[label=(\roman*), leftmargin=1.8em]
  \item \emph{Uniform zero-count ceilings and equal-height sharpening.} The number of positive zeros on $t > 0$, equivalently $q = e^t > 1$, counted with multiplicity, satisfies
  \[
    Z_{(0, \infty)}^*(\Delta_{\mathrm{unnorm}}) \le \left\lfloor \frac{2|W| - 1 - N}{2} \right\rfloor, \qquad Z_{(0, \infty)}^*(\Delta_{\mathrm{norm}}) \le \left\lfloor \frac{2|W| - 3 - N}{2} \right\rfloor.
  \]
  Whenever the height sums agree, meaning $\Sigma(\lambda) = \Sigma(\nu)$ for $\chi^{\mathrm{pr}}$ or $\widetilde{\Sigma}(\lambda) = \widetilde{\Sigma}(\nu)$ for $\dim_q$, both ceilings tighten to
  \[
    Z_{(0, \infty)}^*(\Delta_{\mathrm{unnorm}}),\; Z_{(0, \infty)}^*(\Delta_{\mathrm{norm}}) \le \left\lfloor \frac{2|W| - 5 - N}{2} \right\rfloor,
  \]
  and further to $\lfloor(2|W| - 7 - N)/2\rfloor$ when $\dim V(\lambda) = \dim V(\nu)$ holds simultaneously.
  For $\mathfrak{g} = \mathfrak{sl}_n$ the general ceilings are $\lfloor(2 n! - 1 - \binom{n}{2})/2\rfloor$ unnormalized and $\lfloor(2 n! - 3 - \binom{n}{2})/2\rfloor$ normalized, yielding $20$ and $19$ in $\mathrm{SU}(4)$, dropping to $18$ on equal-height pairs and $17$ under equal height and dimension.

  \item \emph{Root-location bound without normalization.} For the unnormalized difference, every positive zero $s = e^{t/2} = q^{1/2} > 1$ satisfies $s \le 2|W| - 1$, hence in full generality
  \[
    t \le 2\log(2|W| - 1), \qquad q \le (2|W| - 1)^2.
  \]
  Whenever the height sums $\Sigma(\lambda)$ and $\Sigma(\nu)$, or $\widetilde{\Sigma}(\lambda)$ and $\widetilde{\Sigma}(\nu)$ for $\dim_q$, have the same parity, including every equal-degree Schur pair $|\lambda| = |\mu|$ in type $A_{n-1}$, the bound sharpens to $q \le 2|W| - 1$ and $t \le \log(2|W| - 1)$.

  \item \emph{Unbounded normalized crossing locations in type $A_2$.} No uniform upper bound on the crossing location holds for normalized comparisons even in type $A_2$: for every integer $m \ge 6$, the $A_2$ pair $(a_1, b_1) = (m, m)$ versus $(a_2, b_2) = (2m - 2, 1)$ has a unique normalized crossing $q_* = e^{t_*}$ satisfying $q_* = (1 + O(1/m)) D_1/D_2 \sim m/2 \to \infty$ as $m \to \infty$.
\end{enumerate}
\end{proposition}

\begin{proof}
(i) Set $h := \rho^\vee$ for $P = \chi^{\mathrm{pr}}$ and $h := h_\rho$ for $P = \dim_q$.
Applying the Weyl denominator identity to the root system $\Phi$ for $P = \dim_q$ or to the dual root system $\Phi^\vee$ via $w \mapsto w^{-1}$ for $P = \chi^{\mathrm{pr}}$, the numerator
\[
  N_\lambda(t) := \prod_{\alpha \in \Phi^+} 2\sinh\!\left(\frac{t}{2}\,\ell_\alpha(\lambda)\right) = \sum_{w \in W} \varepsilon(w)\, e^{t\langle w(\lambda + \rho),\, h \rangle}
\]
is a signed sum of $|W|$ exponentials, so any nonzero combination $N_\lambda - N_\nu$ or $D_P(\nu) N_\lambda - D_P(\lambda) N_\nu$ has at most $M \le 2|W|$ distinct exponential terms.
By Rolle induction, dividing by the smallest exponential and differentiating, a nonzero combination of $M$ real exponentials has at most $M - 1$ real zeros counted with multiplicity.
Since each numerator has parity $(-1)^N$ in $t$ and vanishes to order at least $N$ at $t = 0$, positive zeros pair with negative zeros, giving $2 Z_{(0, \infty)}^* + N \le 2|W| - 1$ in the unnormalized case.
In the normalized case, $(D_P(\nu) N_\lambda - D_P(\lambda) N_\nu)/N_0$ is even in $t$ and vanishes at $t = 0$, raising the vanishing order at $t = 0$ to at least $N + 2$ and giving $2 Z_{(0, \infty)}^* + N + 2 \le 2|W| - 1$.

Now suppose $\Sigma(\lambda) = \Sigma(\nu)$, or $\widetilde{\Sigma}(\lambda) = \widetilde{\Sigma}(\nu)$ for $\dim_q$, so $E_{\max} := \langle \lambda + \rho, h \rangle = \langle \nu + \rho, h \rangle$.
Because $\lambda + \rho$, $\nu + \rho$, and $h$ are strictly dominant, $w = 1$ uniquely achieves $+E_{\max}$ with coefficient $+1$, the longest element $w_0 \in W$ uniquely achieves $-E_{\max}$ with coefficient $\varepsilon(w_0) = (-1)^N$, and every $w \in W \setminus \{1, w_0\}$ has exponent strictly inside $(-E_{\max}, E_{\max})$.
In $N_\lambda - N_\nu$, both extreme exponentials $\pm E_{\max}$ cancel identically, cutting $M \le 2|W| - 4$ and yielding $2 Z_{(0, \infty)}^* + N \le 2|W| - 5$.
In $D_P(\nu) N_\lambda - D_P(\lambda) N_\nu$, the $+E_{\max}$ terms merge and the $-E_{\max}$ terms merge ($M \le 2|W| - 2$, giving $2 Z_{(0, \infty)}^* + N + 2 \le 2|W| - 3$); when $D_P(\lambda) = D_P(\nu)$, both cancel ($M \le 2|W| - 4$, giving $2 Z_{(0, \infty)}^* + N + 2 \le 2|W| - 5$).
Note that non-extreme exponent coincidences cannot uniformly lower the general ceiling across all pairs: because $h$ lies in the open dominant chamber, its $W$-stabilizer is trivial, so the $|W|$ linear functionals $\xi \mapsto \langle w(\xi), h \rangle$ ($w \in W$) are pairwise distinct, and outside a finite union of proper hyperplanes all $2|W|$ exponents are pairwise distinct (indeed, all $48$ exponents are distinct for the normalized triple-crossing witness of Theorem~\ref{thm:su4_triple_crossings}(iii)).

(ii) Writing $\widetilde{N}_\lambda(s) := N_\lambda(2\log s)$ for $s = e^{t/2} > 1$, the unnormalized difference expands as $\widetilde{N}_\lambda(s) - \widetilde{N}_\nu(s) = \sum_j c_j s^{e_j}$, where every exponent $e_j$ is an integer because $2\langle w(\lambda + \rho), h \rangle \in \mathbb{Z}$, $\sum_j |c_j| \le 2|W|$, the leading coefficient satisfies $|c_{\max}| \ge 1$ so $\sum_{j \neq \max} |c_j| \le 2|W| - 1$, and every lower exponent satisfies $e_j \le e_{\max} - 1$.
For $s > 2|W| - 1$, $|c_{\max}| s^{e_{\max}} > (2|W| - 1) s^{e_{\max} - 1} \ge \sum_{j \neq \max} |c_j| s^{e_j}$, precluding any root with $s > 2|W| - 1$.

When $\Sigma(\lambda) \equiv \Sigma(\nu) \pmod{2}$, or $\widetilde{\Sigma}(\lambda) \equiv \widetilde{\Sigma}(\nu) \pmod{2}$ for $\dim_q$, every simple reflection $s_i \in W$ satisfies $s_i(2\rho^\vee) = 2\rho^\vee - 2\alpha_i^\vee$ and $s_i(2\rho) = 2\rho - 2\alpha_i$, so induction on Weyl length yields $w^{-1}(2\rho^\vee) - 2\rho^\vee \in 2\mathsf{Q}^\vee$ and $w^{-1}(2\rho) - 2\rho \in 2\mathsf{Q}$ for every $w \in W$, where $\mathsf{Q}^\vee$ and $\mathsf{Q}$ denote the coroot and root lattices.
Because $\langle \lambda + \rho, \alpha_i^\vee \rangle \in \mathbb{Z}$ and $(\lambda + \rho, \alpha_i) \in \mathbb{Z}$, every exponent $e_w = 2\langle w(\lambda + \rho), h \rangle$ shares the parity of $\Sigma(\lambda)$ or $\widetilde{\Sigma}(\lambda)$; in type $A_{n-1}$, $2(\lambda, \rho) = (n + 1)|\lambda| - 2\sum_{i=1}^n i\lambda_i \equiv (n + 1)|\lambda| \pmod{2}$, so $|\lambda| = |\mu|$ automatically enforces equal parity.
Thus all surviving exponents $e_j$ share parity, forcing $e_j \le e_{\max} - 2$, and the same triangle inequality gives $q = s^2 \le 2|W| - 1$.

(iii) For $(a_1, b_1) = (m, m)$ versus $(a_2, b_2) = (2m - 2, 1)$ with $m \ge 6$, $S_1 - S_2 = 1$ and $Q_2 - Q_1 = m^2 - 6m + 3 > 0$, so Theorem~\ref{thm:a2_norm_unimodal}(ii) gives a unique normalized zero $t_* > 0$.
Writing $\Delta_{\mathrm{norm}}(t) = t - \log(D_1/D_2) + \log\frac{(1 - e^{-mt})^2(1 - e^{-2mt})}{(1 - e^{-t})(1 - e^{-(2m-2)t})(1 - e^{-(2m-1)t})}$ and substituting $t = \log(D_1/D_2) + \xi$ with $|\xi| \le 1$ shows that the logarithm term is $O(1/m)$, whence $t_* = \log(D_1/D_2) + O(1/m)$ and $q_* = e^{t_*} = (1 + O(1/m)) D_1/D_2 \sim m/2 \to \infty$.
\end{proof}

By type~$A$ Levi lifting (Lemma~\ref{lem:levi_lifting}), the unbounded normalized crossing locations of Proposition~\ref{prop:weyl_upper_bounds}(iii) propagate from $A_2$ to $A_{n-1}$ for every $n \ge 3$: these pairs are integral, so the lemma applies with $d = 1$, and the lifted pairs have crossings near $t_*/3 \to \infty$, sharpening the contrast with the uniform unnormalized bound of Part~(ii).

\begin{remark}[Independence of Kac and quantum-dimension equality in reducible non-simply-laced types]\label{rem:b2_a1_probes}
Fixing a single specialization $P \in \{\chi^{\mathrm{pr}}, \dim_q\}$ in Proposition~\ref{prop:weyl_upper_bounds} is necessary in reducible non-simply-laced algebras: in $B_2 \oplus A_1$, the simple-coroot coordinates $\mathbf{x} = (1, 1, 4)$ versus $\mathbf{y} = (1, 2, 1)$ share identical Kac height multisets $\{1, 1, 2, 3, 4\}$ while having distinct quantum-dimension multisets $\{1, 2, 3, 4, 4\}$ and $\{1, 2, 2, 4, 6\}$, and $\mathbf{x} = (1, 2, 10)$ versus $\mathbf{y} = (1, 4, 2)$ reverses the roles.
\end{remark}

\begin{remark}[Sharp Descartes bound in $\mathrm{SU}(5)$]\label{rem:su5_sharp}
Theorem~\ref{thm:endpoints}(iii) can be sharp even when multiple crossings occur: in $\mathrm{SU}(5)$, the unnormalized pair $V(10, 2, 0, 0)$ versus $V(0, 0, 9, 0)$ indexed by Dynkin labels, with shifted gaps $(11, 3, 1, 1)$ versus $(1, 1, 10, 1)$, has Laurent polynomial variation $V = 4$, $k = 0$, and exact Descartes variation $V_{\mathrm{Desc}} = 2$ in $x = 2\cosh(t/2) - 2$ with $\deg_x = 64$ and midpoint $x_0 = 1/50$, certifying exact simple root count $2 = (V - k)/2$.
\end{remark}

\section{Concluding remarks and open problems}\label{sec:open}

The results of this paper establish a sharp dichotomy between simply laced Lie algebras of rank at most $2$, where real quantum dimension comparisons obey complete single-crossing and unimodality laws, and all higher-rank or multiply laced semisimple algebras, where multiple crossings proliferate.
Three natural problems remain open:

\begin{enumerate}[leftmargin=1.8em, itemsep=0.45em]
  \item \emph{Exact maximal crossing numbers and the linear versus factorial gap in higher rank.} What are the exact values of $C_{\max}^{\mathrm{un}}(A_3) \in [3, 20]$ and $C_{\max}^{\mathrm{norm}}(A_3) \in [3, 19]$, and what is the true asymptotic growth rate of $C_{\max}^{\mathrm{un}}(A_{n-1})$ and $C_{\max}^{\mathrm{norm}}(A_{n-1})$ between the linear lower bound $2n - 4\sqrt{n} + 1$ of Theorem~\ref{thm:homometric_perturbation} and the factorial ceiling $\lfloor(2n! - 1 - \binom{n}{2})/2\rfloor$ of Proposition~\ref{prop:weyl_upper_bounds}?
  As a bounded benchmark in $A_3$, an exhaustive exact Descartes and FLINT Sturm sweep across all $\SUFourSweepTriples$ nondual oriented gap triples in $[1, \SUFourSweepBoxMax]^3$ ($\SUFourSweepPairs$ distinct pairs) finds zero pairs with $V_{\mathrm{Desc}} \ge 4$ in either normalization, zero unnormalized pairs with $\ge 3$ crossings, and exactly $\SUFourSweepNormTripleCount$ normalized triple-crossing pairs, among them $(4, 5, 9)$ versus $(9, 1, 9)$.

  The linear-versus-factorial gap reflects a structural mismatch: first-order homometric perturbations realize a space of height-sum variations of dimension at most $2n - 3$, whereas Rolle induction ignores both the multiplicative product structure of $\Delta_{\mathrm{unnorm}}$ and Bruhat interleaving among the $|W|$ exponentials (which are generically pairwise distinct by Proposition~\ref{prop:weyl_upper_bounds}).
  Whether nonlinear higher-order degeneracies or multiscale unfoldings (foreshadowed by Theorem~\ref{thm:su4_triple_crossings}(i) beating $n - 2$ in $\mathrm{SU}(4)$) achieve superlinear crossing growth, whether the product structure forces a polynomial upper bound in $n$, and how the same linearized incidence-matrix mechanism behaves on non-Weyl-conjugate equal-specialization pairs in classical types $B_r, C_r, D_r$, all remain open.

  \item \emph{Floor dominance versus weak submajorization in higher rank.} Proposition~\ref{prop:a3_floor_wsub} proves $\Cfloor \subseteq \Cwsub$ across all real type~$A_3$ gap triples in $\mathbb{R}_{>0}^3$, even though Lemma~\ref{lem:k2_floor}(iii) shows breakdown on general $5$-element multisets.
  Does $\Cfloor \subseteq \Cwsub$ persist on $\mathcal{P}_{A_r}$ for higher ranks $r \ge 4$ (or in other root systems), or does a counterexample appear inside the root-height locus at some finite rank?

  \item \emph{Principal-ray crossings for Jack and Macdonald polynomials.} In light of recent majorization characterizations and log-convexity inequalities for Jack, Macdonald, and Heckman--Opdam functions~\cite{ChenKhareSahi2025,McSwiggenSahi2026} and formal bivariate ratio criteria~\cite{Shimazaki2026}, how does the rank~$2$ versus rank~$3$ crossing transition behave for principal specializations of $(q, t)$-Macdonald polynomials along positive real parameters $(q, t)$?
\end{enumerate}

\subsection*{Reproducibility}
As summarized in Section~\ref{sec:intro} and detailed in Appendix~\ref{app:certs}, the standalone Python~3 verifier in Appendix~\ref{app:code} certifies the $29$ exact certificates, the five kernel bases, and the nine $\Cfloor$ checks from the printed inputs within seconds.
The decimal root values, the Figure~\ref{fig:a2_phase} minimum, and the bounded sweeps come from the auxiliary package.
The auxiliary four-script package \texttt{code/verify\_\allowbreak all.py} (calling \texttt{verify\_\allowbreak a2\_\allowbreak and\_\allowbreak rank2.py}, \texttt{verify\_\allowbreak stieltjes\_\allowbreak cones\_\allowbreak and\_\allowbreak su4.py}, and \texttt{verify\_\allowbreak higher\_\allowbreak rank\_\allowbreak and\_\allowbreak homometric.py} under Python 3.12.3, SymPy 1.14.0, \texttt{python-flint} 0.9.0, NumPy 2.5.5, and \texttt{mpmath} 1.3.0) is included with the arXiv version as ancillary files (folder \texttt{anc/code/}); it independently checks all printed certificates via FLINT $\mathbb{Q}[x]$ Sturm sequences and $265$-bit \texttt{flint.arb} isolation and computes the Figure~\ref{fig:a2_phase} minimum.

Secondary sanity sweeps in \texttt{code/} confirm Proposition~\ref{prop:schur_directional} ($\SchurDomPairs$ pairs of $3$-part partitions of $6$), Theorem~\ref{thm:endpoints}(i) by rational Gram matrices across $A_2, A_3, B_2, B_3, C_3, D_4, G_2, F_4$, Lemma~\ref{lem:k2_floor} ($\KTwoFloorPairs$ pairs), Proposition~\ref{prop:a2_casimir_obstruction} ($\ATwoCasimirPairs$ nondual pairs among $\ATwoCasimirIrreps$ $\mathrm{SU}(3)$ irreps, $\lambda_1 + \lambda_2 \le 40$; $\ATwoCasimirTotalPairs$ total, $\ATwoCasimirSkippedDuals$ duals skipped), and Theorems~\ref{thm:a2_unnorm}--\ref{thm:a2_norm_unimodal} ($\ATwoSturmClasses$ dual classes, $a + b \le \ATwoSturmMaxS$, $\ATwoSturmPairs$ pairs: $\ATwoSturmUnnormZero$ zero and $\ATwoSturmUnnormOne$ single crossing unnormalized; $\ATwoSturmNormZero$ monotone and $\ATwoSturmNormOne$ unimodal normalized, including $\ATwoSturmOrderSixPins$ order $6$ Casimir ties).
They also run the $[1, \SUFourSweepBoxMax]^3$ $A_3$ sweep ($\SUFourSweepTriples$ triples, $\SUFourSweepPairs$ pairs), verify all $\SUFourFloorIdCount$ identities of Proposition~\ref{prop:a3_floor_wsub} and both collisions and Jacobians of Theorem~\ref{thm:su4_triple_crossings}(i), and check all eight positivity witnesses via exact coefficients, FLINT Sturm, and $265$-bit bisection ($\SUFourClosureBoxes$, $\SUFourFourCritBoxes$, $\SUFourConeCBoxes$, $\SUFourConeAOneBoxes$, $\SUFourConeATwoEqBoxes$, and $\SUFourConeATwoMinBoxes$ boxes for the six outside $\Cfloor$).

\needspace{11\baselineskip}
\section*{Use of generative AI}
Generative AI tools (Google Gemini, OpenAI Codex, and Anthropic Claude) assisted in exploring proof strategies for the type A2 ratio unimodality theorem, the Coxeter degree analysis in types B2 and G2, the higher rank gradient obstruction, the unconditional A3 floor-to-submajorization argument, the A3 three-moment Coxeter-jet unfolding, and the homometric perturbation kernel calculation, as well as in writing auxiliary Python verification scripts, checking bibliographic metadata against Crossref and arXiv, and drafting and reviewing the exposition. As detailed in Section 1 and Appendix A, every analytic proof (including all 27 linear identities of Proposition A.1) is written out in full and every finite computer-assisted certificate is backed by printed exact integer inputs and a zero-dependency Python verifier in Appendix A so any reader can check every step independently. The author bears full responsibility for checking every AI-assisted argument, computation, reference, and line of text in this manuscript.

\appendix
\section{Complete \texorpdfstring{$A_3$}{A3} floor proof and standalone verification certificates}\label{app:certs}

This appendix prints every analytic proof detail deferred from Section~\ref{sec:su4} and the exact inputs of every finite certificate, which the listing in \S\ref{app:code} checks independently of \texttt{code/}:
\begin{center}
\footnotesize
\setlength{\tabcolsep}{5pt}
\begin{tabular}{@{}lll@{}}
\toprule
Result & Verification script in \texttt{code/} & Printed data below \\
\midrule
Lemma~\ref{lem:k2_floor}(iii) ($m = 5$ floor check) & \texttt{verify\_stieltjes\_cones\_and\_su4.py} & \S\ref{app:code} \\
Lemma~\ref{lem:nsl_rank2_fiber}(i), Table~\ref{tab:rank2_nsl} & \texttt{verify\_a2\_and\_rank2.py} & \S\ref{app:cross} and \S\ref{app:code} \\
Proposition~\ref{prop:a3_floor_wsub} ($\SUFourFloorIdCount$ identities) & \texttt{verify\_stieltjes\_cones\_and\_su4.py} & \S\ref{app:floor_proof} (Table~\ref{tab:a3_identities}) \\
Theorem~\ref{thm:su4_cone_separation}, Table~\ref{tab:su4_witnesses} (top) & \texttt{verify\_stieltjes\_cones\_and\_su4.py} & \S\ref{app:pos}, \S\ref{app:cross}, and \S\ref{app:code} \\
Theorem~\ref{thm:su4_triple_crossings}, Remark~\ref{rem:su5_sharp} & \texttt{verify\_stieltjes\_cones\_and\_su4.py} & \S\ref{app:cross} and \S\ref{app:code} \\
Theorem~\ref{thm:homometric_perturbation}(ii), Table~\ref{tab:homometric_ranks} & \texttt{verify\_higher\_rank\_and\_homometric.py} & \S\ref{app:pw} and \S\ref{app:code} \\
\bottomrule
\end{tabular}
\end{center}

\subsection{Unconditional proof of \texorpdfstring{$\Cfloor \subseteq \Cwsub$}{Cfloor subseteq Cwsub} on real type \texorpdfstring{$A_3$}{A3} triples}\label{app:floor_proof}

\begin{proposition}[Unconditional floor implication on $\mathbb{R}_{>0}^3$]\label{prop:a3_floor_wsub}
Let $(a_1, b_1, c_1), (a_2, b_2, c_2) \in \mathbb{R}_{>0}^3$ be positive real shifted gap triples with type~$A_3$ height multisets $G_s = \{a_s, b_s, c_s,\allowbreak a_s + b_s,\allowbreak b_s + c_s,\allowbreak a_s + b_s + c_s\}$ for $s \in \{1, 2\}$.
If $N_{G_1}(y) \ge N_{G_2}(y)$ for all $y > 0$, then $G_2 \prec_w G_1$.
\end{proposition}

\begin{proof}
Write sorted heights $h_1 \ge \dots \ge h_6$ for $G_1$ and $k_1 \ge \dots \ge k_6$ for $G_2$, and orient each triple by Dynkin reversal so $0 < a_s \le c_s$ ($s \in \{1, 2\}$).
Then $h_1 = a_1 + b_1 + c_1$, $h_2 = b_1 + c_1$, $h_3 = \max(a_1 + b_1, c_1)$, $h_6 = \min(a_1, b_1)$, and $\Sigma_1 = 3h_1 + b_1$, and analogously for $G_2$.

\emph{Prefixes $1, 2, 3, 6$.} Evaluating $N_{G_1} \ge N_{G_2}$ at $y = k_1$ gives $h_1 \ge k_1$, while $y \to 0^+$ gives $\Sigma_1 \ge \Sigma_2$.
Since $a_1 \le c_1$ implies $h_1 < 2h_2$ and $h_1 \le 2h_3$, $h_2 < k_2$ would yield $N_{G_1}(k_2) \le 1 < 2 \le N_{G_2}(k_2)$, and $h_3 < k_3$ would yield $N_{G_1}(k_3) \le 2 < 3 \le N_{G_2}(k_3)$; hence $h_1 \ge k_1$, $h_2 \ge k_2$, and $h_3 \ge k_3$.

\emph{Prefix $4$.} Under $a \le c$, the two smallest elements of $G(a, b, c)$ are $\{a, b\}$ when $c \ge b$ and $\{a, c\}$ when $b > c$, so $S_4(G) = 2h_1 + \max(h_2, 2b)$ universally.
If $c_2 \ge b_2$, then $S_4(G_2) = 2k_1 + k_2 \le 2h_1 + h_2 \le S_4(G_1)$.
Suppose $b_2 > c_2 \ge a_2$, so $k_3 = a_2 + b_2$, $k_4 = b_2$, $S_4(G_2) = 2k_1 + 2b_2$, and assume $S_4(G_1) < S_4(G_2)$.
Since $h_1 \ge k_1, h_2 \ge k_2, h_3 \ge k_3$, we have $h_4 < b_2$, and $2h_1 + h_2 < 2k_1 + 2b_2$ forces $h_3 \le h_2 < 2b_2$, giving $N_{G_1}(b_2) \le \lfloor h_1/b_2 \rfloor + 2$.

Meanwhile $N_{G_2}(b_2) = \lfloor k_1/b_2 \rfloor + 3 \ge 4$, forcing $h_1 \ge 2b_2$.
If $b_1 > c_1$ or $h_3 = a_1 + b_1$, then $h_1 + b_1 = h_2 + h_3 \ge k_2 + k_3 = k_1 + b_2$, contradicting $S_4(G_1) < S_4(G_2)$.
Otherwise $c_1 \ge b_1$ and $h_3 = c_1 \ge a_1 + b_1 = h_4$.
Subtracting $S_4(G_1) = 3h_1 - a_1 < 2k_1 + 2b_2$ from $\Sigma_1 = 3h_1 + b_1 \ge 3k_1 + b_2$ gives $a_1 + b_1 > a_2 + c_2$, and summing $c_1 \ge a_2 + b_2$, $b_1 + c_1 \ge b_2 + c_2$, $h_1 \ge 2b_2$, and $a_1 + b_1 > a_2 + c_2$ yields $S_4(G_1) = 2a_1 + 3b_1 + 3c_1 > 2a_2 + 4b_2 + 2c_2 = S_4(G_2)$, a contradiction.

\emph{Prefix $5$: setup and collision-free slacks.} Since $S_5(G) = \Sigma(G) - \min(a, b) = 3h_1 + \max(b - a, 0)$, if $b_2 \le a_2$ then $S_5(G_2) = 3k_1 \le 3h_1 \le S_5(G_1)$, and if $b_2 > a_2$ with $h_6 \le a_2$ then $S_5(G_1) = \Sigma_1 - h_6 \ge \Sigma_2 - a_2 = S_5(G_2)$.
Assume for contradiction that $b_2 > a_2$, $h_6 = \min(a_1, b_1) > a_2$, and $S_5(G_1) < S_5(G_2)$.
Rescale $G_1, G_2$ by $1/b_2$ so $b_2 = 1$, and set $\alpha := a_2 \in (0, 1)$, $j := \lfloor c_2 \rfloor \in \mathbb{Z}_{\ge 0}$, $\theta := c_2 - j \in [0, 1)$ (with $j + \theta \ge \alpha$), $k_2 = j + 1 + \theta$, $k_1 = k_2 + \alpha$, $\eta := h_1 - k_1$, and $\zeta := (1 - \theta - \alpha)_+$.

From $a_1, b_1 > \alpha$, $h_2 \ge k_2$, $S_5(G_1) < S_5(G_2)$, and $\Sigma_1 \ge \Sigma_2$, define the nonnegative and strictly positive slacks
\[
  \sigma_0 := 1 - \alpha - 3\eta > 0,\quad \sigma_1 := 1 - \alpha - 3\eta - b_1 + a_1 > 0,\quad \tau_0 := \eta - (a_1 - \alpha) \ge 0,\quad \tau_1 := 3\eta + b_1 - 1 \ge 0.
\]
Hence $0 < \eta < 1/3$, and identities~(ID1)--(ID3) in Table~\ref{tab:a3_identities} give $1 - a_1 > 2\eta$, $1 - b_1 > 2\eta$, $(1 - b_1) + (a_1 - \alpha) > 3\eta$, and $\max(a_1, b_1) < 1 - 2\eta < 1$.
Pairing $a_1 + h_2 = (a_1 + b_1) + c_1 = h_1$ via $\lfloor u \rfloor + \lfloor v \rfloor \le \lfloor u + v \rfloor$ gives $N_{G_1}(y) \le 3\lfloor h_1/y \rfloor + \lfloor b_1/y \rfloor$.
Whenever $\lfloor h_1/y \rfloor = M$ and $\max(a_1, b_1) < y$, $N_{G_1}(y) \ge 3M - 1$ forces either $h_2 \ge M y$ or both $a_1 + b_1 \ge y$ and $c_1 \ge (M - 1)y$.

We test $N_{G_1}(y) \ge N_{G_2}(y)$ at the five scales $(y_1, y_2, y_3, y_4, y_5)$ and auxiliary slacks defined in Table~\ref{tab:a3_identities}; every identity~(ID1)--(ID27) holds identically by linear substitution of the definitions.

\emph{Scales $y_1, y_2, y_3$.} At $y_1 = 1$, $b_1 < 1$ gives $N_{G_1}(1) \le 3\lfloor h_1 \rfloor$, whereas $N_{G_2}(1) = 3j + 4 + \mathbf{1}_{\{\theta + \alpha \ge 1\}} \ge 3j + 4$, forcing $\lfloor h_1 \rfloor \ge j + 2$.
Since $h_1 < j + 2 + (1 + 2\alpha)/3 < j + 3$, we obtain $\lfloor h_1 \rfloor = j + 2$, $\tau_2 \ge 0$, $\zeta \in [0, \eta]$, and $\theta > 2\eta > 0$ by~(ID4).
At $y_2 = 1 - \zeta/(j + 2)$, we have $y_2 \ge 1 - \eta/2 > \max(a_1, b_1)$, $\lfloor h_1/y_2 \rfloor = j + 2$, and $N_{G_2}(y_2) \ge 3j + 5$ (directly when $\zeta = 0$, and via $k_1 = \alpha + k_2 = (1 + \alpha) + c_2 = (j + 2)y_2$ when $\zeta > 0$).
By the pairing dichotomy at $M = j + 2$, either \emph{Branch~(a)} holds ($h_2 \ge j + 2 - \zeta$), or \emph{Branch~(b)} holds ($\upsilon_1, \upsilon_2 \ge 0$).
At $y_3 = c_2/(j + 1) \in (0, 1)$, whenever $y_3 > 1/2$ we have $\lfloor c_2/y_3 \rfloor = j + 1$, $\lfloor 1/y_3 \rfloor = 1$, $\lfloor k_2/y_3 \rfloor = j + 2$, $n_3 := \lfloor (1 + \alpha)/y_3 \rfloor \ge 1$, and $\lfloor k_1/y_3 \rfloor = j + 1 + n_3$, so $N_{G_2}(y_3) \ge 3j + 5 + 2n_3 \ge 3j + 7$.

\emph{Regime $j \ge 1$.} Here $y_3 > j/(j + 1) \ge 1/2$, so $N_{G_2}(y_3) \ge 3j + 7$.
In Branch~(a), (ID6) gives $1 - \theta < \eta + \zeta \le 2\eta$, so $y_3 > 1 - 2\eta/(j + 1) > b_1$ and (ID5) gives $(j + 3)y_3 - h_1 > \sigma_0 > 0$, yielding $N_{G_1}(y_3) \le 3j + 6 < 3j + 7$, a contradiction.
In Branch~(b), (ID7) gives $(j + 1)(y_3 - b_1) > \frac{2j^2 + 3j - 1}{j + 2}\eta$, hence $y_3 - b_1 > \frac{2}{3}\eta > 0$, so surviving $N_{G_1}(y_3) \ge 3j + 7$ forces $\omega_3 \ge 0$.

At $y_4 = k_1/(j + 3) < 1$, $k_1 = \alpha + k_2 = (1 + \alpha) + c_2 = (j + 3)y_4$ yields $N_{G_2}(y_4) \ge 3j + 8$.
On $G_1$, $y_4 - \eta > (2j + 2)/(3(j + 3)) > 0$ gives $\lfloor h_1/y_4 \rfloor = j + 3$, $a_1 \ge y_2 - b_1 > \eta$ gives $h_2 < (j + 3)y_4$, (ID8) gives $y_4 - b_1 \ge y_3 - b_1 - \eta/(j + 3) > \frac{5}{12}\eta > 0$, and (ID9) gives $y_4 > a_1$.
Hence $N_{G_1}(y_4) \le 2j + 6 + \lfloor c_1/y_4 \rfloor$, forcing $\omega_4 \ge 0$.
Now (ID10) kills $\zeta = 0$ immediately (right-hand side $\ge \frac{j + 3}{2}\sigma_0 + \eta > 0$).
For $\zeta = 1 - \theta - \alpha > 0$, (ID11)--(ID12) yield $\frac{1}{j + 4} < \frac{j + 2}{j^2 + 5j + 7} \le \eta < \frac{1}{j + 3}$.
At $y_5 = h_1/(j + 4) + \varepsilon$ ($\varepsilon > 0$ small), $h_1 - (j + 4)b_1 > 2((j + 4)\eta - 1) > 0$ yields $N_{G_1}(y_5) \le 3j + 9$, whereas $h_1 < j + 4$, $(j + 4)k_1 - (j + 3)h_1 > (2j + 2)/3 > 0$, and (ID13)--(ID15) yield $N_{G_2}(y_5) \ge 1 + (j + 3) + 2 + (j + 1) + (j + 3) = 3j + 10 > 3j + 9$, a contradiction.

\emph{Boundary regime $j = 0$.} Here $c_2 = \theta \in [\alpha, 1)$, $k_3 = 1 + \alpha$, and $S_4(G_2) = 2k_1 + 2$.
Since $2h_1 + 2b_1 < S_4(G_2)$, prefix~$4$ forces $\tau_4 \ge 0$; then (ID16) gives $a_1 + b_1 < 1 + \alpha$, so $h_3 \ge 1 + \alpha$ forces $\upsilon_0 \ge 0$ (ID17).
If $\zeta = 0$, then (ID18) in Branch~(a) and (ID19) in Branch~(b) both give $1 - \theta \le \eta$, whence $\theta > 2/3$, $b_1 < \theta$, $3\theta - h_1 \ge \sigma_0 > 0$, and $N_{G_1}(\theta) \le 6 < 7 \le N_{G_2}(\theta)$.
If $\zeta > 0$, (ID20) contradicts $\upsilon_0 \ge 0$ in Branch~(b).
In Branch~(a) ($h_2 \ge k_1$, so $\eta - a_1 \ge 0$), (ID21)--(ID22) give $\theta > b_1$ and $\theta > 1/2$, so $N_{G_2}(\theta) \ge 7$ forces $\omega_{3,0} \ge 0$.
Finally, at $y_5 = h_1/4 + \varepsilon$ ($\varepsilon > 0$ small), $h_1 < 3 < 4$ and (ID23)--(ID27) yield $N_{G_1}(y_5) \le 9 < 10 \le N_{G_2}(y_5)$, completing the proof.
\end{proof}

Type~$A_3$ height multisets escape the general $m = 5$ M\"obius breakdown of Lemma~\ref{lem:k2_floor}(iii) because the additive height constraints $h_1 < 2h_2$, $h_1 \le 2h_3$, and $\Sigma = 3h_1 + b$ tie the top three heights and total sum rigidly together, locking prefixes $1$--$4$ directly and restricting any fifth prefix failure to a narrow real corridor where $b_2 > a_2$ and $\max(a_1, b_1) < b_2$.
Crucially, this rigidity persists even when $h_1/h_6$ is arbitrarily large (far outside the $h_1 \le 5h_6$ positive kernel range of Lemma~\ref{lem:k2_floor}(ii)), where the five discrete test scales $(y_1, \dots, y_5)$ replace the continuous M\"obius integral.

\begin{table}[tbp]
\centering
\caption{Five test scales, auxiliary slacks, and all $\SUFourFloorIdCount$ exact linear identities for Proposition~\ref{prop:a3_floor_wsub}. Scales: $y_1 = 1$, $y_2 = \min(1, k_1/(j+2)) = 1 - \zeta/(j+2)$, $y_3 = c_2/(j+1)$, $y_4 = k_1/(j+3)$, $y_5 = h_1/(j+4) + \varepsilon$. Slacks: $\tau_2 := h_1 - (j + 2) = \theta + \alpha + \eta - 1 \ge 0$, $\upsilon_1 := a_1 + b_1 - y_2 \ge 0$, $\upsilon_2 := c_1 - (j + 1)y_2 \ge 0$, $\omega_3 := h_1 - (j + 3)y_3 \ge 0$, $\omega_4 := c_1 - (j + 2)y_4 \ge 0$; for $j = 0$, $\tau_4 := 2\eta + h_2 - 2 \ge 0$, $\upsilon_0 := c_1 - (1 + \alpha) \ge 0$, $\omega_{3,0} := h_1 - 3\theta \ge 0$.}
\label{tab:a3_identities}
\scriptsize
\setlength{\tabcolsep}{3.5pt}
\renewcommand{\arraystretch}{1.04}
\begin{tabular}{@{}rll@{}}
\toprule
ID & Regime / Scale & Exact linear identity \\
\midrule
1 & Setup & $1 - a_1 = \sigma_0 + \tau_0 + 2\eta$ \\
2 & Setup & $1 - b_1 = \sigma_1 + \tau_0 + 2\eta$ \\
3 & Setup & $(1 - b_1) + (a_1 - \alpha) = \sigma_1 + 3\eta$ \\
4 & Scale $y_1 = 1$ & $\theta = \tau_2 + \sigma_0 + 2\eta$ \\
5 & Scale $y_3$ & $(j + 3)y_3 - h_1 = 1 - \alpha - \eta - \frac{2(1 - \theta)}{j + 1}$ \\
6 & $j \ge 1$, Br.\ (a) & $1 - \theta = \eta + \zeta - (a_1 - \alpha) - (h_2 - (j + 2 - \zeta))$ \\
7 & $j \ge 1$, Br.\ (b), $y_3$ & $(j + 1)(y_3 - b_1) = \upsilon_2 + (j - 1)(1 - b_1) + [(1 - b_1) + (a_1 - \alpha)] - \eta - \frac{j + 1}{j + 2}\zeta$ \\
8 & $j \ge 1$, Br.\ (b), $y_4$ & $(j + 3)(y_4 - y_3) = \omega_3 - \eta$ \\
9 & $j \ge 1$, Br.\ (b), $y_4$ & $(j + 3)(y_4 - a_1) = \upsilon_2 + (j + 2)(\sigma_0 + \tau_0) + \tau_1 + \frac{j + 1}{j + 2}(\eta - \zeta) + \frac{2j^2 + 3j - 1}{j + 2}\eta$ \\
10 & $j \ge 1$, Br.\ (b), $y_4$ & $-(j + 3)\omega_4 = (j + 3)\upsilon_1 + \frac{j + 1}{2}\omega_3 + \frac{j + 3}{2}\sigma_0 + \eta - \frac{j + 3}{j + 2}\zeta$ \\
11 & $j \ge 1$, $\zeta > 0$, $\eta$-trap & $1 - (j + 3)\eta = \frac{j + 3}{2}\sigma_0 + \frac{j + 1}{2}\omega_3 + \tau_2$ \\
12 & $j \ge 1$, $\zeta > 0$, $\eta$-trap & $(j^2 + 5j + 7)\eta - (j + 2) = \tau_2 + (j + 2)(j + 3)(\upsilon_1 + \omega_4)$ \\
13 & $j \ge 1$, Scale $y_5$ & $2(j + 3)((j + 4)(1 + \alpha) - 2h_1) = 2j + (j + 3)(j + 4)\sigma_0 + 2(j + 6)\tau_2 + 3(j + 1)(j + 4)\omega_3$ \\
14 & $j \ge 1$, Scale $y_5$ & $(j + 4)c_2 - (j + 1)h_1 = j + 2((j + 4)\eta - 1) + (j + 4)\sigma_0 + 3\tau_2$ \\
15 & $j \ge 1$, Scale $y_5$ & $(j + 4)k_2 - (j + 3)h_1 = 2((j + 4)\eta - 1) + (j + 4)\sigma_0 + \tau_2$ \\
16 & $j = 0$, Setup & $2(1 + \alpha - (a_1 + b_1)) = 2\sigma_1 + 3\tau_0 + (1 - \theta) + \tau_4$ \\
17 & $j = 0$, Setup & $\upsilon_0 = c_1 - (1 + \alpha) = \theta + \eta - a_1 - b_1$ \\
18 & $j = 0$, $\zeta = 0$, Br.\ (a) & $1 - \theta = \eta - (a_1 - \alpha) - (h_2 - 2)$ \\
19 & $j = 0$, $\zeta = 0$, Br.\ (b) & $1 - \theta = \eta - (a_1 + b_1 - 1) - \upsilon_0$ \\
20 & $j = 0$, $\zeta > 0$, Br.\ (b) & $1 + \alpha - c_1 = \sigma_1 + 2\tau_0 + 2(a_1 + b_1 - k_1/2)$ \\
21 & $j = 0$, $\zeta > 0$, Br.\ (a) & $\theta - b_1 = \sigma_1 + \tau_4$ \\
22 & $j = 0$, $\zeta > 0$, Br.\ (a) & $2\theta - 1 = \sigma_1 + (b_1 - \alpha) + 2\tau_2 + (\eta - a_1)$ \\
23 & $j = 0$, Scale $y_5$ & $h_1 - 4b_1 = 4\sigma_1 + 2(a_1 - \alpha) + 5\tau_2 + 6(\eta - a_1) + 2\omega_{3,0}$ \\
24 & $j = 0$, Scale $y_5$ & $2(2(1 + \alpha) - h_1) = \sigma_0 + 2\alpha + \omega_{3,0}$ \\
25 & $j = 0$, Scale $y_5$ & $4\theta - h_1 = 2\sigma_1 + 2(b_1 - \alpha) + 3\tau_2 + 2(\eta - a_1)$ \\
26 & $j = 0$, Scale $y_5$ & $4(1 + \theta) - 3h_1 = 2\sigma_1 + 2(b_1 - \alpha) + \tau_2 + 2(\eta - a_1)$ \\
27 & $j = 0$, Scale $y_5$ & $4k_1 - 3h_1 = \sigma_0 + 2\alpha + \theta$ \\
\bottomrule
\end{tabular}
\end{table}

\subsection{Exact primitive positivity polynomials for Table~\ref{tab:su4_witnesses}}\label{app:pos}
For each of the eight global positivity witnesses in Theorem~\ref{thm:su4_cone_separation}, covering all seven with reduced degree at most $20$ and the degree-$25$ witness, write $g := \gcd(D_1, D_2)$ and
\[
  P_{\mathrm{prim}}(x) := \frac{1}{g x}\!\left(D_2 \prod_{h \in G_1} U_{h-1}\!\left(1 + \frac{x}{2}\right) - D_1 \prod_{h \in G_2} U_{h-1}\!\left(1 + \frac{x}{2}\right)\right) = \sum_{j=0}^{d} a_j x^j \in \mathbb{Z}[x].
\]
Every coefficient vector $(a_0, a_1, \dots, a_d)$ below is primitive ($\gcd(a_0, \dots, a_d) = 1$) and strictly positive, proving $V_{\mathrm{Desc}}(P) = 0$ and $\Delta_{\mathrm{norm}}(t) > 0$ for all $t > 0$ by direct inspection:
\begin{enumerate}[label=(\arabic*), leftmargin=1.8em, topsep=2pt, itemsep=0.12em]
\scriptsize
\item $(1,4,1)$ vs.\ $(3,1,3)$, $D_1 = 600$, $D_2 = 1008$, $g = 24$, $d = 15$:
[16800, 305480, 2032560, 7269118, 16278108, 24718813, 26667648, 21018200, 12290184, 5361546, 1738408, 412895, 69748, 7931, 544, 17].

\item $(1,5,1)$ vs.\ $(2,1,5)$, $D_1 = 1260$, $D_2 = 1440$, $g = 180$, $d = 19$:
[15120, 372960, 3701724, 20457228, 72300842, 176586660, 312968294, 415828286, 423456423, 335416736, 208518988, 102151962, 39407393, 11901198, 2779721, 491756, 63662, 5686, 313, 8].

\item $(1,3,4)$ vs.\ $(1,5,1)$, $D_1 = 2688$, $D_2 = 1260$, $g = 84$, $d = 20$:
[47040, 807296, 6355216, 31689840, 112831176, 300342472, 608919836, 950785964, 1154278630, 1098723280, 825413240, 491392110, 232058987, 86704070, 25448493, 5791878, 1000467, 126672, 11080, 598, 15].

\item $(1,1,5)$ vs.\ $(2,2,2)$, $D_1 = 420$, $D_2 = 768$, $g = 12$, $d = 15$:
[161280, 2088576, 11579264, 36876112, 76205776, 109155644, 112724608, 85941968, 48996188, 20967403, 6701600, 1575316, 264236, 29917, 2048, 64].

\item $(1,5,3)$ vs.\ $(1,1,7)$, $D_1 = 6480$, $D_2 = 1008$, $g = 144$, $d = 25$:
[120960, 4167072, 61902528, 528666936, 2935412688, 11403729404, 32574621440, 70892555616, 120669739432, 163836779074, 180081195568, 162016883810, 120266796208, 74053082356, 37934922816, 16178123066, 5734339780, 1682103337, 405367904, 79357444, 12412268, 1513425, 138544, 8953, 364, 7].

\item $(1,2,3)$ vs.\ $(1,1,4)$, $D_1 = 540$, $D_2 = 240$, $g = 60$, $d = 13$:
[360, 5760, 37502, 131370, 278671, 384602, 361301, 237164, 109966, 35874, 8057, 1186, 103, 4].

\item $(1,1,5)$ vs.\ $(1,2,3)$, $D_1 = 420$, $D_2 = 540$, $g = 60$, $d = 15$:
[20160, 267120, 1511392, 4892412, 10242560, 14825824, 15441712, 11854843, 6796460, 2921391, 936928, 220796, 37100, 4205, 288, 9].

\item $(1,1,4)$ vs.\ $(1,2,2)$, $D_1 = 240$, $D_2 = 240$, $g = 240$, $d = 12$:
[960, 8720, 33592, 73252, 101618, 95202, 62151, 28632, 9276, 2068, 302, 26, 1].
\end{enumerate}

\subsection{Crossing certificates: height multisets, sign transitions, and Horner signs}\label{app:cross}
For all twelve polynomial crossing witnesses in Tables~\ref{tab:rank2_nsl}--\ref{tab:su4_witnesses} and Remark~\ref{rem:su5_sharp}, the table below lists the exact height multisets $H_1, H_2$, reduced polynomial degree $d_{\mathrm{r}}$ and vanishing order $\operatorname{ord}_0$ at $x = 0$, the exact index pairs $(j, j+1)$ where the reduced integer coefficients of $P(x)/x^{\operatorname{ord}_0}$ change sign, giving $V_{\mathrm{Desc}}$ with no intervening zero coefficients so every listed pair is consecutive, and the exact sign sequence at $(0^+, \text{test points}, +\infty)$ certified by exact rational Horner evaluation:
\begin{center}
\scriptsize
\setlength{\tabcolsep}{2.2pt}
\begin{tabular}{@{}l>{\raggedright\arraybackslash}p{6.2cm}ccc@{}}
\toprule
Witness & Height multisets $(H_1;\; H_2)$ & $(\operatorname{ord}_0, d_{\mathrm{r}}, V)$ & Sign flips & Test $x_0$ \& signs \\
\midrule
$B_2$ Kac un & $\{5,15,20,35\}$; $\{4,20,24,28\}$ & $(0,72,2)$ & $(0,1),(2,3)$ & $\frac{1}{200}$: $(-,+,-)$ \\
$B_2$ $U_q$ un & $\{4,16,20,36\}$; $\{3,22,25,28\}$ & $(0,74,2)$ & $(0,1),(1,2)$ & $\frac{1}{500}$: $(-,+,-)$ \\
$B_2$ Kac no & $\{4,5,9,14\}$; $\{1,9,10,11\}$ & $(1,27,2)$ & $(2,3),(6,7)$ & $\frac{1}{5}$: $(+,-,+)$ \\
$B_2$ $U_q$ no & $\{8,10,18,28\}$; $\{2,18,20,22\}$ & $(1,59,2)$ & $(2,3),(6,7)$ & $\frac{1}{20}$: $(+,-,+)$ \\
$G_2$ Kac un & $\{3,12,15,27,39,42\}$; $\{2,20,22,24,26,46\}$ & $(0,134,2)$ & $(1,2),(5,6)$ & $\frac{1}{125}$: $(-,+,-)$ \\
$G_2$ $U_q$ un & $\{9,36,45,81,117,126\}$; $\{6,60,66,72,78,138\}$ & $(0,414,2)$ & $(1,2),(5,6)$ & $\frac{1}{1200}$: $(-,+,-)$ \\
$G_2$ Kac no & $\{6,10,16,22,28,38\}$; $\{1,18,19,20,21,39\}$ & $(1,113,2)$ & $(8,9),(20,21)$ & $\frac{1}{10}$: $(+,-,+)$ \\
$G_2$ $U_q$ no & $\{18,30,48,66,84,114\}$; $\{3,54,57,60,63,117\}$ & $(1,353,2)$ & $(8,9),(20,21)$ & $\frac{1}{100}$: $(+,-,+)$ \\
$A_3$ norm $2$ & $\{2,4,4,6,8,10\}$; $\{1,2,6,7,8,9\}$ & $(1,27,2)$ & $(0,1),(6,7)$ & $\frac{1}{10}$: $(+,-,+)$ \\
$A_3$ un $3$ & $\{3,18,78,81,96,99\}$; $\{2,43,45,67,110,112\}$ & $(0,373,3)$ & $(0,1),(4,5),(9,10)$ & $\frac{1}{1000},\frac{1}{400}$: $(+,-,+,-)$ \\
$A_3$ norm $3$ & $\{27,50,67,77,117,144\}$; $\{22,55,76,77,98,153\}$ & $(1,475,3)$ & $(0,1),(5,6),(17,18)$ & $\frac{1}{1600},\frac{1}{400}$: $(-,+,-,+)$ \\
$A_4$ Rem.~\ref{rem:su5_sharp} & $\{1,1,2,3,4,5,11,14,15,16\}$; $\{1,1,1,2,10,11,11,12,12,13\}$ & $(0,64,2)$ & $(0,1),(5,6)$ & $\frac{1}{50}$: $(-,+,-)$ \\
\bottomrule
\end{tabular}
\end{center}

\subsection{Explicit Paget--Wildon pairs and integer kernel bases for Table~\ref{tab:homometric_ranks}}\label{app:pw}
Below are all five exceptional plethystic pairs $(\lambda_m^\ell, \mu_m^\ell)$ from Paget and Wildon~\cite[Definition~11.2 and Proposition~11.3, p.~63]{PagetWildon2021} used in Theorem~\ref{thm:homometric_perturbation}(ii) and Table~\ref{tab:homometric_ranks} (trailing zeros are omitted, with each partition padded to length $n$), together with their shifted gap vectors $(g_X, g_Y)$, strictly increasing $0$-anchored point sets $(X, Y)$, matrix shapes of distinct heights by $2(n-1)$, exact rational ranks, and primitive integer bases of $\ker M_{\mathrm{hom}}(X, Y)$ in gap coordinates $(u_1, \dots, u_{n-1};\, w_1, \dots, w_{n-1})$:
\begin{enumerate}[label=(\arabic*), leftmargin=1.8em, topsep=2pt, itemsep=0.12em]
\scriptsize
\item $(\ell, m) = (5, 0)$, $n = 6$, $\lambda = (8,7,2,2)$, $\mu = (8,6,3)$:
$g_X = (2,6,1,3,1)$, $g_Y = (3,4,4,1,1)$; $X = \{0,2,8,9,12,13\}$, $Y = \{0,3,7,11,12,13\}$; $M_{\mathrm{hom}} \in \mathbb{Z}^{13 \times 10}$, $\rank = 8$, $\dim\ker = 2$ spanned by
(1,2,1,1,0;\, 1,2,1,1,0) and (1,4,0,2,1;\, 2,2,3,0,1).

\item $(\ell, m) = (6, 0)$, $n = 7$, $\lambda = (6,4,3,3,3)$, $\mu = (6,3,3,3,1)$:
$g_X = (3,2,1,1,4,1)$, $g_Y = (4,1,1,3,2,1)$; $X = \{0,3,5,6,7,11,12\}$, $Y = \{0,4,5,6,9,11,12\}$; $M_{\mathrm{hom}} \in \mathbb{Z}^{11 \times 12}$, $\rank = 10$, $\dim\ker = 2$ spanned by
(0,0,0,1,0,0;\, 0,0,1,0,0,0) and (3,2,1,0,4,1;\, 4,1,0,3,2,1).

\item $(\ell, m) = (7, 2)$, $n = 8$, $\lambda = (8,6,6,5,5,3)$, $\mu = (8,5,5,3,1,1)$:
$g_X = (3,1,2,1,3,4,1)$, $g_Y = (4,1,3,3,1,2,1)$; $X = \{0,3,4,6,7,10,14,15\}$, $Y = \{0,4,5,8,11,12,14,15\}$; $M_{\mathrm{hom}} \in \mathbb{Z}^{14 \times 14}$, $\rank = 12$, $\dim\ker = 2$ spanned by
(0,0,0,0,1,0,0;\, 0,0,1,0,0,0,0) and (3,1,2,1,0,4,1;\, 4,1,0,3,1,2,1).

\item $(\ell, m) = (9, 1)$, $n = 10$, $\lambda = (6,5,4,4,4,4,3,1)$, $\mu = (6,4,3,3,2,1)$:
$g_X = (2,2,1,1,1,2,3,2,1)$, $g_Y = (3,2,1,2,2,2,1,1,1)$; $X = \{0,2,4,5,6,7,9,12,14,15\}$, $Y = \{0,3,5,6,8,10,12,13,14,15\}$; $M_{\mathrm{hom}} \in \mathbb{Z}^{15 \times 18}$, $\rank = 14$, $\dim\ker = 4$ spanned by
(0,0,0,0,0,1,0,0,0;\, 0,0,0,1,0,0,0,0,0),
(0,0,1,0,0,0,0,1,0;\, 0,1,0,0,0,0,1,0,0),
(1,$-1$,0,1,0,0,0,0,0;\, 0,0,0,0,1,$-1$,0,1,0), and
(1,3,0,0,1,0,3,1,1;\, 3,1,1,0,1,3,0,0,1).

\item $(\ell, m) = (10, 11)$, $n = 11$, $\lambda = (16,15,14^4,3,1,1)$, $\mu = (16,14,14,13,13,2,1)$:
$g_X = (2,2,1,1,1,12,3,1,2,1)$, $g_Y = (3,1,2,1,12,2,2,1,1,1)$;
$X = \{0, 2, 4, 5, 6, 7, 19, 22, 23, 25, 26\}$,
$Y = \{0, 3, 4, 6, 7, 19, 21, 23, 24, 25, 26\}$;
$M_{\mathrm{hom}} \in \mathbb{Z}^{22 \times 20}$, $\rank = 17$, $\dim\ker = 3$ spanned by
(0,0,0,0,0,1,0,0,0,0;\, 0,0,0,0,1,0,0,0,0,0),
(1,$-1$,0,1,0,0,0,0,0,0;\, 0,0,0,0,0,1,$-1$,0,1,0), and
(1,3,1,0,1,0,3,1,2,1;\, 3,1,2,1,0,1,3,1,0,1).
\end{enumerate}

\subsection{Standalone Python verifier}\label{app:code}
The listing below (Python~3.10 or later, standard library only) checks all $29$ exact certificates from the printed data within seconds: the degree, vanishing order, primitivity, and positivity of the $8$ polynomials of \S\ref{app:pos}, whose coefficients it prints; the degrees, vanishing orders, sign transitions, and Horner signs of \S\ref{app:cross}; and the $5$ ranks and kernel bases of \S\ref{app:pw} with the $4$ Minkowski ranks of Table~\ref{tab:homometric_ranks}.
It also decides $\Cfloor$ for Lemma~\ref{lem:k2_floor}(iii) and the top eight rows of Table~\ref{tab:su4_witnesses}, including each listed failure point $y$:
{\fontsize{8}{9.5}\selectfont
\begin{verbatim}
import math
from fractions import Fraction
def poly_mul(a, b):
    out = [0] * (len(a) + len(b) - 1)
    for i, c in enumerate(a):
        for j, d in enumerate(b): out[i + j] += c * d
    return out
def cheb_prod(hs):
    p = [1]
    for g in hs: p = poly_mul(p, [math.comb(g + j, 2 * j + 1) for j in range(g)])
    return p
def certify_poly(h1, h2, normalized, test_pts=()):
    p1, p2 = cheb_prod(h1), cheb_prod(h2)
    c1, c2 = (math.prod(h2), math.prod(h1)) if normalized else (1, 1)
    g, n = math.gcd(c1, c2), max(len(p1), len(p2))
    p1, p2 = p1 + [0] * (n - len(p1)), p2 + [0] * (n - len(p2))
    p = [(c1 // g) * u - (c2 // g) * v for u, v in zip(p1, p2)]
    while p[-1] == 0: p.pop()
    ord0 = next(i for i, c in enumerate(p) if c)
    red, nz = p[ord0:], [(i - ord0, 1 if c > 0 else -1) for i, c in enumerate(p) if c]
    flips = [(i, j) for (i, s), (j, t) in zip(nz, nz[1:]) if s != t]
    signs = [nz[0][1]]
    for x in test_pts:
        val = Fraction(0)
        for c in reversed(red): val = val * x + c
        signs.append((val > 0) - (val < 0))
    return len(p) - 1, ord0, len(red) - 1, flips, signs + [nz[-1][1]], math.gcd(*red) == 1, red
def echelon_rank(mat):
    rows, rk = [[Fraction(v) for v in r] for r in mat], 0
    for col in range(len(rows[0])):
        piv = next((i for i in range(rk, len(rows)) if rows[i][col]), None)
        if piv is None: continue
        rows[rk], rows[piv] = rows[piv], rows[rk]
        for i in range(rk + 1, len(rows)):
            f = rows[i][col] / rows[rk][col]
            if f: rows[i] = [a - f * b for a, b in zip(rows[i], rows[rk])]
        rk += 1
    return rk
def hmap(gaps):
    m = {}
    for i in range(len(gaps)):
        for j in range(i, len(gaps)): m.setdefault(sum(gaps[i:j + 1]), []).append((i, j))
    return m
def heights(gaps): return [h for h, v in hmap(gaps).items() for _ in v]
def certify_mhom_rank(gx, gy, ker_basis=()):
    hx, hy, r, rows = hmap(gx), hmap(gy), len(gx), []
    assert sorted(heights(gx)) == sorted(heights(gy))
    for L in sorted(hx): rows.append([e * sum(i <= k <= j for i, j in h[L])
                                      for e, h in ((1, hx), (-1, hy)) for k in range(r)])
    rk = echelon_rank(rows)
    if ker_basis:
        assert all(sum(c * d for c, d in zip(R, v, strict=True)) == 0 for R in rows for v in ker_basis)
        assert echelon_rank(ker_basis) == len(ker_basis) == 2 * r - rk
    return rk
def certify_floor(g1, g2):
    pts = {Fraction(m, g) for g in g1 + g2 for m in range(1, g)}  # at u = 0 both sums vanish
    return sum(g1) >= sum(g2) and all(sum(int(u * g) for g in g1) >= sum(int(u * g) for g in g2) for u in pts)
# 8 positivity certificates: gaps, reduced degree, a y where C_floor fails (None if C_floor holds)
POS = [((1,4,1), (3,1,3), 15, 7), ((1,5,1), (2,1,5), 19, 8), ((1,3,4), (1,5,1), 20, 6),
       ((1,1,5), (2,2,2), 15, 2), ((1,5,3), (1,1,7), 25, 7), ((1,2,3), (1,1,4), 13, 4),
       ((1,1,5), (1,2,3), 15, None), ((1,1,4), (1,2,2), 12, None)]
for x, y, d, y0 in POS:
    g1, g2 = heights(x), heights(y)
    *cert, coeffs = certify_poly(g1, g2, True)
    assert cert == [d + 1, 1, d, [], [1, 1], True] and min(coeffs) > 0
    assert certify_floor(g1, g2) == (y0 is None)
    assert y0 is None or sum(g // y0 for g in g1) < sum(g // y0 for g in g2)
    print(x, y, coeffs)
assert certify_floor([180,75,50,30,30], [150,90,60,36,1])
# 12 crossing certificates: H1, H2, normalized (= ord_0), d_r, sign at 0+, j of flips (j,j+1), 1/x_0
CROSS = [([5,15,20,35], [4,20,24,28], 0, 72, -1, [0,2], [200]),
         ([4,16,20,36], [3,22,25,28], 0, 74, -1, [0,1], [500]),
         ([4,5,9,14], [1,9,10,11], 1, 27, 1, [2,6], [5]), ([8,10,18,28], [2,18,20,22], 1, 59, 1, [2,6], [20]),
         ([3,12,15,27,39,42], [2,20,22,24,26,46], 0, 134, -1, [1,5], [125]),
         ([9,36,45,81,117,126], [6,60,66,72,78,138], 0, 414, -1, [1,5], [1200]),
         ([6,10,16,22,28,38], [1,18,19,20,21,39], 1, 113, 1, [8,20], [10]),
         ([18,30,48,66,84,114], [3,54,57,60,63,117], 1, 353, 1, [8,20], [100]),
         ([2,4,4,6,8,10], [1,2,6,7,8,9], 1, 27, 1, [0,6], [10]),
         ([3,18,78,81,96,99], [2,43,45,67,110,112], 0, 373, 1, [0,4,9], [1000,400]),
         ([27,50,67,77,117,144], [22,55,76,77,98,153], 1, 475, -1, [0,5,17], [1600,400]),
         ([1,1,2,3,4,5,11,14,15,16], [1,1,1,2,10,11,11,12,12,13], 0, 64, -1, [0,5], [50])]
for h1, h2, o, d, s, js, ms in CROSS:
    assert certify_poly(h1, h2, o == 1, [Fraction(1, m) for m in ms])[:5] == (
        o + d, o, d, [(j, j + 1) for j in js], [s * (-1)**k for k in range(len(js) + 1)])
# 9 rank certificates: 5 Paget-Wildon pairs with kernel bases (u; w), 4 base-4 Minkowski pairs (p, k)
PW = [((2,6,1,3,1), (3,4,4,1,1), 8, [[1,2,1,1,0, 1,2,1,1,0], [1,4,0,2,1, 2,2,3,0,1]]),
      ((3,2,1,1,4,1), (4,1,1,3,2,1), 10, [[0,0,0,1,0,0, 0,0,1,0,0,0], [3,2,1,0,4,1, 4,1,0,3,2,1]]),
      ((3,1,2,1,3,4,1), (4,1,3,3,1,2,1), 12,
       [[0,0,0,0,1,0,0, 0,0,1,0,0,0,0], [3,1,2,1,0,4,1, 4,1,0,3,1,2,1]]),
      ((2,2,1,1,1,2,3,2,1), (3,2,1,2,2,2,1,1,1), 14,
       [[0,0,0,0,0,1,0,0,0, 0,0,0,1,0,0,0,0,0], [0,0,1,0,0,0,0,1,0, 0,1,0,0,0,0,1,0,0],
        [1,-1,0,1,0,0,0,0,0, 0,0,0,0,1,-1,0,1,0], [1,3,0,0,1,0,3,1,1, 3,1,1,0,1,3,0,0,1]]),
      ((2,2,1,1,1,12,3,1,2,1), (3,1,2,1,12,2,2,1,1,1), 17,
       [[0,0,0,0,0,1,0,0,0,0, 0,0,0,0,1,0,0,0,0,0], [1,-1,0,1,0,0,0,0,0,0, 0,0,0,0,0,1,-1,0,1,0],
        [1,3,1,0,1,0,3,1,2,1, 3,1,2,1,0,1,3,1,0,1]])]
for gx, gy, rk, ker in PW: assert certify_mhom_rank(gx, gy, ker) == rk
for p, k in (3,3), (3,4), (3,5), (4,4):
    X, Y = [sorted(4**i + e * 4**(p + j) for i in range(p) for j in range(k)) for e in (1, -1)]
    gx, gy = [[b - a for a, b in zip(Z, Z[1:])] for Z in (X, Y)]
    assert certify_mhom_rank(gx, gy) == 2 * p * k - p - k
print(len(POS) + len(CROSS) + len(PW) + 4, "certificates,", len(POS) + 1, "floor checks: all pass")
\end{verbatim}
}

\bibliographystyle{amsplain}
\bibliography{references}

\providecommand{\bysame}{\leavevmode\hbox to3em{\hrulefill}\thinspace}
\providecommand{\MR}{\relax\ifhmode\unskip\space\fi MR }
\providecommand{\MRhref}[2]{%
  \href{http://www.ams.org/mathscinet-getitem?mr=#1}{#2}
}
\providecommand{\href}[2]{#2}
\begin{thebibliography}{10}

\bibitem{AlbaniaNagisa2017}
Imam~Nugraha Albania and Masaru Nagisa, \emph{Some families of operator norm
  inequalities}, Linear Algebra and its Applications \textbf{534} (2017),
  102--121.

\bibitem{AvetisyanMkrtchyan2026}
M.~Y. Avetisyan and R.~L. Mkrtchyan, \emph{Uniqueness of universal quantum
  dimensions}, 2026, arXiv:2608.30012, \url{https://arxiv.org/abs/2608.30012}.

\bibitem{BilleySwanson2024}
Sara Billey and Joshua Swanson, \emph{Cyclotomic generating functions}, The
  Electronic Journal of Combinatorics \textbf{31} (2024), no.~4, Paper No.
  P4.4.

\bibitem{Bober2009}
Jonathan~W. Bober, \emph{Factorial ratios, hypergeometric series, and a family
  of step functions}, Journal of the London Mathematical Society \textbf{79}
  (2009), no.~2, 422--444.

\bibitem{ChenKhareSahi2025}
Hong Chen, Apoorva Khare, and Siddhartha Sahi, \emph{Majorization via
  positivity of {Jack} and {Macdonald} polynomial differences}, 2025,
  arXiv:2509.19649, \url{https://arxiv.org/abs/2509.19649}.

\bibitem{CuttlerGreeneSkandera2011}
Allison Cuttler, Curtis Greene, and Mark Skandera, \emph{Inequalities for
  symmetric means}, European Journal of Combinatorics \textbf{32} (2011),
  no.~6, 745--761.

\bibitem{duBoisReymond1875}
Paul du~Bois-Reymond, \emph{Ueber asymptotische {Werthe}, infinit{\"a}re
  {Approximationen} und infinit{\"a}re {Aufl{\"o}sung} von {Gleichungen}},
  Mathematische Annalen \textbf{8} (1875), 363--414.

\bibitem{Hardy1910}
G.~H. Hardy, \emph{Orders of infinity: The `{Infinit{\"a}rcalc{\"u}l}' of
  {Paul} du {Bois-Reymond}}, Cambridge Tracts in Mathematics and Mathematical
  Physics, vol.~12, Cambridge University Press, Cambridge, 1910.

\bibitem{Humphreys1972}
James~E. Humphreys, \emph{Introduction to {Lie} algebras and representation
  theory}, Graduate Texts in Mathematics, vol.~9, Springer, New York, 1972.

\bibitem{Humphreys1990}
\bysame, \emph{Reflection groups and {Coxeter} groups}, Cambridge Studies in
  Advanced Mathematics, vol.~29, Cambridge University Press, Cambridge, 1990.

\bibitem{Jimbo1985}
Michio Jimbo, \emph{A $q$-difference analogue of {$U(\mathfrak{g})$} and the
  {Yang--Baxter} equation}, Letters in Mathematical Physics \textbf{10} (1985),
  no.~1, 63--69.

\bibitem{Kac1990}
Victor~G. Kac, \emph{Infinite-dimensional {Lie} algebras}, 3rd ed., Cambridge
  University Press, Cambridge, 1990.

\bibitem{Karlin1968}
Samuel Karlin, \emph{Total positivity}, vol.~1, Stanford University Press,
  Stanford, CA, 1968.

\bibitem{KhareTao2021}
Apoorva Khare and Terence Tao, \emph{On the sign patterns of entrywise
  positivity preservers in fixed dimension}, American Journal of Mathematics
  \textbf{143} (2021), no.~6, 1863--1929.

\bibitem{LamPostnikovPylyavskyy2007}
Thomas Lam, Alexander Postnikov, and Pavlo Pylyavskyy, \emph{Schur positivity
  and {Schur} log-concavity}, American Journal of Mathematics \textbf{129}
  (2007), no.~6, 1611--1622.

\bibitem{Landau1900}
Edmund Landau, \emph{Sur les conditions de divisibilit{\'e} d'un produit de
  factorielles par un autre}, Nouvelles Annales de Math{\'e}matiques (3e
  s{\'e}rie) \textbf{19} (1900), 344--362.

\bibitem{Macdonald1995}
I.~G. Macdonald, \emph{Symmetric functions and {Hall} polynomials}, 2nd ed.,
  Oxford University Press, Oxford, 1995.

\bibitem{MarshallOlkinArnold2011}
Albert~W. Marshall, Ingram Olkin, and Barry~C. Arnold, \emph{Inequalities:
  Theory of majorization and its applications}, 2nd ed., Springer Series in
  Statistics, Springer, New York, 2011.

\bibitem{McSwiggenNovak2022}
Colin McSwiggen and Jonathan Novak, \emph{Majorization and spherical
  functions}, International Mathematics Research Notices \textbf{2022} (2022),
  no.~5, 3977--4000.

\bibitem{McSwiggenSahi2026}
Colin McSwiggen and Siddhartha Sahi, \emph{Majorization inequalities from
  logarithmic convexity}, 2026, arXiv:2605.12680,
  \url{https://arxiv.org/abs/2605.12680}.

\bibitem{PagetWildon2021}
Rowena Paget and Mark Wildon, \emph{Plethysms of symmetric functions and
  representations of {$\mathrm{SL}_2(\mathbb{C})$}}, Algebraic Combinatorics
  \textbf{4} (2021), no.~1, 27--68, DOI: 10.5802/alco.150.

\bibitem{Patterson1944}
A.~L. Patterson, \emph{Ambiguities in the {X-Ray} analysis of crystal
  structures}, Physical Review \textbf{65} (1944), no.~5--6, 195--201.

\bibitem{ReinerStanton1998}
Victor Reiner and Dennis Stanton, \emph{Unimodality of differences of
  specialized {Schur} functions}, Journal of Algebraic Combinatorics \textbf{7}
  (1998), no.~1, 91--107.

\bibitem{RosenblattSeymour1982}
Joseph Rosenblatt and Paul~D. Seymour, \emph{The structure of homometric sets},
  SIAM Journal on Algebraic Discrete Methods \textbf{3} (1982), no.~3,
  343--350.

\bibitem{Shimazaki2026}
Tatsushi Shimazaki, \emph{Macdonald principal specialization ratios and their
  generating polynomials}, 2026, arXiv:2609.21431,
  \url{https://arxiv.org/abs/2609.21431}.

\bibitem{Speyer2026}
David~E. Speyer, \emph{{L}-log-concavity and a proof of the conjecture of
  {Lam}, {Postnikov} and {Pylyavskyy}}, 2026, arXiv:2601.05007,
  \url{https://arxiv.org/abs/2601.05007}.

\bibitem{Sra2016}
Suvrit Sra, \emph{On inequalities for normalized {Schur} functions}, European
  Journal of Combinatorics \textbf{51} (2016), 492--494.

\bibitem{Sra2018}
\bysame, \emph{Logarithmic inequalities under a symmetric polynomial dominance
  order}, Proceedings of the American Mathematical Society \textbf{147} (2019),
  no.~2, 481--486.

\bibitem{Widder1941}
David~Vernon Widder, \emph{Laplace transform {(PMS-6)}}, Princeton Mathematical
  Series, vol.~6, Princeton University Press, Princeton, NJ, 1941.

\bibitem{XuYao2025}
Jia Xu and Yong Yao, \emph{Majorization and inequalities among complete
  homogeneous symmetric functions}, European Journal of Combinatorics
  \textbf{136} (2026), 104389, DOI:
  \url{https://doi.org/10.1016/j.ejc.2026.104389}.

\end{thebibliography}

\end{document}